\documentclass[letterpaper, 11pt]{article}

\usepackage[margin=1in]{geometry}
\usepackage{setspace}
\usepackage{microtype}
\usepackage{kotex}

\usepackage{amsmath} \allowdisplaybreaks
\usepackage{amssymb}
\usepackage{amsthm} \theoremstyle{definition}

\newtheorem{theorem}{Theorem}
\newtheorem{lemma}{Lemma}

\newtheorem{proposition}{Proposition}
\newtheorem{definition}{Definition}

\usepackage{natbib}  %

\usepackage{bibentry}
\usepackage{multirow} 
\usepackage{comment}
\usepackage{booktabs}
\usepackage{threeparttable}
\usepackage{longtable}
\usepackage{array}
\usepackage{graphicx}
\usepackage{subcaption}
\usepackage{appendix}
\usepackage{upgreek}
\usepackage{bbm}
\usepackage[short]{optidef} %

\usepackage[hyphens]{url}
\usepackage[bookmarks=false,hidelinks]{hyperref}

\usepackage{algorithm}
\usepackage{algpseudocode}

\usepackage{tikz}
\usetikzlibrary{decorations.markings}
\usepackage{pgfplots}
\usetikzlibrary{positioning}
\usetikzlibrary{arrows,shapes}
\usetikzlibrary{arrows.meta}
\usetikzlibrary{snakes}

\usepackage{authblk}

\usepackage[shortlabels]{enumitem}

\newcommand{\email}[1]{{\href{mailto:#1}{\nolinkurl{#1}}}}

\usepackage{bm}

\usepackage{xcolor}

\usepackage{etoolbox}
\makeatletter
\def\do#1{\@namedef{#1c}{\ensuremath{\mathcal{#1}}}}
\docsvlist{A,B,C,D,E,F,G,H,I,J,K,L,M,N,O,P,Q,R,S,T,U,V,W,X,Y,Z}
\makeatother

\renewcommand{\bar}[1]{\mkern 1.5mu\overline{\mkern-1.5mu#1\mkern-1.5mu}\mkern 1.5mu}
\renewcommand{\hat}{\widehat}
\renewcommand{\tilde}{\widetilde}

\newcommand{\TSPD}{\ensuremath{\text{TSPD}}}

\DeclareMathOperator*{\conv}{conv}

\newcommand{\ceil}[1]{\left\lceil #1 \right\rceil}
\newcommand{\floor}[1]{\left\lfloor #1 \right\rfloor}

\newcommand{\Bcb}[1]{\Bigl\{ #1 \Bigr \}}
\setlist[itemize]{label=\tiny$\bullet$}

\title{Facets of the Traveling Salesman Problem with Drone}
\author[$\dag$]{Taekang Hwang}
\author[$\ddag$]{Hadi Charkhgard}
\author[$\dag$]{Changhyun Kwon\thanks{Corresponding author: \email{chkwon@kaist.ac.kr}}}
\affil[$\dag$]{Department of Industrial and Systems Engineering, KAIST, Daejeon, 34141, Republic of Korea}
\affil[$\ddag$]{Department of Industrial and Management Systems Engineering, University of South Florida, Tampa, Florida, 33620, U.S.A.}
\date{December 15, 2026}

\begin{document}
\maketitle

\begin{abstract}
We investigate the polyhedral structure of the traveling salesman problem with drone (TSP-D), examining how classical routing facets extend to an interdependent routing polytope and what new facets arise from route interdependence. We show that a proper face of the TSP-D tour polytope is affinely equivalent to the asymmetric traveling salesman problem (ATSP) polytope. Based on this equivalence, we devise lifting procedures to obtain facet-defining inequalities for the TSP-D polytope from well-studied ATSP facets. We establish the dimension of the TSP-D polytope and characterize conditions under which inequalities from five families define facets: truck-subtour elimination inequalities (TSEIs), drone-subtour elimination inequalities (DSEIs), drone-star truck-subtour elimination inequalities (DTSEIs), truck-comb inequalities (TCIs), and drone-comb inequalities (DCIs). Four of these families are obtained by lifting inequalities from the proper face affinely equivalent to the ATSP polytope, while the DTSEIs exploit the interdependent routing structure of the truck and the drone. We give polynomial-time separation algorithms for the DSEIs and DTSEIs. For general nonnegative rational points, exact separation of the TSEIs and TCIs is NP-hard. The complexity of DCI separation remains open. Computational results show that the proposed cutting planes substantially improve the LP bounds of existing formulations.

\paragraph{Subject classifications:} Vehicle routing; Cutting plane-facet; Traveling salesman

\paragraph{Area of review:} Transportation
\end{abstract}

\section{Introduction}\label{sec:intro}

Routing problems with interdependent vehicle routes have attracted considerable attention in the transportation field \citep{drexl2012synchronization,soares2024synchronisation}.
In pickup-and-delivery problems with synchronized transfers \citep{fu2022pickup,vornhusen2014vehicle}, two vehicles must meet to exchange a passenger or a shipment.
In home health care routing, caregivers traveling on different routes may need to arrive at the same patient's home to provide a service together \citep{mankowska2014home}.
In each case, a route that is feasible for a vehicle in isolation may become infeasible when paired with another route.

This dependence also occurs in truck--drone routing, for which various efforts have been made to develop exact algorithms.
For the traveling salesman problem with drone (TSP-D), \citet{roberti2020} and \citet{blufstein2024decremental} developed column generation methods that build on the $ng$-route relaxation introduced by \citet{baldacci2011new}.
\citet{yang2023planning} and \citet{joo2026robust} developed branch-and-price algorithms for truck--drone routing with time windows and uncertain travel times.
However, the polyhedral structure of routing problems with interdependent vehicle routes remains less well understood.
In particular, it is unclear how far the existing polyhedral theory of classical routing problems such as the traveling salesman problem (TSP) and the vehicle routing problem (VRP) extends to routing problems with interdependent vehicle routes.

Existing polyhedral studies have addressed this question under restricted forms of route dependence.
In the asymmetric traveling salesman problem with multiple stacks (ATSPMS), a single vehicle picks up every item on one tour and delivers every item on a second, with the order of pickup and delivery constrained by a last-in-first-out policy within each stack.
\citet{borne2012uncapacitated} showed that every facet of the asymmetric traveling salesman problem (ATSP) polytope induces a facet of the ATSPMS polytope.
\citet{barbato2016polyhedral} established a related result with precedence variables and showed that inequalities for the individual tours do not suffice to describe their joint convex hull.
In coordinated vehicle platooning, \citet{luo2022repeated} established facets for platoon formation on a single road segment.
In truck--drone arc routing, \citet{corberan2025minmax} studied a setting in which each truck selects one launch site, fixing the start and end points of every flight of its drone.
These results characterize facets either for a local routing decision or under restrictions that fix which items each tour must cover or restrict where the vehicles reunite.
They thus provide limited insight into the facets of more general interdependent tour polytopes.

In this paper, we study the polyhedral structure of the TSP-D to further investigate the polyhedral consequences of route interdependence.
The TSP-D is a simple routing problem with two interacting vehicle routes, yet it allows more general coordination since neither the set of customers served by each vehicle nor the locations at which the vehicles reunite are fixed in advance.
The problem is therefore a suitable starting point for investigating how the polyhedral structure of a classical routing problem changes when two vehicles coordinate their routes.

Previous studies have proposed valid inequalities for several formulations of the TSP-D and its variants, primarily to improve computational performance.
For the TSP-D with one truck and one drone, \citet{schermer2020branch} used synchronization constraints in a branch-and-cut (B\&C) algorithm.
\citet{elAdle2021parcel} used cut-set inequalities and other bound-tightening techniques.
\citet{vasquez2021exact} used valid inequalities in a Benders decomposition framework.
\citet{dellamico2021drone} applied their inequalities to the flying sidekick TSP.
In the setting with one truck and multiple drones, \citet{cavani2021exact} used a decomposition algorithm that solves its subproblems by B\&C.
\citet{kang2021exact} considered a truck carrying multiple heterogeneous drones and added generalized cut-set inequalities to the master problem in their logic-based Benders decomposition.
\citet{zhen2023branch} studied cooperative delivery with multiple trucks, each carrying its own drone.
They added rounded capacity inequalities and subset-row inequalities to the restricted master problem in their branch-price-and-cut algorithm.
In a related multi-trip routing problem with depot-based drones, \citet{cheng2020drone} used CVRPSEP to separate rounded capacity inequalities at the root node of their B\&C algorithm.

While these studies have demonstrated the computational value of valid inequalities, they have not investigated whether the proposed inequalities define facets or how they relate to classical routing polytopes.
This brings us to the central question of this paper: \emph{Which facets of classical routing polytopes carry over to interdependent route polytopes, and what new facets arise from route interdependence itself?}
We address this question for the TSP-D, taking the ATSP polytope as our starting point.

The main contributions of this paper are fourfold.

First, we establish a connection between the polyhedral structures of the TSP-D and the ATSP.
We show that the TSP-D polytope, denoted by $Q_\TSPD$, has a proper face that is affinely equivalent to the ATSP polytope.
This result provides a theoretical foundation for deriving facet-defining inequalities of $Q_\TSPD$ by lifting those of the ATSP polytope.

Second, we establish the dimension of $Q_\TSPD$ and characterize conditions under which inequalities from five families define facets of $Q_\TSPD$.
The families are the \emph{truck-subtour elimination inequalities} (TSEIs), \emph{drone-subtour elimination inequalities} (DSEIs), \emph{drone-star truck-subtour elimination inequalities} (DTSEIs), \emph{truck-comb inequalities} (TCIs), and \emph{drone-comb inequalities} (DCIs).
All of them except for the DTSEIs are liftings of facet-defining inequalities of the face affinely equivalent to the ATSP polytope.
The DTSEIs arise from the interdependent routing structure of the truck and the drone.
These results show both how classical routing facets extend to an interdependent routing problem and how route interdependence gives rise to new facets.

Third, we study the computational complexity of the exact separation problems associated with these five families of inequalities.
We give polynomial-time separation algorithms for the DSEIs and DTSEIs.
Given a nonnegative rational point, deciding whether it violates a TSEI is NP-hard.
The same holds for TCIs.
By contrast, the complexity of DCI separation remains open.

Fourth, we demonstrate through cutting-plane experiments that the proposed inequalities can substantially reduce the gaps between the optimal TSP-D tour cost and the LP relaxation bounds of existing formulations.
For the compact formulation \citep{roberti2020}, the proposed cuts reduce the average LP gap from $50.61\%$ to $19.53\%$.
For the operation formulation \citep{agatz2018optimization} with a bound on the number of internal truck customers per operation and the operation subtour elimination constraints omitted throughout the root LP experiments, the cuts reduce the average gap relative to the unrestricted optimum from $30.50\%$ to $3.97\%$.

The remainder of the paper is organized as follows.
Section~\ref{sec:tspd} defines the TSP-D and presents its formulations and known valid inequalities.
Section~\ref{sec:pre} establishes the connection between the TSP-D and ATSP polytopes.
Section~\ref{sec:dim} establishes the dimension of the TSP-D polytope.
Section~\ref{sec:facet} presents the five families of inequalities and investigates their facet-defining properties.
Section~\ref{sec:separation} studies their exact separation problems.
Section~\ref{sec:numerical} presents the computational results, and Section~\ref{sec:conclusion} concludes the paper.

\section{Traveling salesman problem with drone}
\label{sec:tspd}
The TSP-D is a drone-assisted delivery route optimization problem, formalized by \citet{agatz2018optimization} as a variant of the flying sidekick TSP by \citet{murray2015flying}.
In the TSP-D, we consider a single truck supported by a drone.
The drone supports the truck's deliveries by repeatedly performing single-customer sorties and returning to the truck.
The original problem definition of \citet{agatz2018optimization} allows truck revisits to customer nodes and drone loops in which the truck remains stationary while the drone visits a customer and returns to the same node.
However, in line with recent studies \citep{roberti2020, blufstein2024decremental, lee2025iterative}, we consider the TSP-D without drone loops or truck revisits.

A complete digraph is given, where the set of vertices consists of a depot node and customer nodes. 
A truck and a drone start from the depot node and deliver parcels to the customers collaboratively.
Each customer is visited by either the truck, the drone, or both. 
Whenever the truck visits a customer alone, the drone is on a sortie serving another customer.
On each sortie, the drone serves one customer and must then return to the truck.
A direct drone sortie that departs from and returns to the depot is forbidden, and we assume that the drone has unlimited flying range.
The drone can only launch from and land on nodes, not arcs. 
If one vehicle arrives at a node earlier than the other, the earlier-arriving vehicle must wait before proceeding to the next node.
The truck and the drone need to return to the depot at the end.
The objective of the problem is to find a feasible TSP-D tour minimizing the total duration.
Since the TSP-D generalizes the TSP, whose decision version is NP-complete \citep{Karp1972}, the TSP-D is also NP-hard \citep{agatz2018optimization}.

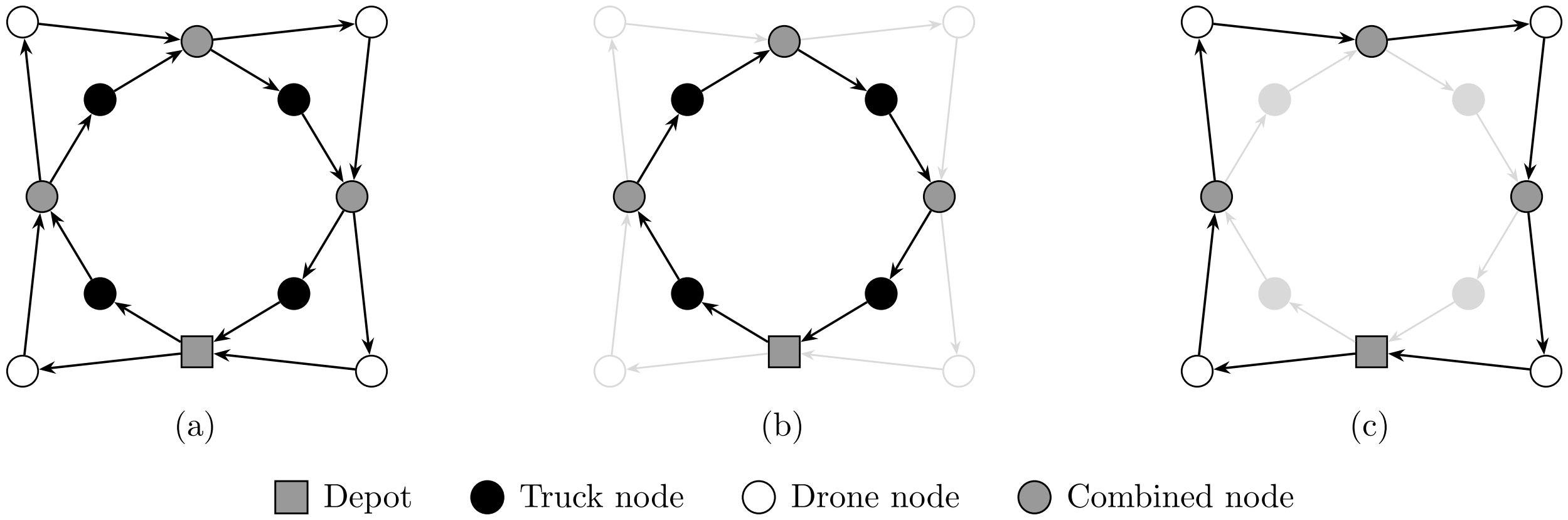
\begin{figure}
    \centering

    \tikzset{
        depot/.style={rectangle, draw=black, fill=gray!80, minimum size=8mm, line width=1.3pt},
        comboNode/.style={circle, draw=black, fill=gray!80, minimum size=8mm, line width=1.3pt},
        truckNode/.style={circle, draw=black, fill=black, minimum size=8mm, line width=1.3pt},
        droneNode/.style={circle, draw=black, fill=white, minimum size=8mm, line width=1.3pt},
        activeEdge/.style={->, >={Stealth[scale=1.15]}, line width=1.7pt, draw=black},
        fadedDepot/.style={rectangle, draw=gray!30, fill=gray!30, minimum size=8mm, line width=1.3pt},
        fadedCombo/.style={circle, draw=gray!30, fill=gray!30, minimum size=8mm, line width=1.3pt},
        fadedTruck/.style={circle, draw=gray!30, fill=gray!30, minimum size=8mm, line width=1.3pt},
        fadedDrone/.style={circle, draw=gray!30, fill=white, minimum size=8mm, line width=1.3pt},
        fadedEdge/.style={->, >={Stealth[scale=1.15]}, line width=1.3pt, draw=gray!30}
    }
    \begin{subfigure}[t]{0.25\textwidth} 
        \centering
        \resizebox{\linewidth}{!}{
        \begin{tikzpicture}
            \node[depot]     (Depot) at (0, -4) {};
            \node[comboNode] (GT)    at (0, 4) {};
            \node[comboNode] (GL)    at (-4, 0) {};
            \node[comboNode] (GR)    at (4, 0) {};

            \node[droneNode] (WBL)   at (-4.5, -4.5) {};
            \node[droneNode] (WTL)   at (-4.5, 4.5) {};
            \node[droneNode] (WTR)   at (4.5, 4.5) {};
            \node[droneNode] (WBR)   at (4.5, -4.5) {};

            \node[truckNode] (BBL)   at (-2.5, -2.5) {};
            \node[truckNode] (BTL)   at (-2.5, 2.5) {};
            \node[truckNode] (BTR)   at (2.5, 2.5) {};
            \node[truckNode] (BBR)   at (2.5, -2.5) {};

            \draw[activeEdge] (Depot) -- (BBL);
            \draw[activeEdge] (BBL) -- (GL);
            \draw[activeEdge] (GL) -- (BTL);
            \draw[activeEdge] (BTL) -- (GT);
            \draw[activeEdge] (GT) -- (BTR);
            \draw[activeEdge] (BTR) -- (GR);
            \draw[activeEdge] (GR) -- (BBR);
            \draw[activeEdge] (BBR) -- (Depot);

            \draw[activeEdge] (Depot) -- (WBL);
            \draw[activeEdge] (WBL) -- (GL);
            \draw[activeEdge] (GL) -- (WTL);
            \draw[activeEdge] (WTL) -- (GT);
            \draw[activeEdge] (GT) -- (WTR);
            \draw[activeEdge] (WTR) -- (GR);
            \draw[activeEdge] (GR) -- (WBR);
            \draw[activeEdge] (WBR) -- (Depot);
        \end{tikzpicture}
        }
        \caption{}
        \label{fig:TSPD_tour_1}
    \end{subfigure}
    \hfill 
    \begin{subfigure}[t]{0.25\textwidth}
        \centering
        \resizebox{\linewidth}{!}{
        \begin{tikzpicture}
            \node[depot]      (Depot) at (0, -4) {};
            \node[comboNode]  (GT)    at (0, 4) {};
            \node[comboNode]  (GL)    at (-4, 0) {};
            \node[comboNode]  (GR)    at (4, 0) {};

            \node[fadedDrone] (WBL)   at (-4.5, -4.5) {};
            \node[fadedDrone] (WTL)   at (-4.5, 4.5) {};
            \node[fadedDrone] (WTR)   at (4.5, 4.5) {};
            \node[fadedDrone] (WBR)   at (4.5, -4.5) {};

            \node[truckNode]  (BBL)   at (-2.5, -2.5) {};
            \node[truckNode]  (BTL)   at (-2.5, 2.5) {};
            \node[truckNode]  (BTR)   at (2.5, 2.5) {};
            \node[truckNode]  (BBR)   at (2.5, -2.5) {};

            \draw[activeEdge] (Depot) -- (BBL);
            \draw[activeEdge] (BBL) -- (GL);
            \draw[activeEdge] (GL) -- (BTL);
            \draw[activeEdge] (BTL) -- (GT);
            \draw[activeEdge] (GT) -- (BTR);
            \draw[activeEdge] (BTR) -- (GR);
            \draw[activeEdge] (GR) -- (BBR);
            \draw[activeEdge] (BBR) -- (Depot);

            \draw[fadedEdge] (Depot) -- (WBL);
            \draw[fadedEdge] (WBL) -- (GL);
            \draw[fadedEdge] (GL) -- (WTL);
            \draw[fadedEdge] (WTL) -- (GT);
            \draw[fadedEdge] (GT) -- (WTR);
            \draw[fadedEdge] (WTR) -- (GR);
            \draw[fadedEdge] (GR) -- (WBR);
            \draw[fadedEdge] (WBR) -- (Depot);
        \end{tikzpicture}
        }
        \caption{}
        \label{fig:TSPD_tour_2}
    \end{subfigure}
    \hfill 
    \begin{subfigure}[t]{0.25\textwidth}
        \centering
        \resizebox{\linewidth}{!}{
        \begin{tikzpicture}
            \node[depot]      (Depot) at (0, -4) {};
            \node[comboNode]  (GT)    at (0, 4) {};
            \node[comboNode]  (GL)    at (-4, 0) {};
            \node[comboNode]  (GR)    at (4, 0) {};

            \node[droneNode]  (WBL)   at (-4.5, -4.5) {};
            \node[droneNode]  (WTL)   at (-4.5, 4.5) {};
            \node[droneNode]  (WTR)   at (4.5, 4.5) {};
            \node[droneNode]  (WBR)   at (4.5, -4.5) {};

            \node[fadedTruck] (BBL)   at (-2.5, -2.5) {};
            \node[fadedTruck] (BTL)   at (-2.5, 2.5) {};
            \node[fadedTruck] (BTR)   at (2.5, 2.5) {};
            \node[fadedTruck] (BBR)   at (2.5, -2.5) {};

            \draw[fadedEdge] (Depot) -- (BBL);
            \draw[fadedEdge] (BBL) -- (GL);
            \draw[fadedEdge] (GL) -- (BTL);
            \draw[fadedEdge] (BTL) -- (GT);
            \draw[fadedEdge] (GT) -- (BTR);
            \draw[fadedEdge] (BTR) -- (GR);
            \draw[fadedEdge] (GR) -- (BBR);
            \draw[fadedEdge] (BBR) -- (Depot);

            \draw[activeEdge] (Depot) -- (WBL);
            \draw[activeEdge] (WBL) -- (GL);
            \draw[activeEdge] (GL) -- (WTL);
            \draw[activeEdge] (WTL) -- (GT);
            \draw[activeEdge] (GT) -- (WTR);
            \draw[activeEdge] (WTR) -- (GR);
            \draw[activeEdge] (GR) -- (WBR);
            \draw[activeEdge] (WBR) -- (Depot);
        \end{tikzpicture}
        }
        \caption{}
        \label{fig:TSPD_tour_3}
    \end{subfigure}

    \vspace{0.8em}
    \begin{tikzpicture}[
        lgdSym/.style={draw=black, minimum size=3.4mm, inner sep=0pt, line width=0.55pt},
        lgdTxt/.style={inner sep=0pt, font=\small, text height=1.5ex, text depth=0.25ex}
    ]
        \node[lgdSym, rectangle, fill=gray!80]      (s1) {};
        \node[lgdTxt, right=1.5mm of s1]            (t1) {Depot};
        \node[lgdSym, circle, fill=black, right=6mm of t1] (s2) {};
        \node[lgdTxt, right=1.5mm of s2]            (t2) {Truck node};
        \node[lgdSym, circle, fill=white, right=6mm of t2] (s3) {};
        \node[lgdTxt, right=1.5mm of s3]            (t3) {Drone node};
        \node[lgdSym, circle, fill=gray!80, right=6mm of t3] (s4) {};
        \node[lgdTxt, right=1.5mm of s4]            (t4) {Combined node};
    \end{tikzpicture}

    \caption{An example of a TSP-D tour.}
    \label{fig:TSPD_tour}
\end{figure}

We call a customer node a \emph{truck node}, a \emph{drone node}, or a \emph{combined node} if it is visited only by the truck, only by the drone, or by both vehicles, respectively; this classification is the \emph{service mode} of the node.
Given a fixed service mode assignment on customer nodes, a \emph{directed truck Hamiltonian cycle} is a directed Hamiltonian cycle defined over the depot, the truck nodes, and the combined nodes, while a \emph{directed drone Hamiltonian cycle} is defined over the depot, the drone nodes, and the combined nodes. 
In Figure~\ref{fig:TSPD_tour}, examples of a directed truck Hamiltonian cycle and a directed drone Hamiltonian cycle are depicted in (b) and (c), respectively.

Unless otherwise stated, graphs are directed.
Although the depot is a single node, following a typical and effective modeling convention, we duplicate it into two distinct nodes $0$ and $0'$, as the source and the sink, respectively.
In the resulting graph, each TSP-D tour is represented by two paths from $0$ to $0'$, each Hamiltonian on the nodes visited by the corresponding vehicle.
By \emph{truck Hamiltonian path}, we mean a directed path from $0$ to $0'$ that visits each truck node and combined node exactly once and no other customer node.
Similarly, a \emph{drone Hamiltonian path} is a Hamiltonian path from $0$ to $0'$, in which the drone visits each drone node and combined node exactly once.
The two paths must visit their common nodes in the same order.

\subsection{Notation}\label{sec:pre_notation}
We denote the \emph{directed} graph of interest by $\Gc = (\Nc_0, \Ac)$.
The vertex set $\Nc_0$ is defined as $\Nc_0 := \Nc \cup \{0,0'\}$, where $\Nc$ is the set of customer nodes.
The arc set $\Ac$ is defined as $\Ac:=\{(0,j): j\in \Nc \}\cup\{(i,j) : i,j\in \Nc,\ i\neq j\}\cup\{(j,0'): j\in \Nc \}$. 

On this graph, we let $x^T, x^D \in \{0,1\}^{|\mathcal{A}|}$ be binary vectors representing the arc selections for the truck and drone, respectively. 
For each arc $(i,j)\in\Ac$ and vehicle $\kappa\in\{T,D\}$, the component $x^\kappa_{ij}$ takes value $1$ if vehicle $\kappa$ traverses the arc and $0$ otherwise.
For any $x^T\in\mathbb{R}^{|\Ac|}$, $x^D\in\mathbb{R}^{|\Ac|}$, and $\Ac'\subseteq\Ac$, we denote $x^T(\Ac'):=\sum_{(i,j)\in\Ac'}x^T_{ij}$ and $x^D(\Ac'):=\sum_{(i,j)\in\Ac'}x^D_{ij}$.
In addition, we let $y^T\in\{0,1\}^{|\Nc|}$, $y^D\in\{0,1\}^{|\Nc|}$, and $y^C\in\{0,1\}^{|\Nc|}$ denote the truck-, drone-, and combined-service mode vectors, respectively.
For $i\in\Nc$, $y^T_i=1$, $y^D_i=1$, and $y^C_i=1$ indicate that the customer $i$ is a truck node, a drone node, or a combined node, respectively.
Let $a_i\ge0$ denote the visit time at node $i\in\Nc_0$. 
At a combined node, $a_i$ represents the time at which both vehicles are ready to depart after synchronization.
For each arc $(i,j)\in\Ac$, we denote by $t^T_{ij}\ge0$ and $t^D_{ij}\ge0$ the travel times of the truck and the drone along $(i,j)$, respectively.
Consistent with \citet{agatz2018optimization}, we assume that the drone travel time is at most the truck travel time on every arc, i.e., $t^D_{ij}\le t^T_{ij}$ for all $(i,j)\in\Ac$.

We use $\gamma(\Sc) := \{(i,j)\in\Ac : i,j\in \Sc \}$ to denote the set of arcs whose endpoints both lie in $\Sc \subseteq \Nc_0$. 
For $\Sc \subseteq \Nc_0$, define $\delta^{+}(\Sc) := \{ (i,j)\in\Ac  : i\in \Sc, j\in \Nc_0\setminus \Sc \}$, and $\delta^{-}(\Sc) := \{ (i,j)\in\Ac  : j\in \Sc, i\in \Nc_0\setminus \Sc \}$. 
Let $\delta(\Sc) = \delta^{+}(\Sc)\cup\delta^{-}(\Sc)$ denote the \emph{boundary} of $\Sc \subseteq \Nc_0$.
For singletons $\{i\}$ where $i\in\Nc_0$, we simply let $\delta^{+}(i) = \delta^{+}(\{i\})$ and $\delta^{-}(i) = \delta^{-}(\{i\})$.
For any $\mathcal X\subseteq\Nc$, let $\omega(\mathcal X)$ denote an arbitrary ordering of $\mathcal X$ unless the construction specifies how the ordering is to be chosen.
Throughout, we write $n:=|\Nc|$ for the number of customer nodes.

\subsection{Formulations}\label{sec:formulations}
We introduce two formulations that serve as benchmarks for evaluating the cutting planes developed in this study.
The compact formulation of \citet{roberti2020} uses arc and service-mode variables together with arrival-time variables, whereas the operation formulation of \citet{agatz2018optimization} uses a variable for each operation, whose cost includes travel time and waiting time of a vehicle required for synchronization.

We first present the compact formulation.
The TSP-D compact formulation (\textsc{CF}), introduced in \citet{roberti2020}, is defined as follows:
\begin{mini!}|l|<b>
  {}{a_{0'}}{}{	\text{(\textsc{CF})}\quad}\label{eq:1a}
  \addConstraint{\sum_{(i,j) \in \Ac} x^T_{ij} = \sum_{(j,i) \in \Ac} x^T_{ji},}{} {i \in \Nc}\label{eq:1b}
  \addConstraint{\sum_{(i,j) \in \Ac} x^T_{ij} = y^T_i + y^C_i,}{}{i \in  \Nc}\label{eq:1c}
  \addConstraint{\sum_{(0,j) \in \Ac} x^T_{0j} = \sum_{(i,0') \in \Ac} x^T_{i0'} = 1}{}{}\label{eq:1d}
  \addConstraint{\sum_{(i,j) \in \Ac} x^D_{ij} = \sum_{(j,i) \in \Ac} x^D_{ji},}{}{i \in \Nc}\label{eq:1e}
  \addConstraint{\sum_{(i,j) \in \Ac} x^D_{ij} = y^D_i + y^C_i,}{}{i \in \Nc}\label{eq:1f}
  \addConstraint{\sum_{(0,j) \in \Ac} x^D_{0j} = \sum_{(i,0') \in \Ac} x^D_{i0'} = 1}{}{}\label{eq:1g}
  \addConstraint{y^T_i + y^D_i + y^C_i = 1,}{}{i \in \Nc}\label{eq:1h}
  \addConstraint{a_i + t^T_{ij} \leq a_j + M(1 - x^T_{ij}),}{}{(i,j) \in \Ac}\label{eq:1i}
  \addConstraint{a_i + t^D_{ij} \leq a_j + M(1 - x^D_{ij}),\quad}{}{(i,j) \in \Ac}\label{eq:1j}
  \addConstraint{x^D_{ij} + x^D_{ji} \leq y^C_i + y^C_j,}{}{i,j \in \Nc : i < j}\label{eq:1k}
  \addConstraint{x^D_{0i} + x^D_{i0'} \leq 1,}{}{i \in \Nc}\label{eq:1l}
  \addConstraint{x^T_{ij}, x^D_{ij} \in \{0,1\},}{}{(i,j) \in \Ac}\label{eq:1m}
  \addConstraint{y^T_i, y^D_i, y^C_i \in \{0,1\},}{}{i \in \Nc}\label{eq:1n}
  \addConstraint{a_i \in \mathbb{R}_+,}{}{i \in \Nc_0.}\label{eq:1o}
\end{mini!}

The objective function \eqref{eq:1a} is designed to minimize the total duration of a tour.
Constraints \eqref{eq:1b} and \eqref{eq:1e} represent arc-flow conservation of the truck and the drone, respectively.
Constraints \eqref{eq:1c} and \eqref{eq:1f} respectively indicate the degree constraints for the truck and the drone.
Constraints \eqref{eq:1d} and \eqref{eq:1g} ensure that the truck and the drone depart from and arrive at the depot node.
By constraints \eqref{eq:1h}, each customer is visited by the truck, the drone, or both.
Constraints \eqref{eq:1i} and \eqref{eq:1j} track the visit times of each customer.
When all truck travel times are positive, these MTZ-type constraints together with \eqref{eq:1k} also eliminate truck and drone subtours.
The constant $M$ is chosen sufficiently large.
Constraints~\eqref{eq:1k} prohibit direct travel between two drone nodes. 
Thus, each operation contains at most one drone node.
Constraints \eqref{eq:1l} prevent any single-customer loop rooted at the depot node.

\citet{roberti2020} describe constraints \eqref{eq:1i} and \eqref{eq:1j} as subtour elimination constraints but do not explicitly assume strictly positive truck travel times.
Without this assumption, (\textsc{CF}) may admit subtours.
Indeed, a directed cycle consisting of truck nodes and truck arcs with zero travel times satisfies \eqref{eq:1i} when all nodes on the cycle have the same arrival time, and the remaining constraints do not exclude such a cycle.
We therefore impose strictly positive truck travel times when using (\textsc{CF}) as a benchmark in Section~\ref{sec:num_c}.
As proved in Proposition~\ref{prop:compact_tour_equivalence}, this condition suffices to eliminate subtours even if some drone travel times are zero.

Even under this positivity condition, the projected integer feasible set of (\textsc{CF}) need not coincide with the set of incidence vectors of the TSP-D tours considered here.
Let $w:=(x^T,x^D,y^T,y^D,y^C)$, and denote by $W_\TSPD\subseteq\{0,1\}^{2|\Ac|+3n}$ the set of incidence vectors of the feasible TSP-D tours described above.
Let
\[
W_C:=\{w\in\{0,1\}^{2|\Ac|+3n}: \exists a\text{ such that }(w,a)\text{ is feasible for (\textsc{CF})}\}
\]
be the projection of the feasible set of (\textsc{CF}) onto the same variables, with the integrality requirements retained.
In particular, (\textsc{CF}) allows the truck to visit one or more truck nodes between successive combined nodes while the drone flies directly from one combined node to the next.
Such a pair of paths does not belong to $W_\TSPD$, since every operation containing a truck node must also contain a drone node.
The following proposition shows that this difference does not change the optimal objective value under the stated travel-time assumptions.
Its proof is given in Appendix~\ref{App:compact_tour_equivalence} in the online supplemental material.

\begin{proposition}\label{prop:compact_tour_equivalence}
Suppose that $n\ge4$, $t^T_{ij}>0$ and $0\le t^D_{ij}\le t^T_{ij}$ for every $(i,j)\in\Ac$, and $M$ is sufficiently large.
Then $W_\TSPD\subsetneq W_C$.
Moreover, every feasible solution $(w,a)$ of (\textsc{CF}) can be transformed into a feasible solution $(w',a)$ of (\textsc{CF}) with $w'\in W_\TSPD$, retaining the same objective value $a_{0'}$.
Consequently, the optimal value of (\textsc{CF}) equals the minimum duration of a feasible TSP-D tour.
\end{proposition}

When all truck travel times are positive, Proposition~\ref{prop:compact_tour_equivalence} ensures that (\textsc{CF}) has the same optimal value as the TSP-D considered here, although its projected integer feasible set strictly contains $W_\TSPD$.
This equivalence justifies using the LP relaxation of (\textsc{CF}) as a baseline for instances with strictly positive truck travel times.

The formulation of \citet{agatz2018optimization} selects operations, each consisting of a truck path and at most one drone sortie between the same two combined nodes.
An operation without a sortie is a single arc traversed by both vehicles.
The cost of an operation is its duration, including any waiting time needed for synchronization at its end.
Their formulation requires every customer to be covered by at least one operation and balances the numbers of operations starting and ending at each node.
Together with connectivity constraints, these conditions make the selected operations form an Eulerian graph containing the depot.
A tour is obtained by traversing an Eulerian cycle in this graph, so combined nodes can be visited more than once.

Our problem definition requires each vehicle to visit its assigned customers exactly once.
We therefore require that each customer be either internal to exactly one selected operation or the common endpoint of exactly one incoming and one outgoing selected operation.
Following the notation of \citet{agatz2018optimization}, let $O$ denote the set of operations, $x_o$ the binary variable selecting operation $o\in O$, $c_o$ its duration, and $y_p$ the binary variable indicating whether customer $p$ is a combined node.
Here, $O$ contains only operations satisfying our problem definition on the graph with separate depot nodes $0$ and $0'$.
An operation $o\in O$ has a start node $i_o$, an end node $j_o$, a truck path with internal customer set $I_o$, and, when a sortie is performed, a drone node $k_o$ outside that path.
When there is no sortie, set $k_o=\varnothing$.
Let $A_o^T$ and $A_o^D$ denote the arc sets of the truck and drone paths within operation $o$, respectively.
Define $T_o:=\sum_{(i,j)\in A_o^T}t^T_{ij}$ and $D_o:=\sum_{(i,j)\in A_o^D}t^D_{ij}$, so that $c_o=\max\{T_o,D_o\}$.
For a combined arc $(i_o,j_o)$, both arc sets equal $\{(i_o,j_o)\}$, $I_o=\emptyset$, and $c_o=t^T_{i_oj_o}$ because $t^D_{i_oj_o}\le t^T_{i_oj_o}$.

As in \citet{agatz2018optimization}, let $O(p)$ be the set of operations containing node $p$, and let $O^-(p)$ and $O^+(p)$ be the sets of operations starting and ending at $p$, respectively.
For a node set $S\subseteq\Nc_0$, define $O^-(S):=\{o\in O:i_o\in S,\ j_o\notin S\}$ and $O^+(S):=\{o\in O:i_o\notin S,\ j_o\in S\}$.
Thus the superscripts $-$ and $+$ denote outgoing and incoming operations, respectively, following their convention.
To distinguish service within an operation, we extend this notation by defining $O^{\mathrm{int}}(p):=O(p)\setminus\bigl(O^-(p)\cup O^+(p)\bigr)$ for $p\in\Nc$.
We further define $O^T(p):=\{o\in O:p\in I_o\}$ and $O^D(p):=\{o\in O:k_o=p\}$.
The sets $O^T(p)$ and $O^D(p)$ partition $O^{\mathrm{int}}(p)$.
The operation formulation adapted to our setting is
\begin{mini!}|l|<b>
  {}{\sum_{o\in O}c_ox_o}{}{\text{(\textsc{OF})}\quad}\label{eq:operation_obj}
  \addConstraint{\sum_{o\in O^{\mathrm{int}}(p)}x_o+y_p=1,}{}{p\in\Nc}\label{eq:operation_cover}
  \addConstraint{\sum_{o\in O^-(p)}x_o=\sum_{o\in O^+(p)}x_o=y_p,}{}{p\in\Nc}\label{eq:operation_degree}
  \addConstraint{\sum_{o\in O^-(0)}x_o=\sum_{o\in O^+(0')}x_o=1}{}{}\label{eq:operation_depot}
  \addConstraint{\sum_{o\in O^+(S)}x_o\ge y_p,}{}{\emptyset\ne S\subseteq\Nc,\ p\in S}\label{eq:operation_sec}
  \addConstraint{x_o\in\{0,1\},}{}{o\in O}\label{eq:operation_binary}
  \addConstraint{y_p\in\{0,1\},}{}{p\in\Nc.}\label{eq:operation_combined}
\end{mini!}
Constraint~\eqref{eq:operation_cover} assigns each customer a unique service mode.
Constraints~\eqref{eq:operation_degree} give each combined customer exactly one incoming and one outgoing selected operation and prohibit operations from starting or ending at other customers.
Constraints~\eqref{eq:operation_depot} and~\eqref{eq:operation_sec} connect the selected operations into a path from $0$ to $0'$ through all selected combined customers.
The feasible solutions of (\textsc{OF}) are in one-to-one correspondence with the TSP-D tours represented by $W_\TSPD$.

\subsection{Valid inequalities}\label{subsec:val}
\citet{agatz2018optimization} introduced the subtour elimination inequalities \eqref{eq:operation_sec} for the operation formulation.
These inequalities require at least one selected operation to enter any customer set that contains a combined node.

The TSP-D shares a fundamental feature with the prize-collecting TSP (PCTSP).
In the PCTSP, a tour may skip customers provided that it collects at least a prescribed total prize \citep{Balas89a}.
Likewise, in the TSP-D, each vehicle's path excludes the customers served exclusively by the other vehicle.
Building on this connection, \citet{pub:44107} introduced comb inequalities for the TSP-D operation formulation that resemble the PCTSP blossom inequalities of \citet{Berube}.
The same study also adapted logical inequalities for the orienteering problem to the TSP-D.

The orienteering problem (OP), formalized by \citet{Tsiligirides84}, also has a close connection with the TSP-D in the sense that customer nodes in an OP solution are also partitioned into visited and unvisited nodes.
Recently, this line of research has been extended to drone-assisted settings. 
In particular, the orienteering problem with multiple drones (OP-mD), in which a truck and multiple drones cooperate to collect prizes within a given time budget, was introduced by \citet{Morandi24}. 
In the same work, subtour elimination inequalities for the OP-mD were introduced, together with a B\&C algorithm that exploits a heuristic separation routine for the corresponding cuts.

Owing to the TSP-D's connections with the PCTSP and the OP, cut-set inequalities \citep{taccari2016elementary} are commonly used in the TSP-D literature.
For a truck carrying multiple heterogeneous drones, \citet{kang2021exact} used these inequalities in their logic-based Benders master problem. 
Their cut generalizes the classical subtour elimination constraint by replacing its right-hand side with the truck's outdegree at a customer in the set, indicating whether the truck visits that customer.
\citet{elAdle2021parcel} strengthened a 0-1 MILP for the TSP-D with cut-set inequalities that enforce the connectivity of the truck route and of the drone path to every node they visit.
\begin{definition}[\citealp{elAdle2021parcel}]
Consider the complete digraph on $\Nc\cup\{0\}$.
For $i\in\Nc$ and $\Sc\subsetneq\Nc\cup\{0\}$ with $0\in\Sc$ and $i\notin\Sc$, the \emph{cut-set inequalities} for the truck and the drone are
\begin{align}
\sum_{(k,l)\in\delta^+(\Sc)} x_{kl} &\ge w_i, \label{eq:cutset_truck}\\
\sum_{(k,l)\in\delta^+(\Sc)} y_{kl} &\ge \sum_{(i,j)\in\delta^+(i)} y_{ij}. \label{eq:cutset_drone}
\end{align}
\end{definition}
Here, $x_{kl}$ and $y_{kl}$ indicate whether the truck and the drone, respectively, travel along arc $(k,l)$, and $w_i$ indicates whether the truck visits node $i$.
Similar to the generalized subtour elimination inequalities for the PCTSP and the OP \citep{laporte1986generalized, Berube, fischetti1998orienteering}, these cut-set inequalities show that the number of arcs of each vehicle leaving a set depends on whether the vehicle visits the corresponding node.
Notably, \eqref{eq:cutset_truck} and \eqref{eq:cutset_drone} are similar to the truck- and drone-subtour elimination inequalities in Proposition~\ref{prop:tseidsei_val}, which require the truck and the drone, respectively, to leave a set of customers whenever they visit a node in it.
\citet{elAdle2021parcel} separated their cut-set inequalities by maximum-flow computations at the root node.

Several other studies have strengthened MILP formulations of the TSP-D and its variants with problem-specific valid inequalities.
In the B\&C algorithm of \citet{schermer2020branch}, the big-$M$ temporal constraints are dropped, and operation-based optimality cuts are added at integer incumbents; each cut bounds from below the time that the earlier-arriving vehicle waits for the other at the end node of an operation whenever this operation is selected.
For the flying sidekick TSP, \citet{dellamico2021drone} proposed inequalities that eliminate crossing and backward drone sorties along the truck path, together with the classical subtour elimination inequalities on the truck arcs.
\citet{cavani2021exact} proposed several families of valid inequalities for the TSP with multiple drones, including lower bounds on the number of customers served by the truck and on the makespan, too-short path cuts, and lifted generalized subtour elimination inequalities adapted from those for selective TSP variants, and embedded them in a B\&C algorithm.

Subtour elimination inequalities and their generalizations are repeatedly introduced in the TSP-D literature.
This implies that the TSP-D shares a certain polyhedral substructure with other routing problems, in which the connectivity of a single tour is enforced.
In the following section, we show that the ATSP polytope is one such substructure.

\section{Relation to the ATSP polytope}\label{sec:pre}
In this section, we show that the face of $Q_\TSPD$ on which all customers are combined nodes is affinely equivalent to the ATSP polytope.
This equivalence is later used to compute the dimension of the TSP-D convex hull in Section~\ref{sec:dim} and to develop the lifting procedure in Section~\ref{sec:facet}.

Recall that $W_\TSPD$ is the set of incidence vectors of feasible TSP-D tours and that $Q_\TSPD=\conv(W_\TSPD)$.
By $V_{\TSPD}$, we mean $\operatorname{span}\{w-w':w,w'\in W_\TSPD\}$, which we call the \emph{direction space} of $Q_\TSPD$.
Let $W_{\text{Ham}}$ be the set of incidence vectors of directed Hamiltonian paths from $0$ to $0'$ in $\Gc=(\Nc_0,\Ac)$ that visit every customer node exactly once, and let $V_{\text{Ham}}$ be the direction space of $\conv(W_{\text{Ham}})$.
Let $W_{\text{ATSP}}$ denote the set of incidence vectors of the ATSP tours on the complete digraph with node set $\Nc\cup\{0\}$.
Finally, define
\[
\Fc^C:=\{w\in Q_\TSPD: y_i^C=1\ \forall i\in\Nc\}.
\]
Since $y_i^C\le1$ is valid for every customer $i$, fixing $y_i^C=1$ for all $i\in\Nc$ defines a face of $Q_\TSPD$. 
This face is nonempty because it contains every all-combined tour.
For $n\ge4$, a feasible tour with one drone node and all other customers combined lies outside $\Fc^C$, so the face is proper.

\begin{lemma}\label{lem:relations}
The following affine equivalences hold.
\begin{enumerate}[label=(\roman*), ref=(\roman*)]
 \item\label{lem:rel_face_ham}
The polytopes $\Fc^C$ and $\conv(W_{\text{Ham}})$ are affinely equivalent.

\item\label{lem:rel_ham_atsp}
The polytopes $\conv(W_{\text{Ham}})$ and $\conv(W_{\text{ATSP}})$ are affinely equivalent.
\end{enumerate}
\end{lemma}

\begin{proof}
For \ref{lem:rel_face_ham}, define the affine map $\pi(x):=(x,x,\mathbf{0}_n,\mathbf{0}_n,\mathbf{1}_n)$.
Since the vehicles visit combined nodes in the same order, the tours in $\Fc^C$ are exactly the vectors $\pi(x)$ with $x\in W_{\text{Ham}}$.
Thus $\pi$ maps $\conv(W_{\text{Ham}})$ onto $\Fc^C$, and projection onto the truck-arc coordinates gives its inverse.

For \ref{lem:rel_ham_atsp}, relabeling each terminal arc $(i,0')$ as $(i,0)$ induces an invertible linear map that takes $W_{\text{Ham}}$ onto $W_{\text{ATSP}}$, so their convex hulls are affinely equivalent.
\end{proof}

Combining \ref{lem:rel_face_ham} and \ref{lem:rel_ham_atsp} of Lemma~\ref{lem:relations} gives the following result.
\begin{proposition}\label{prop:rel_face_atsp}
The polytopes $\Fc^C$ and $\conv(W_{\text{ATSP}})$ are affinely equivalent.
\end{proposition}

The subtour elimination inequalities are the first facets we transfer by lifting.
For the ATSP polytope on a complete digraph with $\nu\ge5$ nodes, the subtour elimination inequality $x(\gamma(\Sc))\le|\Sc|-1$ defines a facet whenever $2\le|\Sc|\le\nu-2$ \citep{GroetschelPadberg1985}.
By Lemma~\ref{lem:relations}\ref{lem:rel_ham_atsp}, this result carries over to Hamiltonian paths from $0$ to $0'$.
\begin{proposition}\label{prop:ham_sec}
If $n\ge4$ and $\Sc\subseteq\Nc$ satisfies $2\le|\Sc|\le n-1$, then
\[
x(\delta^+(\Sc))\ge1
\]
is facet-defining for $\conv(W_{\text{Ham}})$.
\end{proposition}
\begin{proof}
By the ATSP facet result and Lemma~\ref{lem:relations}\ref{lem:rel_ham_atsp}, $x(\gamma(\Sc))\le|\Sc|-1$ defines a facet of $\conv(W_{\text{Ham}})$, since the arc relabeling leaves all arcs internal to $\Sc\subseteq\Nc$ unchanged.
Summing the out-degree equations over $\Sc$ gives $x(\gamma(\Sc))+x(\delta^+(\Sc))=|\Sc|$, so $x(\delta^+(\Sc))\ge1$ defines the same facet.
\end{proof}

\section{The dimension of $Q_\TSPD$}\label{sec:dim}
We determine the dimension of $Q_\TSPD$ to establish the facet results in Section~\ref{sec:facet}. 
To achieve the goal for the section, we introduce some local adjustments that will serve as our analytical tools.
For each local adjustment, we call the difference between the incidence vectors before and after the adjustment its \emph{adjustment vector}.
We derive a lower bound on the dimension by constructing linearly independent adjustment vectors in $V_\TSPD$. 
The equality constraints satisfied by every feasible tour give a matching upper bound.

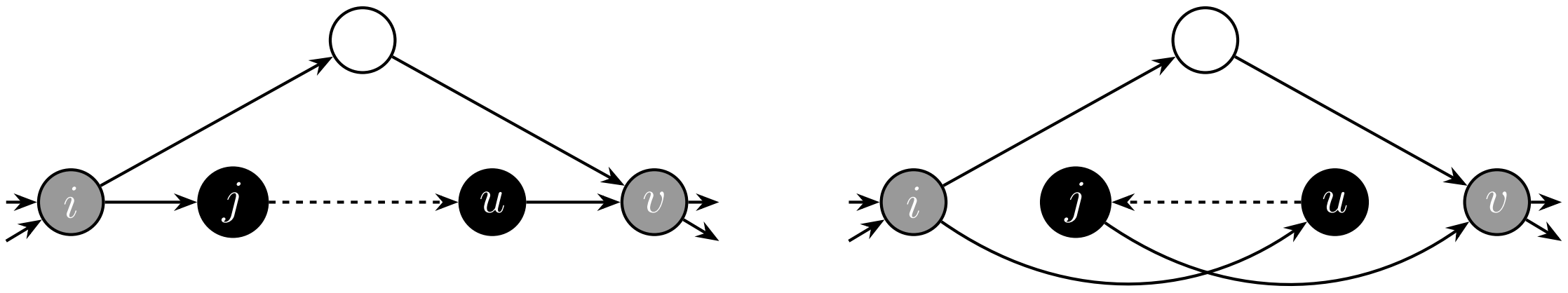
\begin{figure}
    \centering
    \resizebox{0.9\textwidth}{!}{
    \begin{tikzpicture}[
        grayNode/.style={circle, draw=black, fill=gray!80, line width=1.3pt, minimum size=10mm, text=white, font=\huge},
        blackNode/.style={circle, draw=black, fill=black, line width=1.3pt, minimum size=10mm, text=white, font=\huge},
        whiteNode/.style={circle, draw=black, fill=white, line width=1.3pt, minimum size=10mm},
        solidEdge/.style={->, >={Stealth[scale=1.15]}, line width=1.3pt, draw=black},
        dashedEdge/.style={->, >={Stealth[scale=1.15]}, line width=1.3pt, dashed, draw=black}
    ]

        \begin{scope}
            \node[grayNode]  (i1) at (0,0) {$i$};
            \node[blackNode] (j1) at (2.5,0) {$j$};
            \node[blackNode] (u1) at (6.5,0) {$u$};
            \node[grayNode]  (v1) at (9,0) {$v$};
            \node[whiteNode] (w1) at (4.5,2.5) {};

            \draw[solidEdge]  (i1) -- (j1);
            \draw[dashedEdge] (j1) -- (u1);
            \draw[solidEdge]  (u1) -- (v1);
            \draw[solidEdge]  (i1) -- (w1);
            \draw[solidEdge]  (w1) -- (v1);

            \draw[solidEdge] (-1, 0) -- (i1);
            \draw[solidEdge] (-1, -0.6) -- (i1);
            \draw[solidEdge] (v1) -- (10, 0);
            \draw[solidEdge] (v1) -- (10, -0.6);
        \end{scope}

        \begin{scope}[xshift=13cm] 
 
            \node[grayNode]  (i2) at (0,0) {$i$};
            \node[blackNode] (j2) at (2.5,0) {$j$};
            \node[blackNode] (u2) at (6.5,0) {$u$};
            \node[grayNode]  (v2) at (9,0) {$v$};
            \node[whiteNode] (w2) at (4.5,2.5) {};

            \draw[solidEdge]  (i2) to[bend right=35] (u2); 
            \draw[dashedEdge] (u2) -- (j2);              
            \draw[solidEdge]  (j2) to[bend right=35] (v2); 
            \draw[solidEdge]  (i2) -- (w2);
            \draw[solidEdge]  (w2) -- (v2);

            \draw[solidEdge] (-1, 0) -- (i2);
            \draw[solidEdge] (-1, -0.6) -- (i2);
            \draw[solidEdge] (v2) -- (10, 0);
            \draw[solidEdge] (v2) -- (10, -0.6);
        \end{scope}

    \end{tikzpicture}
    }
    \caption{A truck 2-opt adjustment over two non-adjacent arcs, $(i,j)$ and $(u,v)$.}
    \label{fig:truck2opt}
\end{figure}

The \emph{2-opt adjustment} refers to the standard 2-opt operation in the TSP literature.
As illustrated in Figure~\ref{fig:truck2opt}, when $(i, j)$ and $(u, v)$ are two non-adjacent arcs in a path, the 2-opt adjustment removes $(i,j)$ and $(u,v)$, inserts $(i,u)$ and $(j,v)$, and reverses the direction of the intervening subpath from $j$ to $u$.
By \emph{truck 2-opt adjustment}, we mean a 2-opt adjustment that modifies a truck path.
Similarly, by \emph{drone 2-opt adjustment}, we mean a 2-opt adjustment that modifies a drone path.
By its definition, a 2-opt adjustment cannot change the service mode of any node, regardless of whether the 2-opt adjustment is applied to the truck route or the drone route.

A 2-opt adjustment that reverses a single intervening arc is called an \emph{atomic 2-opt adjustment}.
Such an adjustment induces an \emph{adjacent transposition} of the customer sequence, where an adjacent transposition exchanges two consecutive elements of a permutation and leaves all other elements in place \citep{Johnson63}.
\begin{proposition}\label{prop:min2opt}
Every adjacent transposition of the customer sequence on a path from $0$ to $0'$ is an atomic 2-opt adjustment, including transpositions involving the first or last customer.
\end{proposition}
\begin{proof}
Let $j$ and $k$ be consecutive customers, and let $i$ precede $j$ and $l$ follow $k$, allowing $i=0$ and $l=0'$.
The 2-opt adjustment on $(i,j)$ and $(k,l)$ replaces $i\to j\to k\to l$ by $i\to k\to j\to l$.
\end{proof}
Since adjacent transpositions generate all permutations \citep{Johnson63}, any two paths from $0$ to $0'$ visiting the same customers exactly once are connected by a finite sequence of atomic 2-opt adjustments.
For two TSP-D tours with the same service modes, this result applies separately to the truck paths and the drone paths.
 
\emph{Path contraction} means removing a node from a Hamiltonian path.
Let $i\to k\to j$ be a subpath with three distinct consecutive nodes, where $i,j\in\Nc_0$ and $k\in\Nc$, in either the truck path or the drone path.
The path contraction adjustment removes arcs $(i, k)$ and $(k, j)$, and adds a new arc $(i, j)$.
A \emph{path extension} is the exact reverse; we insert a node into a Hamiltonian path.
A \emph{service mode switch} changes the service mode assigned to a customer $k\in\Nc$.
Here, let $k$ be the pivot node of the adjustment.
Note that a path contraction (extension) and a service mode switch should always occur concurrently over the same pivot node to maintain the structure of both paths.
For instance, suppose a TSP-D tour contains three consecutive nodes $i\to k\to j$ in the truck path with $k\in\Nc$ a truck node, and we then perform a drone path extension on pivot node $k$.
After the extension, $k$ must be converted to a combined node since the drone path also covers it.

\begin{figure}
    \centering

    \tikzset{
        gNode/.style={circle, draw=black, fill=gray!80, line width=1.3pt, minimum size=11mm, text=white, font=\huge},
        wNode/.style={circle, draw=black, fill=white, line width=1.3pt, minimum size=11mm, text=black, font=\huge},
        bNode/.style={circle, draw=black, fill=black, line width=1.3pt, minimum size=11mm, text=white, font=\huge},
        blankNode/.style={circle, draw=black, fill=gray!80, line width=1.3pt, minimum size=11mm},
        arr/.style={->, >={Stealth[scale=1.15]}, line width=1.7pt, draw=black}
    }

    \begin{subfigure}[t]{0.3\textwidth} 
        \centering
        \resizebox{\linewidth}{!}{
        \begin{tikzpicture}
            \path[use as bounding box] (-1.9,-5.2) rectangle (7.7,3.1);

            \node[gNode] (i1) at (0,0) {$i$};
            \node[wNode] (k1) at (3,2.5) {$k$};
            \node[gNode] (v1) at (6,0) {$j$};

            \draw[arr] (i1) -- (k1);
            \draw[arr] (k1) -- (v1);
            \draw[arr] (i1) -- (v1);

            \draw[arr] (i1.180) ++(-1.5,0) -- (i1.180);         
            \draw[arr] (i1.225) ++(-1.2,-0.8) -- (i1.225);     
            \draw[arr] (v1.0) -- ++(1.5,0);                       
            \draw[arr] (v1.315) -- ++(1.2,-0.8);

            \node[gNode] (i2) at (0,-4.5) {$i$};
            \node[gNode] (k2) at (3,-4.5) {$k$};
            \node[gNode] (j2) at (6,-4.5) {$j$};

            \draw[arr] (i2.20) -- (k2.160);
            \draw[arr] (i2.-20) -- (k2.-160);
            \draw[arr] (k2.20) -- (j2.160);
            \draw[arr] (k2.-20) -- (j2.-160);

            \draw[arr] (i2.160) ++(-1.5,0) -- (i2.160);
            \draw[arr] (i2.200) ++(-1.5,0) -- (i2.200);
            \draw[arr] (j2.20) -- ++(1.5,0);
            \draw[arr] (j2.-20) -- ++(1.5,0);
        \end{tikzpicture}
        }
        \vspace{0.04cm}
        \caption{A type-I adjustment with $k$ as the pivot node.}
        \label{fig:type1}
    \end{subfigure}
    \hspace{2.0cm}
    \begin{subfigure}[t]{0.3\textwidth}
        \centering
        \resizebox{\linewidth}{!}{
        \begin{tikzpicture}
            \path[use as bounding box] (-1.9,-5.2) rectangle (7.7,3.1);
    
            \node[gNode]     (i1) at (0,0) {$i$};
            \node[wNode]     (j1) at (3,2.5) {$j$};
            \node[bNode]     (k1) at (3,0) {$k$};
            \node[blankNode] (v1) at (6,0) {};

            \draw[arr] (i1) -- (j1);
            \draw[arr] (j1) -- (v1);
            \draw[arr] (i1) -- (k1);
            \draw[arr] (k1) -- (v1);

            \draw[arr] (i1.180) ++(-1.5,0) -- (i1.180);
            \draw[arr] (i1.225) ++(-1.2,-0.8) -- (i1.225);
            \draw[arr] (v1.0) -- ++(1.5,0);
            \draw[arr] (v1.315) -- ++(1.2,-0.8);

            \node[gNode]     (i2) at (0,-4.5) {$i$};
            \node[wNode]     (j2) at (3,-2) {$j$};
            \node[gNode]     (k2) at (3,-4.5) {$k$};
            \node[blankNode] (v2) at (6,-4.5) {};

            \draw[arr] (i2.20) -- (k2.160);
            \draw[arr] (i2.-20) -- (k2.-160);
            \draw[arr] (k2) -- (j2);
            \draw[arr] (j2) -- (v2);
            \draw[arr] (k2) -- (v2);

            \draw[arr] (i2.160) ++(-1.5,0) -- (i2.160);       
            \draw[arr] (i2.225) ++(-1.2,-0.8) -- (i2.225);    
            \draw[arr] (v2.0) -- ++(1.5,0);                  
            \draw[arr] (v2.315) -- ++(1.2,-0.8);           
        \end{tikzpicture}
        }
        \vspace{0.04cm}
        \caption{A type-II adjustment with $k$ as the pivot node.}
        \label{fig:type2}
    \end{subfigure}
    
    \caption{Type-I and type-II adjustments.}
    \label{fig:localadj}
\end{figure}
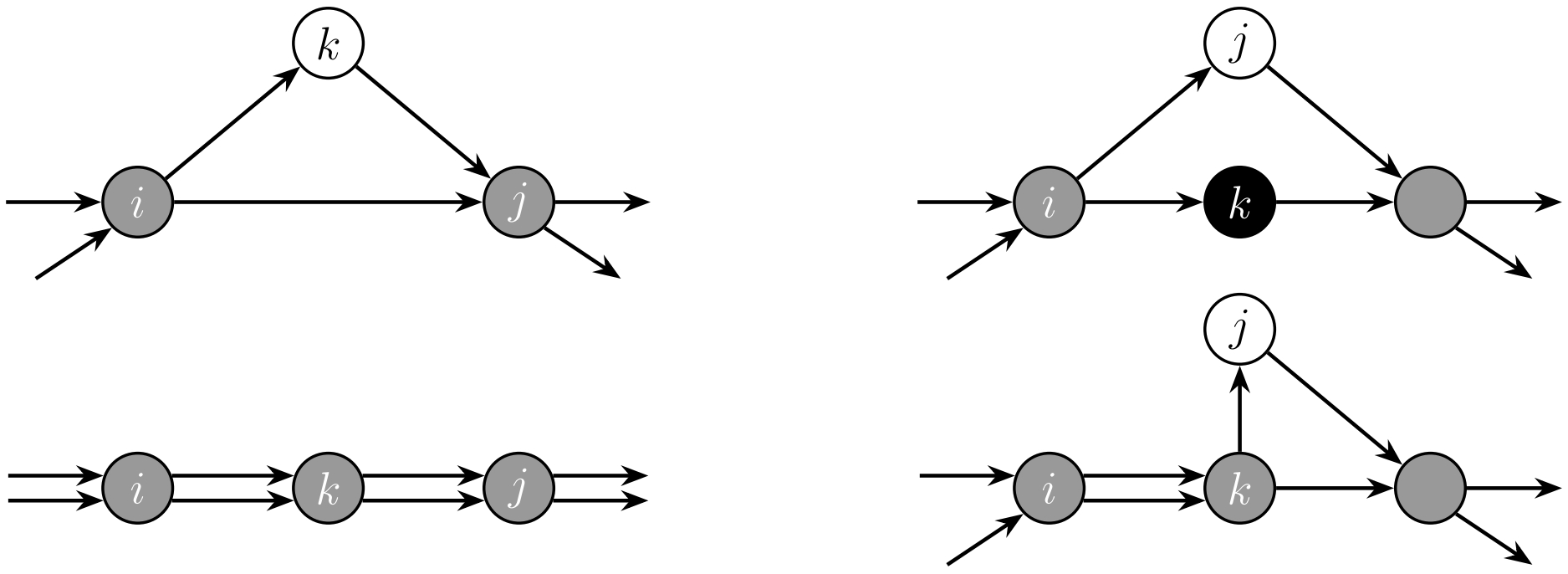

We define two additional adjustments, which are illustrated in Figure~\ref{fig:localadj}.
These adjustments are represented by feasible combinations of truck- and drone-path contraction (extension) and service mode switching.
For a pivot node $k\in\Nc$ used for service mode switching,
\begin{itemize}
  \item a \emph{type-I adjustment} is a combination of a truck path extension (or contraction) and a drone-to-combined (or combined-to-drone) mode switch.
  \item a \emph{type-II adjustment} is a combination of a drone path extension (or contraction) and a truck-to-combined (or combined-to-truck) mode switch.
\end{itemize}

In the following argument, we show that the adjustment vectors of the predefined tour adjustments are contained in $V_{\TSPD}$, and that a linearly independent subset of these vectors gives a tight lower bound on the dimension of $Q_\TSPD$.
\begin{proposition}\label{prop:dim_lb}
$\dim(Q_\TSPD) \ge 2n^2-2$ holds when $n\ge 4$.
\end{proposition}

\begin{proof}
Consider any atomic truck 2-opt adjustment that converts a subpath $i\to j\to k\to l$ of a path in $W_{\text{Ham}}$ into $i\to k\to j\to l$, where $i,l\in\Nc_0$ and $j,k\in\Nc$, and let $\chi^T_{i,j\to k,l}\in\{-1,0,1\}^{|\Ac|}$ be its adjustment vector, i.e., the incidence vector of $i\to j\to k\to l$ minus that of $i\to k\to j\to l$.
Since $n\ge4$, $i=0$ and $l=0'$ do not hold simultaneously.
First, suppose that there exists $d\in\Nc\setminus\{i,j,k,l\}$; this holds if $i=0$, if $l=0'$, or if $n\ge5$.
Set $j$ and $k$ as truck nodes, $d$ as a drone node, and every other customer node as a combined node.
Let $\hat{w}\in W_\TSPD$ be the tour whose truck path visits $\Nc\setminus\{d\}$ and contains the subpath $i\to j\to k\to l$, and whose drone path is obtained from the truck path by replacing $j\to k$ with $d$, so that it contains $i\to d\to l$.
The truck nodes $j$ and $k$ lie between $i$ and $l$, where the drone visits $d$, and the drone path contains $n-2\ge2$ customer nodes, so it does not violate \eqref{eq:1l}.
Let $\hat{w}'\in W_\TSPD$ be the tour obtained from $\hat{w}$ by replacing the truck subpath $i\to j\to k\to l$ with $i\to k\to j\to l$, while keeping the drone path and service mode assignments unchanged.
Then $\hat{w} - \hat{w}' = \left(\chi^T_{i,j\to k,l}, 0_{|\Ac|}, 0_{n}, 0_{n}, 0_{n}\right)$.
Otherwise, $n=4$ and $i,l\in\Nc$, so that $\Nc=\{i,j,k,l\}$ and no such $d$ exists.
In this case, expanding each adjustment vector into the unit vectors of its six arcs shows that $\chi^T_{i,j\to k,l}=\chi^T_{0,i\to j,k}-\chi^T_{0,i\to j,l}-\chi^T_{0,i\to k,j}+\chi^T_{0,i\to k,l}$, where for each vector on the right-hand side the remaining customer node plays the role of $d$.
Thus every atomic truck 2-opt vector, placed in the $x^T$ coordinates with zeros elsewhere, lies in $V_\TSPD$.
Let $\Gamma_{\text{2opt}}^T$ be the set of all truck 2-opt adjustment vectors, that is, the differences of the incidence vectors of two paths in $W_{\text{Ham}}$ that differ by one 2-opt adjustment.
By Proposition~\ref{prop:min2opt}, each truck 2-opt vector is a sum of atomic ones, so the same conclusion holds for every vector in $\Gamma_{\text{2opt}}^T$.
Let us analyze the dimension of $\operatorname{span}\left(\Gamma_{\text{2opt}}^T \right)$.
Since each truck 2-opt vector is itself the difference of two Hamiltonian path incidence vectors, we have $\operatorname{span}(\Gamma_{\text{2opt}}^T) \subseteq V_{\text{Ham}}$.
Conversely, by Proposition~\ref{prop:min2opt}, any two Hamiltonian paths can be connected by a finite sequence of 2-opt operations, so their difference lies in $\operatorname{span}(\Gamma_{\text{2opt}}^T)$, giving $V_{\text{Ham}} \subseteq \operatorname{span}(\Gamma_{\text{2opt}}^T)$.
Hence $\operatorname{span}(\Gamma_{\text{2opt}}^T) = V_{\text{Ham}}$, and $\dim\left(\operatorname{span}(\Gamma_{\text{2opt}}^T)\right) = \dim(V_{\text{Ham}})$.

It remains to compute $\dim(V_{\text{Ham}})$.
By Lemma~\ref{lem:relations}\ref{lem:rel_ham_atsp}, $\conv(W_{\text{Ham}})$ and $\conv(W_{\text{ATSP}})$ are affinely equivalent and therefore have the same dimension.
Since the ATSP polytope on a complete digraph with $\nu\ge3$ nodes has dimension $\nu(\nu-1)-2\nu+1$ \citep{Grotschel1977}, applying this with $\nu=n+1$ gives $\dim(V_{\text{Ham}}) = n(n+1) - 2(n+1) + 1 = n^2 - n - 1$.
Therefore, $\dim\left( \operatorname{span}\left(\Gamma_{\text{2opt}}^T \right) \right) = n^2 -n -1$.

Let $\Gamma_{\text{2opt}}^D$ be the set of drone 2-opt adjustment vectors on paths in $W_{\text{Ham}}$. 
In arc coordinates, it spans the same space $V_{\text{Ham}}$ as $\Gamma_{\text{2opt}}^T$.
For $x,x'\in W_{\text{Ham}}$, set $v=x-x'$. 
The difference between the corresponding all-combined tours is $(v,v,0_n,0_n,0_n)\in V_\TSPD$.
The truck result above gives $(v,0_{|\Ac|},0_n,0_n,0_n)\in V_\TSPD$. 
Subtracting this vector gives $(0_{|\Ac|},v,0_n,0_n,0_n)\in V_\TSPD$.
Thus the drone 2-opt vectors in the $x^D$ coordinates also span a subspace of $V_\TSPD$ of dimension $n^2-n-1$.

For each $\kappa\in\{T,D\}$, choose a basis of $\operatorname{span}(\Gamma_{\text{2opt}}^\kappa)$ from $\Gamma_{\text{2opt}}^\kappa$. Let $\mathcal B^\kappa$ consist of these $n^2-n-1$ basis vectors placed in the $x^\kappa$ coordinates with zeros elsewhere.

For each pivot $k\in\Nc$, fix a feasible tour $\hat{w}$ in which $k$ is the only drone node and all other customers are combined. If the drone visits $i\to k\to j$, the truck traverses $(i,j)$.
Let $\hat{w}'\in W_\TSPD$ be the tour where $k$ is switched to a combined node, the truck arc $(i,j)$ is replaced by $(i,k)$ and $(k,j)$, and all other arcs and service modes remain unchanged.
Then $\hat{w} - \hat{w}' = \chi^k_{\text{type-I}}$, the adjustment vector of the type-I adjustment with pivot $k$.
Hence $\chi^k_{\text{type-I}}\in \operatorname{span}\{w-w': w,w'\in W_\TSPD \}$.
Let $\Gamma_{\text{type-I}} = \{\chi^k_{\text{type-I}}: k\in\Nc\}$.

For each pivot $k\in\Nc$, choose $j\in\Nc\setminus\{k\}$ and fix a feasible tour $\hat{w}$ in which $k$ is the only truck node, $j$ is the only drone node, and all other customers are combined.
In the operation, the truck and drone paths serving $k$ and $j$ are $i\to k\to l$ and $i\to j\to l$, respectively.
Let $\hat{w}'\in W_\TSPD$ be the tour where $k$ is switched to a combined node, the drone arc $(i,j)$ is replaced by $(i,k)$ and $(k,j)$, and all other arcs and service modes remain unchanged.
Then $\hat{w} - \hat{w}' = \chi^k_{\text{type-II}}$, the adjustment vector of the type-II adjustment with pivot $k$.
Hence $\chi^k_{\text{type-II}}\in \operatorname{span}\{w-w': w,w'\in W_\TSPD \}$.
Let $\Gamma_{\text{type-II}} = \{\chi^k_{\text{type-II}}: k\in\Nc\}$.

Let $\Gamma=\mathcal B^T\cup\mathcal B^D\cup\Gamma_{\text{type-I}}\cup\Gamma_{\text{type-II}}\subseteq V_\TSPD$.
Consider a linear combination of the vectors in $\Gamma$ that equals zero.
For each $k\in\Nc$, the $y^D_k$ and $y^T_k$ coordinates imply that the coefficients of $\chi^k_{\text{type-I}}$ and $\chi^k_{\text{type-II}}$, respectively, are zero.
The remaining coefficients vanish because $\mathcal B^T$ and $\mathcal B^D$ are bases supported on disjoint sets of arc coordinates.
Thus the vectors in $\Gamma$ are linearly independent, and
\[
\dim(Q_\TSPD)\ge\dim(\operatorname{span}(\Gamma))=2(n^2-n-1)+2n=2n^2-2.
\]
\end{proof}

By constructing $2n^2-2$ linearly independent vectors from $V_\TSPD$ using 2-opt, type-I, and type-II adjustments, we obtained the lower bound $\dim(Q_\TSPD)\ge 2n^2-2$.
We can further show that this lower bound is also an upper bound. 
Indeed, once the upper bound is established, the linearly independent adjustment vectors constructed in the proof of Proposition~\ref{prop:dim_lb} form a basis of $V_\TSPD$.
The following theorem is the main result of this section.

\begin{theorem}\label{thm:dimof(Q)}
When $n\ge4$, the dimension of $Q_\TSPD$ is $2n^2-2$.
\end{theorem}
\begin{proof}
The ambient dimension of $Q_\TSPD$ is $2|\Ac| +3 n=2n^2+5n$, since $|\Ac|=n^2+n$.
Every point of $Q_\TSPD$ satisfies the equations \eqref{eq:1b}--\eqref{eq:1h}, so it suffices to show that their coefficient matrix has rank at least $5n+2$.
By \eqref{eq:1b} and \eqref{eq:1c}, the truck equations \eqref{eq:1b}--\eqref{eq:1d} span the same space as the $2n+2$ equations
\[
x^T(\delta^+(i))=y^T_i+y^C_i,\quad x^T(\delta^-(i))=y^T_i+y^C_i\quad(i\in\Nc),\qquad x^T(\delta^+(0))=1,\quad x^T(\delta^-(0'))=1.
\]
Restricted to the $x^T$ coordinates, their coefficient matrix is the vertex-edge incidence matrix of the bipartite graph whose vertex classes are the tails $\Nc\cup\{0\}$ and the heads $\Nc\cup\{0'\}$ and whose edges are the arcs of $\Ac$.
This graph is connected for $n\ge2$, so the incidence matrix has rank $(2n+2)-1=2n+1$, and we can choose $2n+1$ truck equations that are linearly independent on the $x^T$ coordinates alone.
Likewise, we can choose $2n+1$ drone equations from \eqref{eq:1e}--\eqref{eq:1g} that are linearly independent on the $x^D$ coordinates.
Consider a vanishing linear combination of these $4n+2$ equations and the $n$ equations \eqref{eq:1h}.
Only the truck equations have nonzero $x^T$ coordinates, so their coefficients vanish; for the same reason, so do those of the drone equations.
Each equation \eqref{eq:1h} for $i\in\Nc$ is then the only remaining one with a nonzero $y^D_i$ coordinate, so its coefficient vanishes as well.
Hence the $5n+2$ equations are linearly independent, and
$\dim(Q_\TSPD)\le 2n^2+5n-(5n+2) = 2n^2-2$.
Combining this upper bound with Proposition~\ref{prop:dim_lb} gives $\dim(Q_\TSPD)=2n^2-2$.
\end{proof}

For any two feasible TSP-D tours $w,w'\in W_\TSPD$, the difference $w'-w$ is a linear combination of adjustment vectors of 2-opt, type-I, and type-II adjustments.
This follows immediately from $\operatorname{span}(\Gamma)=V_\TSPD$.
This analysis not only determines the dimension of the TSP-D polytope but also identifies a minimal set of local adjustment directions that spans the direction space of $Q_\TSPD$.

\section{Facets of $Q_\TSPD$}\label{sec:facet}

We introduce five families of valid inequalities for $Q_\TSPD$ and show that they define facets of the polytope.
The families are the truck-subtour elimination inequalities (TSEIs), drone-subtour elimination inequalities (DSEIs), drone-star truck-subtour elimination inequalities (DTSEIs), truck-comb inequalities (TCIs), and drone-comb inequalities (DCIs). 
Each DTSEI has an out-star form and an in-star form, which we denote by DTSEI$^+$ and DTSEI$^-$, respectively.

As a consequence of Proposition~\ref{prop:rel_face_atsp}, every facet of the ATSP polytope corresponds to a facet of $\Fc^C$.
Every facet of $\Fc^C$ is the intersection of $\Fc^C$ with some facet of $Q_\TSPD$.
We construct such facets of $Q_\TSPD$ by lifting the subtour elimination inequalities of Proposition~\ref{prop:ham_sec} and the ATSP comb inequalities of \citet{Fischetti91}.

Not every facet of $Q_{\TSPD}$ is a lifting of a facet of $\mathcal{F}^C$. 
The DTSEIs are such facets.
They originate from the synchronization structure of the TSP-D, in which every drone arc has an endpoint visited by the truck.
Since this rendezvous requirement is specific to the TSP-D and is not imposed in the ATSP, the DTSEIs have properties distinct from those of the facet-defining inequalities lifted from the ATSP polytope.

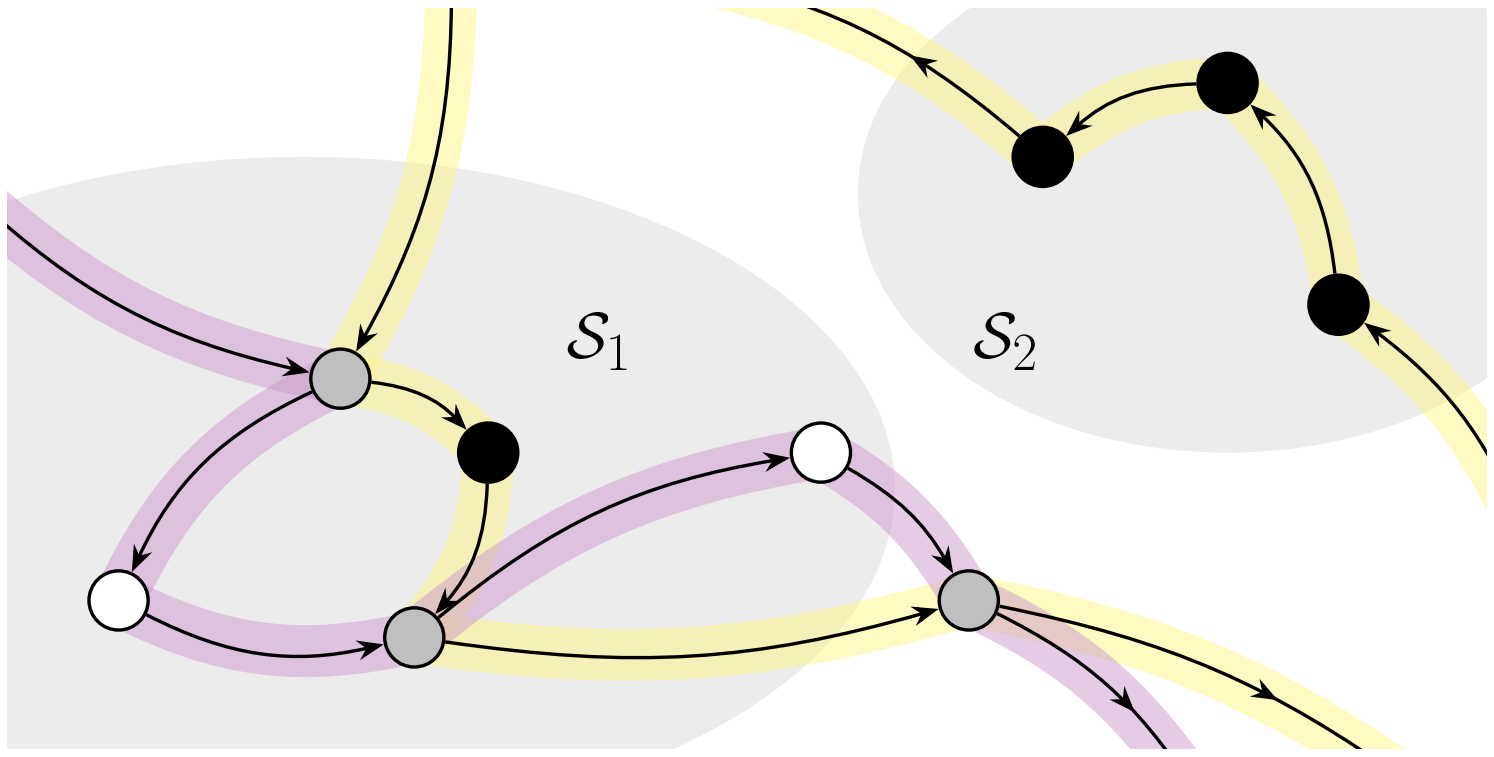
\begin{figure}
    \centering
    
    \resizebox{0.6\textwidth}{!}{
        \begin{tikzpicture}
            \tikzset{
                comboNode/.style={circle, draw=black, fill=gray!50, line width=1.3pt, minimum size=8mm, font=\Large},
                truckNode/.style={circle, draw=black, fill=black, line width=1.3pt, minimum size=8mm, text=white, font=\Large},
                droneNode/.style={circle, draw=black, fill=white, line width=1.3pt, minimum size=8mm, font=\Large},
                truckShade/.style={draw=yellow!60, line width=20pt, opacity=0.5},
                droneShade/.style={draw=violet!40, line width=20pt, opacity=0.5},
                arrowPath/.style={->, >={Stealth[scale=1.15]}, line width=1.3pt, draw=black},
                midArrow/.style={
                    draw=black, line width=1.3pt,
                    postaction={decorate},
                    decoration={markings, mark=at position #1 with {\arrow{Stealth[scale=1.15]}}}
                },
                midArrow/.default=0.65
            }

            \clip (-10, -5) rectangle (10, 5);
            \fill[gray!15] (-6, -1.5) ellipse (8cm and 4.5cm);
            \node at (-2, 0.5) {\Huge $\mathcal{S}_1$};
            \fill[gray!15] (6.5, 2.5) ellipse (5cm and 3.5cm);
            \node at (3.5, 0.5) {\Huge $\mathcal{S}_2$};

            \draw[truckShade] (-4, 5.5) to[bend left=15] (-5.5, 0); 
            \draw[truckShade] (-5.5, 0) to[bend left=20] (-3.5, -1); 
            \draw[truckShade] (-3.5, -1) to[bend left=20] (-4.5, -3.5); 
            \draw[truckShade] (-4.5, -3.5) to[bend right=12] (3, -3);
            \draw[truckShade] (3, -3) to[bend left=12] (9, -5.5);
            
            \draw[truckShade] (10.5, -2) to[bend right=15] (8, 1); 
            \draw[truckShade] (8, 1) to[bend right=20] (6.5, 4); 
            \draw[truckShade] (6.5, 4) to[bend right=20] (4, 3); 
            \draw[truckShade] (4, 3) to[bend right=15] (-1, 5.5); 
      
            \draw[droneShade] (-10.5, 2.5) to[bend right=15] (-5.5, 0); 
            \draw[droneShade] (-5.5, 0) to[bend right=20] (-8.5, -3); 
            \draw[droneShade] (-8.5, -3) to[bend right=20] (-4.5, -3.5); 
            \draw[droneShade] (-4.5, -3.5) to[bend left=15] (1, -1); 
            \draw[droneShade] (1, -1) to[bend left=15] (3, -3); 
            \draw[droneShade] (3, -3) to[bend left=15] (6, -5.5); 

            \node[comboNode] (C1) at (-5.5, 0) {};
            \node[droneNode] (D1) at (-8.5, -3) {};
            \node[truckNode] (T1) at (-3.5, -1) {};
            \node[comboNode] (C2) at (-4.5, -3.5) {};

            \node[droneNode] (Dmid) at (1, -1) {};
            \node[comboNode] (Cmid) at (3, -3) {};

            \node[truckNode] (T2) at (8, 1) {};
            \node[truckNode] (T3) at (6.5, 4) {};
            \node[truckNode] (T4) at (4, 3) {};

            \draw[arrowPath] (-10.5, 2.5) to[bend right=15] (C1); 
            \draw[arrowPath] (-4, 5.5) to[bend left=15] (C1); 
            \draw[arrowPath] (10.5, -2) to[bend right=15] (T2); 
            
            \draw[arrowPath] (C1) to[bend right=20] (D1);
            \draw[arrowPath] (C1) to[bend left=20] (T1);
            
            \draw[arrowPath] (D1) to[bend right=20] (C2);
            \draw[arrowPath] (T1) to[bend left=20] (C2);

            \draw[arrowPath] (C2) to[bend left=15] (Dmid); 
            
            \draw[arrowPath] (Dmid) to[bend left=15] (Cmid);
            
            \draw[arrowPath] (T2) to[bend right=20] (T3);
            \draw[arrowPath] (T3) to[bend right=20] (T4);

            \draw[arrowPath] (C2) to[bend right=12] (Cmid);
            \draw[midArrow=0.65] (Cmid) to[bend left=12] (9, -5.5);
            \draw[midArrow=0.65] (Cmid) to[bend left=15] (6, -5.5); 
            \draw[midArrow=0.35] (T4) to[bend right=15] (-1, 5.5); 

        \end{tikzpicture}
        }
    \caption{A feasible TSP-D tour and node subsets, $\Sc_1$ and $\Sc_2$.}
   \label{fig:tsei_dsei}

\end{figure}

\paragraph{Truck- and drone-subtour elimination inequalities}

Now, we introduce two subtour elimination inequality families for the truck and the drone.
See Figure~\ref{fig:tsei_dsei}.
In the figure, the truck, drone, and combined nodes are colored in black, white, and gray, respectively.
Since all three types of nodes are present in $\Sc_1$, the truck path and the drone path, which are highlighted in yellow and purple, respectively, should enter and leave $\Sc_1$ at least once.
In contrast, in $\Sc_2$, since there are only truck nodes, only the truck path enters and leaves the set.
For any customer set $\Sc\subseteq\Nc$, a vehicle that visits a customer in $\Sc$ must both enter and leave $\Sc$, since the two depots lie outside the set.
By \eqref{eq:1k}, no two drone nodes are consecutive on the drone path. 
Hence the number of drone nodes is at most one more than the number of combined customers.
Since these two service modes are disjoint, $\sum_{i\in\Nc}y^D_i\le 1+\sum_{i\in\Nc}y^C_i\le 1+n-\sum_{i\in\Nc}y^D_i$. 
Thus, a feasible tour contains at most $\ceil{n/2}$ drone nodes.
Consequently, every set $\Sc\subseteq\Nc$ with $|\Sc|\ge\ceil{n/2}+1$ contains a customer visited by the truck. 
\begin{proposition}\label{prop:tseidsei_val}
Let $\emptyset\neq\Sc\subseteq\Nc$ be proper and $p\in\Sc$. 
The TSEIs and DSEIs are defined, respectively, as
\begin{align}
x^T(\delta^+(\Sc))&\ge
\begin{cases}
y^T_p+y^C_p, & |\Sc|\le\ceil{\frac{n}{2}},\\
1, & |\Sc|\ge\ceil{\frac{n}{2}}+1,
\end{cases}\label{eq:tsei}\\
x^D(\delta^+(\Sc))&\ge y^D_p+y^C_p.\label{eq:dsei}
\end{align}
Both families are valid for $Q_\TSPD$.
\end{proposition}
\begin{proof}
A vehicle that visits $p\in\Sc$ must leave $\Sc$ to reach $0'$.
Thus $x^\kappa(\delta^+(\Sc))\ge y^\kappa_p+y^C_p$ for $\kappa\in\{T,D\}$.
If $|\Sc|>\ceil{n/2}$, the truck must visit $\Sc$ and therefore uses at least one arc leaving $\Sc$.
\end{proof}

We next show that both the TSEIs and the DSEIs yield facets of $Q_\TSPD$.
Before we establish the main theorem, we introduce some useful lemmas.
Assume $n\ge4$, let $\Sc\subsetneq\Nc$ and $p\in\Sc$ be fixed, let $\kappa\in\{T,D\}$, let $\bar\kappa$ denote the other vehicle, and let $z_1,\ldots,z_m$ be distinct variables among $y^T_i,y^D_i$ $(i\in\Nc)$ with $z_m=y^{\bar\kappa}_p$. Then every feasible tour with $z_m=0$ visits $p$ by its $\kappa$ path, i.e., by its truck path if $\kappa=T$ and by its drone path if $\kappa=D$. For $l=0,\ldots,m$, let
\[
\Fc_l:=\Bcb{w\in Q_\TSPD: z_j=0\text{ for }l<j\le m}.
\]
\begin{lemma}\label{lem:lift_frame}
Suppose that (i) $\Fc_0$ contains $2n^2-2-m$ affinely independent tours with $x^\kappa(\delta^+(\Sc))=1$, and a tour with $x^\kappa(\delta^+(\Sc))\ge2$; and (ii) $z_1=y^D_{k_1}$ for some $k_1\in\Nc$, and $y^D_{k_0}$ is not among $z_1,\ldots,z_m$ for some $k_0\in\Nc$.
Then 
\[
x^\kappa(\delta^+(\Sc))+\lambda z_m\ge1
\]
is facet-defining for $Q_\TSPD$, where $\lambda=1-\min\{x^\kappa(\delta^+(\Sc)):w\in W_\TSPD,\ z_m=1\}$.
\end{lemma}

\begin{lemma}\label{lem:paths}
Let $\Sc\subseteq\Nc$ and $u\in\Nc$ with $\Sc\setminus\{u\}\neq\emptyset$, and let $(i,j)\in\Ac\setminus(\delta^+(u)\cup\delta^-(u))$. There is a path from $0$ to $0'$ that visits every node of $\Nc\setminus\{u\}$ exactly once, traverses $(i,j)$, and has one of the forms
\begin{align*}
&0\to\omega(\Sc\setminus\{u\})\to\omega(\Nc\setminus(\Sc\cup\{u\}))\to0', \tag{a}\\
&0\to\omega(\Nc\setminus(\Sc\cup\{u\}))\to\omega(\Sc\setminus\{u\})\to0'. \tag{b}
\end{align*}
\end{lemma}
The proofs of Lemmas~\ref{lem:lift_frame} and \ref{lem:paths} are given in Appendices~\ref{App:lift_frame} and \ref{App:paths}, respectively.

Lemma~\ref{lem:lift_frame} considers the face $\Fc_0$ obtained by fixing $m$ variables among $y^T_i,y^D_i$ to zero.
By condition (i) of Lemma~\ref{lem:lift_frame}, $\Fc_0$ contains $2n^2-2-m$ affinely independent tours satisfying $x^\kappa(\delta^+(\Sc))\ge1$ at equality.
By condition (ii), each fixed variable can be released by a feasible tour taking it to one, so sequential lifting applies.
Consequently, if those two conditions hold, the subtour elimination inequality of the ATSP lifts to the facet-defining inequality $x^\kappa(\delta^+(\Sc))+\lambda z_m\ge1$ of $Q_\TSPD$.
Lemma~\ref{lem:paths} provides the paths used to construct enough tours in $\Fc_0$ for condition (i).
Using these lemmas, we now prove the following theorem, which establishes the facet-defining properties of the TSEIs and DSEIs.

\begin{theorem}\label{thm:tseidsei_facet}
Let $n\ge4$, $\Sc\subseteq\Nc$, and $p\in\Sc$. The TSEI is facet-defining for $Q_\TSPD$ if $2\le |\Sc| \le n-1$, and the DSEI is facet-defining for $Q_\TSPD$ if $2\le |\Sc| \le n-2$.
\end{theorem}
\begin{proof}
Here we provide the proof for the TSEI case; the proof for the DSEI case is similar and is given in Appendix~\ref{App:tseidsei_facet}.

We apply Lemma~\ref{lem:lift_frame} with $\kappa=T$.
Choose $q\in\Nc\setminus\{p\}$ and $k'\in\Nc\setminus\{p,q\}$.
Let $z_1,\ldots,z_{2n-1}$ be an ordering of the variables $y^T_q$ and $y^T_i,y^D_i$ for $i\in\Nc\setminus\{q\}$, such that $z_1=y^D_{k'}$ and $z_{2n-1}=y^D_p$.
Then $m=2n-1$, every tour with $y^D_p=0$ visits $p$ by its truck path, and
\begin{align*}
\Fc_0&=\Bcb{w\in Q_\TSPD : y^T_q=0,\ y^T_i=y^D_i=0\ \forall i\in\Nc\setminus\{q\}}\\
&=\Bcb{w\in Q_\TSPD : y^T_q=0,\ y^C_i=1\ \forall i\in\Nc\setminus\{q\}}.
\end{align*}
Condition (ii) of Lemma~\ref{lem:lift_frame} holds, since $z_1=y^D_{k'}$ and $y^D_q$ is not among $z_1,\ldots,z_{2n-1}$.

For condition (i) of Lemma~\ref{lem:lift_frame}, first, by Proposition~\ref{prop:ham_sec} and Lemma~\ref{lem:relations}\ref{lem:rel_face_ham}, $\Fc^C\subseteq\Fc_0$ contains $n^2-n-1$ affinely independent tours with $x^T(\delta^+(\Sc))=1$.
Next, for each of the $|\Ac|-|\delta^+(q)|-|\delta^-(q)|=n(n-1)$ arcs $(i,j)$ not incident to $q$, let $\bar{P}^T$ be the path given by Lemma~\ref{lem:paths} with $u=q$. 
Writing $\bar{P}^T$ as $0\to\cdots\to i\to j\to\cdots\to0'$, let the drone path $\bar{P}^D$ be $0\to\cdots\to i\to q\to j\to\cdots\to0'$.

Together, $\bar{P}^T$ and $\bar{P}^D$ form a tour $\hat{w}^{ij}\in\Fc_0$ in which $q$ is the only drone node, and there is no truck node; it is feasible.
Since $\bar{P}^T$ has the form (a) or (b) of Lemma~\ref{lem:paths}, it visits the nonempty set $\Sc\setminus\{q\}$ consecutively and ends at $0'\notin\Sc$; hence, $x^T(\delta^+(\Sc))=1$.
These $(n^2-n-1)+n(n-1)=2n^2-2-m$ tours are affinely independent.
Indeed, $x^T-x^D$ equals $0_{|\Ac|}$ for every tour of $\Fc^C$. For $\hat{w}^{ij}$, it has entry $1$ at $(i,j)$, entries $-1$ at $(i,q)$ and $(q,j)$, and $0$ elsewhere.
Since $(i,j)$ is not incident to $q$ whereas $(i,q)$ and $(q,j)$ are, $\hat{w}^{ij}$ is the only constructed tour with a nonzero $(i,j)$ coordinate in $x^T-x^D$. 
Hence, if $\sum_w c_w\,w=0$ and $\sum_w c_w=0$ for some coefficients $c_w$, then $c_w=0$ for all $\hat{w}^{ij}$, and therefore for the tours of $\Fc^C$ as well.
Since $x^T(\delta^+(\Sc))\ge1$ defines a facet of $\Fc^C$, some tour in $\Fc^C\subseteq\Fc_0$ satisfies $x^T(\delta^+(\Sc))\ge2$.
By Lemma~\ref{lem:lift_frame}, $x^T(\delta^+(\Sc))+\lambda y^D_p\ge1$ is facet-defining for $Q_\TSPD$, where $\lambda=1-\min\{x^T(\delta^+(\Sc)):y^D_p=1\}$.
It remains to evaluate $\lambda$ and identify the resulting inequality with the TSEI.

If $|\Sc|\le\ceil{\frac{n}{2}}$, label the nodes of $\Sc$ as drone nodes $d_1,\ldots,d_{|\Sc|}$ with $d_1=p$, and choose $|\Sc|-1$ nodes of $\Nc\setminus\Sc$ as combined nodes $c_1,\ldots,c_{|\Sc|-1}$. 
This choice is feasible since $|\Nc\setminus\Sc|\ge\floor{\frac{n}{2}}\ge|\Sc|-1$.
Set all remaining nodes in $\Nc\setminus\Sc$ as truck nodes, and let $\Nc^T$ denote this set.
Define the drone path $\bar{P}^D=0\to d_1\to c_1\to d_2\to c_2\to\cdots\to c_{|\Sc|-1}\to d_{|\Sc|}\to0'$, and the truck path $\bar{P}^T=0\to c_1\to c_2\to\cdots\to c_{|\Sc|-1}\to\omega(\Nc^T)\to0'$.
The truck nodes in $\Nc^T$ lie between $c_{|\Sc|-1}$ and $0'$, where the drone visits $d_{|\Sc|}$. Hence, this is a feasible TSP-D tour with $y^D_p=1$.
Its truck path visits no node of $\Sc$, so the minimum is $0$ and $\lambda=1$.

If $|\Sc|\ge\ceil{\frac{n}{2}}+1$, by Proposition~\ref{prop:tseidsei_val}, every feasible tour satisfies $x^T(\delta^+(\Sc))\ge1$. 
The value $1$ is attained by the tour in which $p$ is the only drone node, with truck path $0\to\omega(\Sc\setminus\{p\})\to\omega(\Nc\setminus\Sc)\to0'$ and drone path $0\to\omega(\Sc\setminus\{p\})\to p\to\omega(\Nc\setminus\Sc)\to0'$. 
Hence $\lambda=0$.

Consequently, the facet is $x^T(\delta^+(\Sc))+y^D_p\ge1$ if $|\Sc|\le\ceil{\frac{n}{2}}$, and $x^T(\delta^+(\Sc))\ge1$ otherwise.
By \eqref{eq:1h}, the first inequality becomes $x^T(\delta^+(\Sc))\ge y^T_p+y^C_p$. In both cases, this is exactly the TSEI \eqref{eq:tsei}.
\end{proof}

\paragraph{Drone-star truck-subtour elimination inequalities}
In a feasible TSP-D tour, every drone arc has at least one end at a combined node or a depot, since the drone serves at most one customer per sortie.
Hence, the truck path passes through at least one end of every drone arc, so the choice of drone arcs also restricts the truck path.
DTSEIs capture this interaction.
They combine the number of drone arcs leaving, or entering, a customer node with the TSEI defined on a subset containing the node.
\begin{proposition}\label{prop:dtsei_val}
Let $\emptyset\neq\Sc\subseteq\Nc$ be proper and $p\in\Sc$.
The DTSEI$^+$ and DTSEI$^-$ are defined, respectively, as
\begin{align}
x^T(\delta^+(\Sc))+\sum_{j\in(\Nc\setminus\Sc)\cup\{0'\}}x^D_{pj}&\ge1,\label{eq:dtsei_plus}\\
x^T(\delta^+(\Sc))+\sum_{j\in(\Nc\setminus\Sc)\cup\{0\}}x^D_{jp}&\ge1.\label{eq:dtsei_minus}
\end{align}
Both families are valid for $Q_\TSPD$.
\end{proposition}
\begin{proof}
If the truck visits $\Sc$, then $x^T(\delta^+(\Sc))\ge1$.
Otherwise, every customer in $\Sc$ is a drone node.
By \eqref{eq:1k}, the predecessor and successor of $p$ on the drone path both lie outside $\Sc$, so the incoming and outgoing drone-star terms are both equal to one.
This completes the proof.
\end{proof}
Using \eqref{eq:1e}, \eqref{eq:1f}, and \eqref{eq:1h}, the DTSEIs can be written with the variable $y^T_p$.
Indeed, since every feasible tour satisfies $\sum_{(p,j)\in\Ac}x^D_{pj}=\sum_{(j,p)\in\Ac}x^D_{jp}=y^D_p+y^C_p=1-y^T_p$, \eqref{eq:dtsei_plus} and \eqref{eq:dtsei_minus} are equivalent to
\begin{align}
x^T(\delta^+(\Sc))&\ge y^T_p+\sum_{j\in\Sc\setminus\{p\}}x^D_{pj},\label{eq:dtsei_plus_y}\\
x^T(\delta^+(\Sc))&\ge y^T_p+\sum_{j\in\Sc\setminus\{p\}}x^D_{jp},\label{eq:dtsei_minus_y}
\end{align}
respectively.
We use this form for the cutting planes in Section~\ref{sec:numerical}, since in this form the exact separation reduces to one minimum cut problem per $p$ (Proposition~\ref{prop:sep_dtsei}).

\begin{theorem}\label{thm:dtsei_facet}
Let $\Sc\subseteq\Nc$ satisfy $3\le|\Sc|\le\ceil{\frac{n}{2}}$, and let $p\in\Sc$. Then the DTSEI$^+$ and the DTSEI$^-$ are facet-defining for $Q_\TSPD$.
\end{theorem}
We prove the theorem by constructing $2n^2-2$ affinely independent tours that satisfy the DTSEI$^+$ at equality, together with one tour that does not.
Let $\mathcal{K}$ be the set of drone arcs in the drone-star term of \eqref{eq:dtsei_plus}, so that $|\mathcal{K}|=n-|\Sc|+1$, and fix $q\in\Sc\setminus\{p\}$.
For $|\Sc|\ge4$, we construct four groups of tight tours.
First, $n^2-n-1-|\mathcal{K}|$ all-combined tours whose common path visits $\Sc$ consecutively and does not leave $\Sc$ from $p$.
Second, $n(n-1)$ tours in which $q$ is the only drone node, one for each arc not incident to $q$.
Third, $n$ tours with one truck node and one drone node and $n-1$ tours with one drone node and no truck node.
Fourth, $|\mathcal{K}|$ tours, one for each arc of $\mathcal{K}$, in which the truck path avoids $\Sc$ and the drone serves every node of $\Sc$.
The last group exists because $|\Sc|\le\ceil{\frac{n}{2}}$, and the size of the first group follows from the nonnegativity facets of the ATSP polytope.
When $|\Sc|=3$, the first and second groups are $1$ and $n-1$ tours smaller, respectively, and $n$ additional tours compensate.
The proof for the DTSEI$^-$ follows by reversing the tours.
For the detailed proof, please refer to Appendix~\ref{App:dtsei_facet}.

Since $y^T=0$ and $x^D=x^T$ on $\Fc^C$, the restrictions of \eqref{eq:dtsei_plus_y} and \eqref{eq:dtsei_minus_y} to this face are
\begin{align}
x^T(\delta^+(\Sc))&\ge \sum_{j\in\Sc\setminus\{p\}}x^T_{pj},\label{eq:dtsei_plus_y_Fc}\\
x^T(\delta^+(\Sc))&\ge \sum_{j\in\Sc\setminus\{p\}}x^T_{jp}.\label{eq:dtsei_minus_y_Fc}
\end{align}
On $\Fc^C$, the subtour elimination constraint (SEC) gives $x^T(\delta^+(\Sc))\ge1$, and the degree equations bound the right-hand sides of \eqref{eq:dtsei_plus_y_Fc} and \eqref{eq:dtsei_minus_y_Fc} by one.
Hence equality in either restricted DTSEI implies equality in the SEC.
For a tour in $\Fc^C$ that is tight for the SEC, \eqref{eq:dtsei_plus_y_Fc} and \eqref{eq:dtsei_minus_y_Fc} are strict when $p$ is visited last and first in $\Sc$, respectively.
Each restricted DTSEI therefore defines a proper face of the SEC facet, so neither DTSEI can be obtained by lifting a facet of $\Fc^C$.

\paragraph{Truck- and drone-comb inequalities}

Truck- and drone-comb inequalities are induced by applying Chv\'{a}tal--Gomory rounding with TSEIs, DSEIs, and \eqref{eq:1b}--\eqref{eq:1h}.

\begin{proposition}\label{prop:comb_val}
Let $s\ge3$ be an odd integer.
Consider a comb with \emph{handle} $\Hc\subseteq\Nc$ and pairwise disjoint \emph{teeth} $\Tc_1,\ldots,\Tc_s\subseteq\Nc$ such that $\Tc_k\cap\Hc=\{h_k\}$ for $k=1,\ldots,s$. For each $k$, fix $r_k\in\Tc_k\setminus\Hc$, called the \emph{anchor} of $\Tc_k$, and let $R_k:=\{r_k\}$ if $|\Tc_k\setminus\Hc|\le\ceil{\frac{n}{2}}$ and $R_k:=\emptyset$ otherwise.
The truck-comb inequalities (TCIs) and drone-comb inequalities (DCIs) are defined, respectively, as
\begin{align}
&x^T(\delta^+(\Hc))+\sum_{k=1}^{s}x^T(\delta^+(\Tc_k))+\sum_{k=1}^{s}\Bigl(y^D_{h_k}+\sum_{v\in R_k}y^D_v\Bigr)\ge\frac{3s+1}{2},\label{eq:tci_plus}\\
&x^D(\delta^+(\Hc))+\sum_{k=1}^{s}x^D(\delta^+(\Tc_k))+\sum_{k=1}^{s}\bigl(y^T_{h_k}+y^T_{r_k}\bigr)\ge\frac{3s+1}{2}.\label{eq:dci_plus}
\end{align}
Both families are valid for $Q_\TSPD$.
\end{proposition}
\begin{proof}
We prove the validity of the TCI. Let $\beta:=|\Hc|+\sum_{k=1}^{s}(|\Tc_k|-1)-\frac{s+1}{2}$. 
We first show that:
\begin{equation*}
x^T(\gamma(\Hc))+\textstyle\sum_{k=1}^{s}x^T(\gamma(\Tc_k))+\sum_{v\in\Hc}y^D_v+\sum_{k=1}^{s}\sum_{v\in\Tc_k\setminus(\Hc\cup R_k)}y^D_v\le\beta \tag{$\ast$}
\end{equation*}
is valid for $Q_\TSPD$. 
The DCI follows in the same way by replacing $x^T$, $y^D$, \eqref{eq:1b}, \eqref{eq:1c}, and the TSEI with $x^D$, $y^T$, \eqref{eq:1e}, \eqref{eq:1f}, and the DSEI, respectively.
Since the DSEI has the same form for all set sizes, we use $\{r_k\}$ in place of $R_k$ for every tooth in the derivation of the DCI.

Summing \eqref{eq:1c} over $\Sc\subseteq\Nc$ and using \eqref{eq:1h} gives $x^T(\gamma(\Sc))=|\Sc|-\sum_{i\in\Sc}y^D_i-x^T(\delta^+(\Sc))$. Hence, by the TSEI \eqref{eq:tsei}, every $p\in\Sc$ satisfies
\[
x^T(\gamma(\Sc))+\textstyle\sum_{i\in\Sc\setminus\{p\}}y^D_i\le|\Sc|-1,
\]
which is trivial if $|\Sc|=1$. If $|\Sc|\ge\ceil{\frac{n}{2}}+1$, the same inequality also holds with the sum taken over all of $\Sc$.
Applying this to $\Sc=\Tc_k$ and $\Sc=\Tc_k\setminus\Hc$, with $p=r_k$ if $R_k=\{r_k\}$, and with the sum over all of $\Sc$ if $R_k=\emptyset$ (then $|\Tc_k|>|\Tc_k\setminus\Hc|\ge\ceil{\frac{n}{2}}+1$), we obtain
\begin{align*}
x^T(\gamma(\Tc_k))+\textstyle\sum_{v\in\Tc_k\setminus R_k}y^D_v&\le|\Tc_k|-1, \tag{a}\\
x^T(\gamma(\Tc_k\setminus\Hc))+\textstyle\sum_{v\in(\Tc_k\setminus\Hc)\setminus R_k}y^D_v&\le|\Tc_k|-2. \tag{b}
\end{align*}
Summing the out- and in-degrees over $\Hc$ by \eqref{eq:1b}, \eqref{eq:1c}, and \eqref{eq:1h} gives
\[
2x^T(\gamma(\Hc))+x^T(\delta^+(\Hc))+x^T(\delta^-(\Hc))+2\textstyle\sum_{v\in\Hc}y^D_v=2|\Hc|. \tag{c}
\]
We add (a) and (b) over all $k$ to (c), and we use $x^T(\delta^+(\Hc))+x^T(\delta^-(\Hc))\ge\sum_k\bigl(x^T(\gamma(\Tc_k))-x^T(\gamma(\Tc_k\setminus\Hc))\bigr)$, which holds because the arcs in $\gamma(\Tc_k)\setminus\gamma(\Tc_k\setminus\Hc)$ join $h_k$ and $\Tc_k\setminus\Hc$ and are distinct for different $k$. Dividing by $2$ gives
\begin{align*}
&x^T(\gamma(\Hc))+\textstyle\sum_k x^T(\gamma(\Tc_k))+\tfrac32\sum_{k}y^D_{h_k}+\sum_{v\in\Hc\setminus\{h_1,\ldots,h_s\}}y^D_v\\
&\qquad+\textstyle\sum_k\sum_{v\in\Tc_k\setminus(\Hc\cup R_k)}y^D_v\le|\Hc|+\sum_k\bigl(|\Tc_k|-\tfrac32\bigr).
\end{align*}
Since $y^D\ge0$, replacing $\frac32$ by $1$ keeps the inequality valid. 
The left-hand side is then integral over $W_\TSPD$, and rounding down the right-hand side gives $\beta$ because $s$ is odd, which proves that ($\ast$) is valid.

Finally, applying $x^T(\gamma(\Sc))=|\Sc|-\sum_{i\in\Sc}y^D_i-x^T(\delta^+(\Sc))$ to $\Sc=\Hc$ and $\Sc=\Tc_k$ for $k=1,\ldots,s$, the left-hand side of ($\ast$) minus $\beta$ equals
\[
\tfrac{3s+1}{2}-x^T(\delta^+(\Hc))-\textstyle\sum_{k=1}^{s}x^T(\delta^+(\Tc_k))-\sum_{k=1}^{s}\Bigl(y^D_{h_k}+\sum_{v\in R_k}y^D_v\Bigr).
\]
Hence ($\ast$) and \eqref{eq:tci_plus} coincide on $Q_\TSPD$, which completes the proof.
\end{proof}

\begin{theorem}\label{thm:tcidci_facet}
(i) If $n\ge2s+1$, then the TCI is facet-defining for $Q_\TSPD$. (ii) If $\Nc \setminus (\Hc \cup \Tc_1\cup \cdots\cup \Tc_s) \neq \emptyset$, then the DCI is facet-defining for $Q_\TSPD$.
\end{theorem}
We prove the theorem by constructing $2n^2-2$ affinely independent tight tours, together with one tour that is not tight.
For the TCI, the tight tours consist of $n^2-n-1$ all-combined tours in $\Fc^C$, $n(n-1)$ tours with a single drone node and no truck node, $n-1$ tours whose drone nodes form either a single node or the set $\Tc_k\setminus\Hc$ with no truck node, and $n$ tours with exactly one truck node and one drone node.
For the DCI, we take $n^2-n-1$ all-combined tours. 
Each remaining tour has one drone node. 
We take $n-1$ tours whose truck nodes form a singleton or a set $\mathcal T_k\setminus\mathcal H$, $n$ with no truck node, and $n(n-1)$ additional tours with at most two truck nodes from the arc constructions.
For the detailed proof, please refer to Appendix~\ref{App:tcidci_facet}.

\section{Separation problems}\label{sec:separation}
In this section, we formalize the exact separation problems for the valid inequalities introduced in Section~\ref{sec:facet} and discuss their computational complexity.
We denote by $P_C$ the projection of the polyhedron described by the LP relaxation of (\textsc{CF}) onto the space of the variables $(x^T,x^D,y^T,y^D,y^C)$.
For rational points in $P_C$, the DSEIs and DTSEIs can be separated in polynomial time (Propositions~\ref{prop:sep_dsei} and~\ref{prop:sep_dtsei}).
The \emph{truck and drone blossom comb inequalities} are the subclasses of the TCIs and DCIs whose teeth consist of two nodes.
Their separation is also polynomial for rational points in $P_C$ satisfying the truck inequalities $x^T(\delta^+(\Sc))\ge y^T_p+y^C_p$ for all $p\in\Sc\subsetneq\Nc$ and the DSEIs, respectively.
For general nonnegative rational points, which need not lie in $P_C$, exact separation of the TSEIs and TCIs is NP-hard.
The complexity of the exact separation problem of the DCIs remains open.
Throughout this section, let $\bar{w}=(\bar{x}^T,\bar{x}^D,\bar{y}^T,\bar{y}^D,\bar{y}^C)$ be a given point with nonnegative components; any further assumption on $\bar{w}$ is stated in each result.

For $p\in\Sc\subseteq\Nc$, let $\rho^T_p(\Sc;\bar{w})$ denote the right-hand side of the TSEI \eqref{eq:tsei} evaluated at $\bar{w}$, that is,
\[
\rho^T_p(\Sc;\bar{w}):=
\begin{cases}
\bar{y}^T_p+\bar{y}^C_p, & |\Sc|\le\ceil{\frac{n}{2}},\\
1, & |\Sc|\ge\ceil{\frac{n}{2}}+1.
\end{cases}
\]
Let us define
\begin{align}
z^T(\bar{w}) &:= \min_{p\in\Nc,\,\Sc\subsetneq\Nc:\,p\in\Sc}\ \bar{x}^T(\delta^+(\Sc))-\rho^T_p(\Sc;\bar{w}),\label{eq:sep_tsei}\\
z^D(\bar{w}) &:= \min_{p\in\Nc,\,\Sc\subsetneq\Nc:\,p\in\Sc}\ \bar{x}^D(\delta^+(\Sc))-\bar{y}^D_p-\bar{y}^C_p.\label{eq:sep_dsei}
\end{align}
A violated TSEI (resp. DSEI) exists if and only if $z^T(\bar{w})<0$ (resp. $z^D(\bar{w})<0$).
Here, as in Proposition~\ref{prop:tseidsei_val}, $\Sc$ ranges over the nonempty proper subsets of $\Nc$.

Consider the exact separation of the DSEIs first.
For fixed $p\in\Nc$, the right-hand side $\bar{y}^D_p+\bar{y}^C_p$ is constant in \eqref{eq:sep_dsei}.
Allowing $\Sc=\Nc$ yields a minimum cut problem with arc capacities $\bar{x}^D$, source $p$, and a sink obtained by merging $0$ and $0'$.
By \eqref{eq:1g} and \eqref{eq:1h}, $\bar{x}^D(\delta^+(\Nc))=1\ge\bar{y}^D_p+\bar{y}^C_p$, so $\Sc=\Nc$ cannot yield a violated DSEI.
Thus, for fixed $p$, the minimum cut has capacity less than $\bar{y}^D_p+\bar{y}^C_p$ if and only if some proper subset containing $p$ yields a violated DSEI.
\begin{proposition}\label{prop:sep_dsei}
For a rational point $\bar{w}$ that satisfies \eqref{eq:1g} and \eqref{eq:1h}, the exact separation problem of the DSEIs can be solved in $O(n^3|\Ac|)$ time.
\end{proposition}
The proof is given in Appendix~\ref{App:sep_dsei}.

However, the same procedure does not solve the exact separation problem of the TSEIs, since the right-hand side $\rho^T_p(\Sc;\bar{w})$ depends on the size of $\Sc$.
Suppose first that $\bar{w}$ satisfies \eqref{eq:1h}, so that $\bar{y}^T_p+\bar{y}^C_p\le1$ for every $p\in\Nc$.
Then any pair $(\Sc,p)$ with $p\in\Sc\subsetneq\Nc$ and $\bar{x}^T(\delta^+(\Sc))<\bar{y}^T_p+\bar{y}^C_p$ gives a violated TSEI regardless of $|\Sc|$.
If no such pair exists, a violated TSEI exists precisely when some proper subset $\Sc$ with $|\Sc|\ge\ceil{\frac{n}{2}}+1$ satisfies $\bar{x}^T(\delta^+(\Sc))<1$.
Finding such a set amounts to finding a cut of capacity less than one with a lower bound on the number of customers on its source side, which is known to be computationally hard.
Indeed, the following NP-hardness result for general nonnegative rational points holds.
\begin{proposition}\label{prop:sep_tsei}
For nonnegative rational points $\bar{w}$, the exact separation problem of the TSEIs is NP-hard.
\end{proposition}
The proof, given in Appendix~\ref{App:sep_tsei}, reduces the decision version of the minimum $s$--$t$ cut problem with at least $k$ vertices, which is NP-complete \citep{CHEN2016434}, to the decision version of the exact separation problem of the TSEIs.

Suppose that $\bar{w}$ is rational and satisfies \eqref{eq:1d}, \eqref{eq:1e}, \eqref{eq:1f}, and \eqref{eq:1h}. 
To test for a violated DTSEI of either form, define
\begin{align}
z^{DT+}(\bar{w}) &:= \min_{p\in\Nc,\,\Sc\subsetneq\Nc:\,p\in\Sc}\ \bar{x}^T(\delta^+(\Sc))-\bar{y}^T_p-\sum_{j\in\Sc\setminus\{p\}}\bar{x}^D_{pj},\label{eq:sep_dtsei_plus}\\
z^{DT-}(\bar{w}) &:= \min_{p\in\Nc,\,\Sc\subsetneq\Nc:\,p\in\Sc}\ \bar{x}^T(\delta^+(\Sc))-\bar{y}^T_p-\sum_{j\in\Sc\setminus\{p\}}\bar{x}^D_{jp}.\label{eq:sep_dtsei_minus}
\end{align}
A violated DTSEI$^+$ (resp. DTSEI$^-$) exists if and only if $z^{DT+}(\bar{w})<0$ (resp. $z^{DT-}(\bar{w})<0$).
As in the DSEI separation, if we fix $p\in\Nc$, the term $\bar{y}^T_p$ becomes a constant, and the remaining terms $\bar{x}^T(\delta^+(\Sc))$ and $\sum_{j\in\Sc\setminus\{p\}}\bar{x}^D_{pj}$ (resp. $\sum_{j\in\Sc\setminus\{p\}}\bar{x}^D_{jp}$) depend only on the set $\Sc\subsetneq\Nc$ with $p\in\Sc$.
This suggests that each of the two separation problems reduces to $n$ minimum cut problems, where the $p$-th problem has source $p$.
Indeed, the following proposition holds.
\begin{proposition}\label{prop:sep_dtsei}
For a rational point $\bar{w}$ that satisfies \eqref{eq:1d}, \eqref{eq:1e}, \eqref{eq:1f}, and \eqref{eq:1h}, the exact separation problems of the DTSEI$^+$ and DTSEI$^-$ can be solved in $O(n^3|\Ac|)$ time.
\end{proposition}
The proof is given in Appendix~\ref{App:sep_dtsei}.

To separate the TCIs or DCIs at $\bar{w}$, we minimize the left-hand side minus the right-hand side of \eqref{eq:tci_plus} or \eqref{eq:dci_plus}, respectively, over the combs and anchors allowed by Proposition~\ref{prop:comb_val}.
A violated inequality exists if and only if the corresponding minimum is negative.
Each minimization can be formulated as a mixed-integer program whose binary variables select the handle, the teeth, and the anchors.

The TCIs inherit the difficulty of the TSEIs through their large teeth.
If $|\Tc_k\setminus\Hc|\ge\ceil{\frac{n}{2}}+1$, then $R_k=\emptyset$, and the tooth $\Tc_k$ enters \eqref{eq:tci_plus} only through $x^T(\delta^+(\Tc_k))+y^D_{h_k}$, as the large set $\Sc=\Tc_k$ enters the TSEI with right-hand side $1$.
By attaching a fixed handle and two fixed small teeth to an instance of the hard part of the TSEI separation, a violated TCI can be forced to exist exactly when there is a large set $\Sc$ with $\bar{x}^T(\delta^+(\Sc))<1$.
This leads to the following result.

\begin{proposition}\label{prop:sep_tci}
For nonnegative rational points $\bar{w}$, the exact separation problem of the TCIs is NP-hard.
\end{proposition}
The proof, given in Appendix~\ref{App:sep_tci}, reduces the decision version of the minimum $s$--$t$ cut problem with at least $k$ vertices, which also underlies Proposition~\ref{prop:sep_tsei}, to the decision version of the exact separation problem of the TCIs.

In the DCI, every tooth contributes the term $y^T_{r_k}$, regardless of its size.
Thus the reduction for the TCIs does not extend directly to the DCIs.
When $\bar{y}^T=0$, the DCI \eqref{eq:dci_plus} reduces to $x^D(\delta^+(\Hc))+\sum_{k=1}^{s}x^D(\delta^+(\Tc_k))\ge\frac{3s+1}{2}$, which is, under the degree equations of the ATSP, the comb inequality of the ATSP with disjoint teeth, each meeting the handle in exactly one node \citep{Fischetti91}.
Hence, the exact separation of the DCIs contains that of these comb inequalities as a special case.
\citet{finet2026separating} recently showed that the exact separation of comb inequalities for the symmetric TSP is NP-hard, but their reduction uses teeth that meet the handle in two nodes, which are excluded here.
Thus, the complexity of exact DCI separation remains open.

These complexity results of the TCIs and DCIs motivate subclasses of them that can be separated in polynomial time.
If every tooth consists of two nodes, i.e., $\Tc_k=\{h_k,r_k\}$ for $k=1,\ldots,s$, then $R_k=\{r_k\}$, and \eqref{eq:tci_plus} and \eqref{eq:dci_plus} become
\begin{align}
&x^T(\delta^+(\Hc))+\sum_{k=1}^{s}x^T(\delta^+(\{h_k,r_k\}))+\sum_{k=1}^{s}\bigl(y^D_{h_k}+y^D_{r_k}\bigr)\ge\frac{3s+1}{2},\label{eq:tbc}\\
&x^D(\delta^+(\Hc))+\sum_{k=1}^{s}x^D(\delta^+(\{h_k,r_k\}))+\sum_{k=1}^{s}\bigl(y^T_{h_k}+y^T_{r_k}\bigr)\ge\frac{3s+1}{2}.\label{eq:dbc}
\end{align}
We call these inequalities the \emph{truck blossom comb inequalities} (TBCs) and \emph{drone blossom comb inequalities} (DBCs), respectively.
They are the TSP-D analogues of the 2-matching (blossom) inequalities of the symmetric TSP, i.e., the comb inequalities whose teeth consist of two nodes \citep{GrotschelPadberg1979a}.
Their separation problems are obtained by restricting each tooth to two nodes in the corresponding comb separation problem.
Using \eqref{eq:1b}, \eqref{eq:1c}, \eqref{eq:1e}, \eqref{eq:1f}, and \eqref{eq:1h}, the separations of the TBCs and DBCs reduce to minimum odd-cut problems on an auxiliary undirected graph, which can be solved by the algorithm of \citet{padberg1982odd}.
In this graph, only edges with both endpoints in $\Nc$ are subdivided; edges incident to the depot are retained without subdivision so that they contribute to the cut value but cannot be selected as tooth edges.
For these problems, we assume that $\bar{w}\in P_C$ and that $\bar{w}$ satisfies $\bar{x}^T(\delta^+(\Sc))\ge\bar{y}^T_p+\bar{y}^C_p$ (resp. the DSEIs) for all $p\in\Sc\subsetneq\Nc$.
Each condition can be checked in $O(n^3|\Ac|)$ time by the minimum cut procedure in Appendix~\ref{App:sep_dsei}, using the arc capacities and right-hand side for the corresponding vehicle.
Then, the following proposition holds, and its proof is given in Appendix~\ref{App:sep_tbcdbc}.
\begin{proposition}\label{prop:sep_tbcdbc}
For a rational point $\bar{w}\in P_C$ that satisfies $\bar{x}^T(\delta^+(\Sc))\ge\bar{y}^T_p+\bar{y}^C_p$ (resp. the DSEIs) for all $p\in\Sc\subsetneq\Nc$, the exact separation problem of the TBCs (resp. DBCs) can be solved in $O(|\Ac|^4)$ time.
\end{proposition}

\section{Numerical experiments}\label{sec:numerical}
In this section, we report the computational effectiveness of the proposed cutting planes.
We examine how much the proposed cutting planes strengthen the LP bounds of the compact and operation formulations.
For the compact formulation, the TSEIs, DSEIs, and DTSEIs reduce the average gap from $50.61\%$ to $19.53\%$ over $174$ test cases, taking $4.8$ seconds on average and less than $31$ seconds in every run.
Proposition~\ref{prop:limit_of_cut} gives an upper bound on the LP value attainable by adding these cutting planes to the compact formulation.
For the operation formulation, we limit each operation to at most $K$ internal truck customers and omit constraints~\eqref{eq:operation_sec} throughout the root LP experiments.
Across $675$ runs with $K\in\{4,5,6\}$, the proposed cuts reduce the average gap relative to the unrestricted optimum from $30.50\%$ to $3.97\%$, taking $330.9$ seconds on average.

We use $25$ benchmark instances of \citet{Poikonen2019} at each size.
We consider instances with $|\Nc|\in\{19,39,59\}$ and drone speed factors $\alpha\in\{1,2,3\}$.
As in \citet{blufstein2024decremental}, the distances for the instances with $|\Nc|=59$ are computed from coordinates scaled by a factor of $100$.
Truck travel times are Manhattan distances rounded down to integers. 
Drone travel times are Euclidean distances divided by $\alpha$ and then rounded down to integers.
The resulting travel times are nonnegative for both vehicles; rounding may produce zero travel times on some arcs, which are allowed in our problem definition.
We obtained the optimal value $z^*$ for each instance using the PFA algorithm of \citet{blufstein2024decremental}.
For each formulation, we measure the strength of the cutting planes by the gap $100\,(z^*-z_{\mathrm{LP}})/z^*$, where $z_{\mathrm{LP}}$ is the LP bound obtained in the corresponding experiment.
All the separation routines in Section~\ref{sec:separation} were implemented in C++, and Gurobi 12.0.3 was used as the LP solver.
All experiments were conducted on an AMD Ryzen Threadripper PRO 7975WX processor with 128\,GB of RAM, with a time limit of 3600 seconds per run.

We separate the DSEIs and both forms of the DTSEIs using the minimum cut algorithms of Propositions~\ref{prop:sep_dsei} and~\ref{prop:sep_dtsei}, respectively.
For the TSEI, TCI, and DCI separation MIPs, we use Gurobi with $16$ threads and a time limit of $180$ seconds per call.
For the TBCs and DBCs, if the odd-cut procedure neither finds a violated cut nor certifies that none exceeds the separation tolerance, we solve the comb separation MIP restricted to teeth with two nodes.

\subsection{LP bounds of the compact formulation}\label{sec:num_c}

For the experiments in this subsection, we use only instances with $t^T_{ij}>0$ for every $(i,j)\in\Ac$ after rounding, while allowing zero drone travel times.
When some truck travel times are zero, the compact formulation may admit subtours.
Strictly positive truck travel times, together with the other constraints of (\textsc{CF}), suffice to exclude subtours, as established in Proposition~\ref{prop:compact_tour_equivalence}.
Table~\ref{tab:num_instances} lists the $22$, $11$, and $25$ retained instances for $|\Nc|=19$, $39$, and $59$, respectively.
Each is evaluated with $\alpha\in\{1,2,3\}$, giving $174$ test cases in this subsection.

\begin{table}
\centering
\caption{Instances with strictly positive truck travel times used in Section~\ref{sec:num_c}}\label{tab:num_instances}
\small
\begin{tabular}{@{}cp{0.65\textwidth}r@{}}
\toprule
$|\Nc|$ & Instance IDs & Count\\
\midrule
$19$ & All except $4,18,24$ & $22$\\
$39$ & $5,8,9,10,12,13,14,15,20,24,25$ & $11$\\
$59$ & All $25$ instances & $25$\\
\bottomrule
\end{tabular}
\end{table}

We use as the base model the LP relaxation of (\textsc{CF}) strengthened by the valid inequalities:
\begin{equation}\label{eq:num_a0}
a_{0'}\ge\sum_{(i,j)\in\Ac}t^T_{ij}x^T_{ij},\qquad a_{0'}\ge\sum_{(i,j)\in\Ac}t^D_{ij}x^D_{ij}
\end{equation}
of \citet{roberti2020}, which state that the makespan is at least the total travel time of each vehicle.
In \eqref{eq:1i} and \eqref{eq:1j}, we replace $M$ by $\bar{M}+t^T_{ij}$ and $\bar{M}+t^D_{ij}$, respectively, where $\bar{M}:=(n+2)\max_{(k,l)\in\Ac}t^T_{kl}$.
We denote by $P^+_C$ the polyhedron in the space of $(w,a)$ described by the base model augmented with \eqref{eq:num_a0}, where $w=(x^T,x^D,y^T,y^D,y^C)$.
Let $P^+_1$ be the set of points of $P^+_C$ that satisfy all TSEIs and DSEIs.
Similarly, $P^+_2$, $P^+_3$, and $P^+_4$ are obtained from $P^+_1$, $P^+_2$, and $P^+_3$ by further imposing all DTSEI$^+$ and DTSEI$^-$, all TBCs and DBCs, and all TCIs and DCIs, respectively.
For $k\in\{C,1,2,3,4\}$, let $z_k:=\min\{a_{0'}:(w,a)\in P^+_k\}$.
Since $P^+_C\supseteq P^+_1\supseteq\cdots\supseteq P^+_4$, we have $z_C\le z_1\le\cdots\le z_4$.

\begin{table}
\centering
\begin{threeparttable}
\caption{Average gaps (\%) to $z^*$ and average computing times (s) of the cumulative hierarchy}\label{tab:num_c}
\small\setlength{\tabcolsep}{5.5pt}\setlength{\aboverulesep}{0pt}\setlength{\belowrulesep}{0pt}\setlength{\extrarowheight}{2pt}
\begin{tabular}{@{}cc|rr|*{8}{r}c@{}}
\toprule
 & & \multicolumn{2}{c|}{$P^+_C$} & \multicolumn{2}{c}{$P^+_1$} & \multicolumn{2}{c}{$P^+_2$} & \multicolumn{2}{c}{$P^+_3$} & \multicolumn{2}{c}{$P^+_4$} & \\
\cmidrule(lr){3-4}\cmidrule(lr){5-6}\cmidrule(lr){7-8}\cmidrule(lr){9-10}\cmidrule(lr){11-12}
$|\Nc|$ & $\alpha$ & Gap & Time & Gap & Time & Gap & Time & Gap & Time & Gap & Time & Cert.\tnote{a}\\
\midrule
\multirow{3}{*}{$19$} & 1 & 44.25 & 0.0 & 19.86 & 0.1 & 13.70 & 0.1 & 13.70 & 0.1 & 13.70 & 2.1 & 22/22\\
 & 2 & 51.97 & 0.0 & 25.04 & 0.2 & 16.73 & 0.3 & 16.73 & 0.3 & 16.73 & 3.5 & 22/22\\
 & 3 & 59.03 & 0.0 & 22.66 & 0.3 & 18.79 & 0.5 & 18.79 & 0.5 & 18.79 & 5.0 & 22/22\\[3pt]
\multirow{3}{*}{$39$} & 1 & 41.66 & 0.1 & 23.76 & 0.4 & 17.33 & 0.8 & 17.33 & 0.8 & 17.33 & 190.7 & 9/11\\
 & 2 & 51.39 & 0.1 & 33.76 & 0.9 & 21.03 & 2.0 & 21.03 & 2.3 & 21.03 & 219.1 & 0/11\\
 & 3 & 59.79 & 0.1 & 36.17 & 2.1 & 24.29 & 4.9 & 24.29 & 5.0 & 24.29 & 231.7 & 0/11\\[3pt]
\multirow{3}{*}{$59$} & 1 & 43.35 & 0.3 & 24.49 & 1.5 & 18.36 & 3.0 & 18.36 & 3.0 & 18.36 & 363.2 & 0/25\\
 & 2 & 49.59 & 0.3 & 33.35 & 2.3 & 21.61 & 7.3 & 21.61 & 7.3 & 21.61 & 352.5 & 0/25\\
 & 3 & 55.47 & 0.3 & 38.41 & 5.5 & 25.08 & 18.9 & 25.08 & 18.9 & 25.08 & 377.0 & 0/25\\
\bottomrule
\end{tabular}
\begin{tablenotes}\footnotesize
\item[a] Number of runs for $P^+_4$ in which every separation MIP terminated within its time limit.
\end{tablenotes}
\end{threeparttable}
\end{table}

We obtain lower bounds on $z_k$ by a cutting-plane method that adds inequalities violated by more than $0.01$.
Since the final LP is a relaxation, its value is a lower bound on $z_k$.
The LPs are solved by the dual simplex method of Gurobi with a single thread.
Table~\ref{tab:num_c} reports the gaps of the final LP values computed by the cutting-plane method and the running times.
Every run for $P^+_1$, $P^+_2$, and $P^+_3$ terminated within $31$ seconds with no inequality of the families defining the polyhedron violated by more than $0.01$.

Compared with $P^+_C$, the TSEIs, DSEIs, and DTSEIs reduce the average gap by $24.3$ to $40.2$ percentage points in less than a minute.
Across all $174$ retained test cases, the average gaps are $50.61\%$ for $P^+_C$, $28.29\%$ for $P^+_1$, and $19.53\%$ for $P^+_2$.
Adding the DTSEIs to the TSEIs and DSEIs reduces the average gap by a further $3.87$ to $13.33$ percentage points across the nine groups.
Thus, the DTSEIs provide a substantial improvement beyond the separate connectivity requirements of the two vehicles.

For every retained test case, the reported LP bounds for $P^+_2$, $P^+_3$, and $P^+_4$ are equal.
At the final solution for $P^+_2$, exact separation found no TBC or DBC violated by more than $0.01$ in any run.

For the general TCIs and DCIs, separation certified the absence of a violation above $0.01$ in every run with $|\Nc|=19$ and in $9$ of the $11$ runs with $|\Nc|=39$ and $\alpha=1$.
In the remaining runs, at least one separation MIP reached its time limit, so further bound improvement from these families is possible.

The average gaps for $P^+_4$ range from $13.7\%$ to $25.1\%$ across the nine groups.
To interpret these remaining gaps, we theoretically examine a limitation of strengthening the compact formulation with inequalities involving only $x^T$, $x^D$, $y^T$, $y^D$, and $y^C$.
At fractional solutions of the LP relaxation, the big-$M$ temporal constraints may permit arrival times that underestimate the time required for travel and synchronization.
However, the facet-defining inequalities of this study are derived for $Q_\TSPD$ without involving the arrival-time variables $a$, which are used to formalize such timing conditions.
The proposed inequalities may therefore fail to eliminate such fractional solutions.
For $w=(x^T,x^D,y^T,y^D,y^C)$ and $\kappa\in\{T,D\}$, write $L_\kappa(w):=\sum_{(i,j)\in\Ac}t^\kappa_{ij}x^\kappa_{ij}$ for the total arc travel time of vehicle $\kappa$.
The following proposition bounds the LP value attainable by adding such inequalities to the compact formulation.

\begin{proposition}\label{prop:limit_of_cut}
Suppose that $n\ge4$ and that, for each $\kappa\in\{T,D\}$, the travel times satisfy $t^\kappa_{ij}=t^\kappa_{ji}$ for distinct $i,j\in\Nc$ and $t^\kappa_{0j}=t^\kappa_{j0'}$ for $j\in\Nc$.
Let $\mathcal{I}$ be any set of inequalities in which every $a_i$ for $i\in\Nc_0$ has coefficient zero and whose restriction to $(x^T,x^D,y^T,y^D,y^C)$ is valid for $Q_\TSPD$.
Then the LP over $P^+_C$ strengthened by $\mathcal{I}$ has value at most
\[
z_S:=\min_{w\in W_\TSPD}\max\{L_T(w),L_D(w)\}.
\]
\end{proposition}
Since every optimal tour $w^*$ satisfies \eqref{eq:num_a0} with $a_{0'}=z^*$, we have
\[
z^*\ge\max\{L_T(w^*),L_D(w^*)\}\ge z_S.
\]
The equality $z^*=z_S$ holds if and only if some optimal tour attains $z_S$ and satisfies either $T_o\ge D_o$ for every operation $o$ in the tour or $D_o\ge T_o$ for every such operation.
When these conditions do not hold, $z^*>z_S$.
The proof is given in Appendix~\ref{App:limit_of_cut}.

\subsection{LP bounds of the operation formulation}\label{sec:num_o}

Proposition~\ref{prop:limit_of_cut} shows that the big-$M$ constraints can limit the bound attainable with cuts in the routing variables.
This motivates evaluating the cuts in the operation formulation, which incorporates travel and waiting times into each operation cost without big-$M$ constraints.
We can therefore examine the contribution of the cuts to the LP bounds separately from the weaknesses introduced by the compact formulation.

To the best of our knowledge, no column generation algorithm for the operation formulation over the full operation set $O$ has been demonstrated to perform efficiently at the instance sizes considered in this study.
Developing such an algorithm is a separate algorithmic research topic beyond the scope of this study.
Following \citet{bouman2018dynamic}, we therefore use the operation formulation with at most $K$ internal truck customers per operation for the experiments.
Specifically, we replace $O$ in (\textsc{OF}) by $O_K:=\{o\in O:|I_o|\le K\}$.
All operation sets in this subsection are restricted to $O_K$.
\citet{bouman2018dynamic} tested 70 uniformly distributed instances with 10--16 nodes, including the depot, and a drone-to-truck speed ratio of two.
In their experiments, allowing at most four internal truck customers per operation preserved the unrestricted optimal value in 69 instances, with a maximum optimality gap of less than $1\%$.
In this study, we evaluate the proposed cuts with $K\in\{4,5,6\}$.

The no-cut master LP retains the objective \eqref{eq:operation_obj} and constraints \eqref{eq:operation_cover}--\eqref{eq:operation_depot}, with $O$ replaced by $O_K$, and relaxes the binary variables to be nonnegative.
These constraints imply $x_o\le 1$ for every operation and $y_p\le 1$ for every customer.
We omit the operation subtour elimination constraints~\eqref{eq:operation_sec} throughout the root LP experiments. 
We strengthen the resulting relaxation by separating the proposed inequalities expressed in operation variables.
To do so, we express its arc and service-mode variables in terms of the operation variables.
For each arc $(i,j)$ and vehicle $\kappa\in\{T,D\}$, its arc variable is $x^\kappa_{ij}=\sum_{o\in O_K:(i,j)\in A_o^\kappa}x_o$.
Similarly, the service-mode variables satisfy $y^T_p=\sum_{o\in O^T(p)}x_o$, $y^D_p=\sum_{o\in O^D(p)}x_o$, and $y^C_p=y_p$.
Appendix~\ref{App:operation_cuts} gives the inequalities obtained by substitution.

We use the LP relaxation of the operation formulation as the master problem and solve it by column generation.
The initial restricted master contains all combined arcs and all sortie operations with no internal truck customers. 
After solving the restricted master, we use its dual solution for the pricing step.
The pricing algorithm enumerates truck paths with at most $K$ internal truck customers by depth-first search, using completion bounds following the principle described by \citet{pecin2010uso,martinelli2014efficient}.
Each pricing iteration adds at most $3000$ columns with reduced cost below $-10^{-6}$.
When pricing finds no such column, we project the master solution onto $(x^T,x^D,y^T,y^D,y^C)$ and test the cut families in the following order.
We first test the TSEIs, DSEIs, and DTSEIs, then the TBCs and DBCs, and finally the TCIs and DCIs.
We proceed to the next stage only if the current stage finds no violated cuts.
Whenever cuts are added, their dual multipliers are incorporated into the pricing objective, and column generation is repeated before the next separation round.
Separation then restarts at the first stage with the updated master solution.
The procedure terminates when pricing finds no column with reduced cost below $-10^{-6}$ and none of the three separation stages finds a cut violated by more than $0.01$ at the current master solution. 
It also stops if the time budget is reached.

We solve the master LPs using Gurobi's default LP algorithm with $16$ threads.
Each run has a time budget of $3600$ seconds, checked between separation rounds.
Reported times exclude the initialization.
We consider all $25$ instances at each size $|\Nc|\in\{19,39,59\}$, with $\alpha\in\{1,2,3\}$ and $K\in\{4,5,6\}$, giving $675$ runs.
Zero travel times are allowed in this experiment because each operation specifies the vehicle paths and their synchronization cost, and the operation formulation enforces connectivity independently of travel times.
We solve only the root LPs.

Let $L_K^0$ and $L_K^{\mathrm{cut}}$ denote the LP values before and after the cut procedure, respectively, and let $z_K^*$ denote the optimal tour duration when operations are restricted to $O_K$.
Then $L_K^0\le L_K^{\mathrm{cut}}\le z_K^*$ and $z^*\le z_K^*$, but $L_K^{\mathrm{cut}}\le z^*$ is not guaranteed in general.
For consistency with Section~\ref{sec:num_c}, we report $100(z^*-L)/z^*$ for each LP value $L$.
All reported differences are nonnegative in this experiment.

We present only the results for $K=6$ in Tables~\ref{tab:num_o} and~\ref{tab:num_o_cuts}; the corresponding results for $K=4,5$ are reported in Appendix~\ref{App:operation_results}.
Each row averages $25$ instances for a fixed size and speed factor.
Tables~\ref{tab:num_o_cuts} and~\ref{tab:app_num_o_cuts} report the ceiling of each group mean.

\begin{table}
\centering
\begin{threeparttable}
\caption{Root LP results for the operation formulation with $K=6$}\label{tab:num_o}
\small
\setlength{\tabcolsep}{8pt}
\renewcommand{\arraystretch}{1.2}
\begin{tabular}{@{}ccrrrrr@{}}
\toprule
 & & \multicolumn{2}{c}{No cuts} & \multicolumn{2}{c}{With cuts} & \\
\cmidrule(lr){3-4}\cmidrule(lr){5-6}
$|\Nc|$ & $\alpha$ & Gap (\%) & Time (s) & Gap (\%) & Time (s) & Cert.\tnote{a}\\
\midrule
\multirow{3}{*}{$19$} & 1 & 22.70 & 0.0 & 3.78 & 3.3 & 25/25\\
 & 2 & 31.44 & 0.0 & 4.14 & 3.8 & 25/25\\
 & 3 & 40.45 & 0.0 & 4.15 & 4.1 & 25/25\\
\midrule
\multirow{3}{*}{$39$} & 1 & 20.40 & 0.5 & 4.05 & 453.9 & 0/25\\
 & 2 & 31.40 & 0.2 & 4.03 & 422.9 & 0/25\\
 & 3 & 41.35 & 0.2 & 3.72 & 394.8 & 0/25\\
\midrule
\multirow{3}{*}{$59$} & 1 & 21.12 & 1.9 & 4.86 & 626.8 & 0/25\\
 & 2 & 28.77 & 0.9 & 3.79 & 530.4 & 0/25\\
 & 3 & 36.90 & 0.8 & 3.27 & 571.9 & 0/25\\
\bottomrule
\end{tabular}
\begin{tablenotes}\footnotesize
\item[a] Number of runs that certify no inequality in the selected families is violated by more than $0.01$ at termination.
\end{tablenotes}
\end{threeparttable}
\end{table}

\begin{table}
\centering
\caption{Average numbers of cuts by family in the final operation master LP with $K=6$}\label{tab:num_o_cuts}
\small
\setlength{\tabcolsep}{7pt}
\renewcommand{\arraystretch}{1.2}
\begin{tabular}{@{}ccrrrrrrr@{}}
\toprule
$|\Nc|$ & $\alpha$ & TSEI & DSEI & DTSEI & TBC & DBC & TCI & DCI\\
\midrule
\multirow{3}{*}{$19$} & 1 & 36 & 28 & 224 & 1 & 0 & 1 & 0\\
 & 2 & 46 & 18 & 276 & 0 & 0 & 0 & 0\\
 & 3 & 56 & 12 & 320 & 0 & 0 & 0 & 0\\
\midrule
\multirow{3}{*}{$39$} & 1 & 72 & 58 & 598 & 1 & 0 & 2 & 0\\
 & 2 & 101 & 40 & 859 & 1 & 1 & 1 & 1\\
 & 3 & 110 & 21 & 931 & 1 & 0 & 1 & 0\\
\midrule
\multirow{3}{*}{$59$} & 1 & 109 & 88 & 1049 & 2 & 0 & 1 & 0\\
 & 2 & 148 & 58 & 1518 & 2 & 0 & 1 & 0\\
 & 3 & 161 & 31 & 1695 & 1 & 0 & 0 & 0\\
\bottomrule
\end{tabular}
\end{table}

Table~\ref{tab:num_o} shows that, across the $225$ runs with $K=6$, the average gap decreases from $30.50\%$ to $3.98\%$.
The reductions range from $16.26$ to $37.63$ percentage points across the nine groups, with final average gaps between $3.27\%$ and $4.86\%$.
At each size, the gap without cuts increases with $\alpha$, whereas the final gaps remain within a much narrower range.
The results for $K=4,5$ in Appendix~\ref{App:operation_results} are similar: for each fixed size and speed factor, the final average gap varies by at most $0.11$ percentage points across the three choices of $K$.

Table~\ref{tab:num_o_cuts} shows that DTSEIs are the most numerous cuts in every group.
Comb inequalities were added to the operation LP even though they yielded no further bound improvement in the compact LP in Section~\ref{sec:num_c}.
With $K=6$, TBCs were added in $39$ runs and TCIs in $27$ runs. 
DBCs and DCIs were each added in one run.

All $225$ runs with $K=6$ returned results within the time budget. 
Only the $75$ runs with $|\Nc|=19$ certified that no cut in the selected families was violated by more than $0.01$.
For this size, the average time with cuts ranges from $3.3$ to $4.1$ seconds.
For the larger instances, it ranges from $394.8$ to $626.8$ seconds, with average separation and pricing times of $354.6$--$508.2$ and $1.1$--$19.4$ seconds, respectively.

The operation costs account for synchronization, and the proposed cuts substantially reduce the gap in the initial LP. 
These complementary roles motivate combining the operation formulation and the cuts in a BPC algorithm for the TSP-D.

\section{Concluding remarks}\label{sec:conclusion}

This study establishes polyhedral properties of the TSP-D that connect its routing structure to strong cutting planes.
We show that $\dim(Q_\TSPD)=2n^2-2$ for $n\ge4$ and identify a proper face affinely equivalent to the ATSP polytope.
This relationship allows ATSP facets to be lifted to the TSP-D polytope.
We establish conditions under which five families of inequalities define facets: the TSEIs, DSEIs, DTSEIs, TCIs, and DCIs.
The DTSEIs in Theorem~\ref{thm:dtsei_facet} cannot be obtained by lifting facets of the identified ATSP face.
They therefore show that it is worth studying the structure specific to the TSP-D alongside the structures inherited from the ATSP.

We give minimum-cut separation algorithms for the DSEIs and DTSEIs and a minimum odd-cut approach for the truck and drone blossom inequalities.
Exact separation of the TSEIs and TCIs is NP-hard for general nonnegative rational points, while the complexity of DCI separation remains open.

The computational experiments demonstrate substantial improvements in LP bounds.
For the compact formulation, the TSEIs, DSEIs, and DTSEIs reduce the average gap from $50.61\%$ to $19.53\%$ in $4.8$ seconds on average.
The DTSEIs account for the reduction from $28.29\%$ to $19.53\%$ beyond the TSEIs and DSEIs, demonstrating the benefit of inequalities that directly address the routing structure specific to the TSP-D.
Proposition~\ref{prop:limit_of_cut} also establishes a limitation of the compact formulation: even all valid inequalities involving only $x^T$, $x^D$, $y^T$, $y^D$, and $y^C$ cannot raise the LP bounds above $z_S$.
Whenever $z_S<z^*$, a gap therefore remains regardless of how completely the routing polytope is described.

For the operation formulation with $K\in\{4,5,6\}$, the cuts reduce the average gap relative to the unrestricted optimum from $30.50\%$ to $3.97\%$ across $675$ runs, taking $330.9$ seconds on average.
The proposed cuts close much of the initial LP gap in the operation formulation, where each operation cost includes the waiting time required for synchronization without using big-$M$ constraints.

A natural next step is to combine these components in a BPC algorithm.
The current experiments on the operation formulation consider root LPs with a bounded number of internal truck customers per operation. 
The computational benefit of these cuts within a full BPC algorithm remains to be assessed.
This requires efficient pricing over unrestricted operations that incorporates the cut dual multipliers, together with faster separation, which accounts for most of the computing time on the larger instances.
Future polyhedral research can investigate additional facets arising from the interaction between the two vehicles.

\section*{Acknowledgements}
This work was supported by the National Research Foundation of Korea (NRF) grants funded by the Korean government (MSIT) (RS-2023-00259550, RS-2026-25471440).

\bibliography{TSPwD}

\newpage

\section*{Electronic Companion}
\appendix

\setcounter{page}{1}
\renewcommand{\thepage}{ec.\arabic{page}}

\appendixpage

\section{Proof of Proposition~\ref{prop:compact_tour_equivalence}}\label{App:compact_tour_equivalence}
\noindent\textbf{Proposition~\ref{prop:compact_tour_equivalence}.}
Suppose that $n\ge4$, $t^T_{ij}>0$ and $0\le t^D_{ij}\le t^T_{ij}$ for every $(i,j)\in\Ac$, and $M$ is sufficiently large.
Then $W_\TSPD\subsetneq W_C$.
Moreover, every feasible solution $(w,a)$ of (\textsc{CF}) can be transformed into a feasible solution $(w',a)$ of (\textsc{CF}) with $w'\in W_\TSPD$, retaining the same objective value $a_{0'}$.
Consequently, the optimal value of (\textsc{CF}) equals the minimum duration of a feasible TSP-D tour.
\begin{proof}
Every feasible TSP-D tour admits arrival times satisfying (\textsc{CF}): when the drone travels with the truck, its temporal constraint follows from the truck constraint because $t^D_{ij}\le t^T_{ij}$; during a sortie, the two vehicles synchronize at the rendezvous node.
Thus $W_\TSPD\subseteq W_C$.
To see that the inclusion is strict, label the customers $1,\ldots,n$ and consider the truck path $0\to1\to2\to3\to\cdots\to n\to0'$ and the drone path $0\to1\to3\to\cdots\to n\to0'$.
Let customer $2$ be a truck node and every other customer be a combined node.
These paths admit arrival times satisfying (\textsc{CF}), but they do not define a tour in $W_\TSPD$, since the drone serves no customer while the truck visits customer $2$.

Now take any feasible solution $(w,a)$ of (\textsc{CF}).
The degree equations and positive truck travel times imply that the truck follows a path from $0$ to $0'$ without subtours, with strictly increasing arrival times along this path.
Any drone subtour would contain at least two combined nodes by \eqref{eq:1k}: consecutive drone nodes are forbidden, and a cycle consisting of two nodes with only one combined node is also forbidden.
Since drone travel times are nonnegative, summing \eqref{eq:1j} along such a subtour would force all its travel times to be zero and all its arrival times to be equal.
This contradicts the strictly increasing arrival times at its combined nodes along the truck path.
Thus, the drone also follows a path from $0$ to $0'$ without subtours.
Arrival times are nondecreasing along the drone path and strictly increasing along the truck path. 
Hence the two paths visit their common nodes in the same order.
Between two consecutive common nodes, including the depots, the drone path contains at most one drone node by \eqref{eq:1k}.
If it contains a drone node, the two paths form a feasible operation.
If neither path has an internal node, the two vehicles traverse the same arc.
The only remaining case is a truck subpath
\[
i=v_0\to v_1\to\cdots\to v_r\to v_{r+1}=j,
\qquad r\ge1,
\]
whose internal nodes are truck nodes, paired with the direct drone arc $(i,j)$.

For each such case, replace the drone arc $(i,j)$ by the truck subpath and change the service mode of $v_1,\ldots,v_r$ to combined.
The resulting segment consists of consecutive arcs traversed by both vehicles, with no sortie.
Keep all arrival times unchanged.
For every newly selected drone arc $(v_\ell,v_{\ell+1})$, the existing truck constraint gives
\[
a_{v_\ell}+t^D_{v_\ell v_{\ell+1}}
\le a_{v_\ell}+t^T_{v_\ell v_{\ell+1}}
\le a_{v_{\ell+1}}.
\]
For the removed drone arc $(i,j)$, setting $x^D_{ij}=0$ increases the right-hand side of its temporal constraint by $M$, so the unchanged arrival times still satisfy it.
All remaining temporal constraints, apart from those for the newly selected drone arcs considered above, are unchanged.
The modified paths satisfy the degree and service-mode constraints, and the inserted combined nodes preserve \eqref{eq:1k} and \eqref{eq:1l}.
Repeating this replacement for every such segment therefore yields a feasible solution $(w',a)$ of (\textsc{CF}) with $w'\in W_\TSPD$ and the same objective value $a_{0'}$.

Since every feasible TSP-D tour is represented in (\textsc{CF}), its optimal value is at most the minimum tour duration.
Conversely, applying the replacement to an optimal solution of (\textsc{CF}) gives a feasible TSP-D tour that can be completed within that objective value.
The two optimal values are therefore equal.
\end{proof}

\section{Proof of Lemma \ref{lem:lift_frame}}\label{App:lift_frame}
We recall the setting of Section~\ref{sec:facet}. $n\ge4$, $\Sc\subsetneq\Nc$ and $p\in\Sc$ are fixed, $\kappa\in\{T,D\}$, $\bar\kappa$ is the other vehicle, $z_1,\ldots,z_m$ are distinct variables among $y^T_i,y^D_i$ $(i\in\Nc)$ with $z_m=y^{\bar\kappa}_p$, so that every feasible tour with $z_m=0$ visits $p$ by its $\kappa$ path, and $\Fc_l=\{w\in Q_\TSPD: z_j=0\text{ for }l<j\le m\}$ for $l=0,\ldots,m$.

\noindent\textbf{Lemma~\ref{lem:lift_frame}.}
Suppose that (i) $\Fc_0$ contains $2n^2-2-m$ affinely independent tours with $x^\kappa(\delta^+(\Sc))=1$, and a tour with $x^\kappa(\delta^+(\Sc))\ge2$; and (ii) $z_1=y^D_{k_1}$ for some $k_1\in\Nc$, and $y^D_{k_0}$ is not among $z_1,\ldots,z_m$ for some $k_0\in\Nc$.
Then 
\[
x^\kappa(\delta^+(\Sc))+\lambda z_m\ge1
\]
is facet-defining for $Q_\TSPD$, where $\lambda=1-\min\{x^\kappa(\delta^+(\Sc)):w\in W_\TSPD,\ z_m=1\}$.
\begin{proof}
Fix $l\ge1$. We construct a feasible tour in $\Fc_l$ with $z_l=1$.
This tour has exactly one drone node $d_l$, and, if $z_l$ is a truck service mode variable, also exactly one truck node $t_l$; all other customer nodes are combined nodes.
If $z_l=y^D_k$, let $d_l:=k$.
If $z_l=y^T_k$, let $t_l:=k$; the drone node $d_l$ must then differ from $k$, so let $d_l:=k_0$ if $k\neq k_0$, and $d_l:=k_1$ if $k=k_0$, which differs from $k_0$ by (ii).
We check that $y^D_{d_l}$ and, when $t_l$ is defined, $y^T_{t_l}$ lie outside $\{z_j:l<j\le m\}$.
The service mode variable corresponding to $k$ is $z_l$ itself.
If $d_l=k_0$, this holds by (ii).
If $d_l=k_1$, then $y^D_{k_1}=z_1$, which is not among $z_{l+1},\ldots,z_m$.
Let $C_l$ be the set of the remaining customer nodes, which we assign as combined nodes.
Construct the truck path as
\begin{align*}
&0\to\omega(C_l\cap\Sc)\to\omega(C_l\setminus\Sc)\to0' &&\text{if $z_l$ is a drone service mode variable},\\
&0\to\omega(C_l\cap\Sc)\to t_l\to\omega(C_l\setminus\Sc)\to0' &&\text{if $z_l$ is a truck service mode variable},
\end{align*}
and the drone path as
\[
0\to\omega(C_l\cap\Sc)\to d_l\to\omega(C_l\setminus\Sc)\to0'.
\]
The two paths visit the combined nodes in the same order, and the truck node $t_l$, if any, lies between the same two consecutive combined nodes as $d_l$. The drone path contains at least $n-1\ge2$ customer nodes.
Hence this is a feasible tour in $\Fc_l$ with $z_l=1$. Moreover, each of its two paths visits its nodes in $\Sc$ consecutively. In particular, if $l<m$, then $z_m=0$ on $\Fc_l$, so the $\kappa$ path of this tour visits $p\in\Sc$; it therefore leaves $\Sc$ exactly once, and the tour is tight, i.e., $x^\kappa(\delta^+(\Sc))=1$.

Since $\Fc_{l-1}=\Fc_l\cap\{z_l=0\}$, the tour above gives $\dim\Fc_l\ge\dim\Fc_{l-1}+1$.
By (i), the tight tours together with the tour having $x^\kappa(\delta^+(\Sc))\ge2$ give $2n^2-1-m$ affinely independent points of $\Fc_0$, because the latter tour lies off the hyperplane containing the tight tours. Hence $\dim\Fc_0\ge2n^2-2-m$.
Combining this with the upper bound $\dim Q_\TSPD\le2n^2-2$ given by the equality system in the proof of Theorem~\ref{thm:dimof(Q)}, we obtain
\[
2n^2-2\ \ge\ \dim Q_\TSPD\ \ge\ \dim\Fc_0+m\ \ge\ 2n^2-2.
\]
Thus $\dim\Fc_0=2n^2-2-m$ and $\dim\Fc_l=\dim\Fc_{l-1}+1$ for every $l$.
Every tour in $\Fc_0$ has $z_m=0$, so its $\kappa$ path visits $p\in\Sc$ and must leave $\Sc$ to reach $0'$. Hence $x^\kappa(\delta^+(\Sc))\ge1$ is valid for $\Fc_0$, and by (i) it is facet-defining for $\Fc_0$.

At step $l$, choose $\dim\Fc_{l-1}$ affinely independent tours on the facet of $\Fc_{l-1}$ defined by the current inequality. 
Each has $z_l=0$.
The lifting coefficient of $z_l$ is
\[
\lambda_l=1-\min\Bcb{x^\kappa(\delta^+(\Sc))+\textstyle\sum_{l'<l}\lambda_{l'}z_{l'} : w\in W_\TSPD\cap\Fc_l,\ z_l=1}.
\]
A tour attaining this minimum has $z_l=1$ and satisfies the lifted inequality at equality. 
Together with the selected tours, it gives $\dim\Fc_{l-1}+1=\dim\Fc_l$ affinely independent tight tours. A tour in $\Fc_{l-1}$ satisfying the previous inequality strictly remains strict, so the lifted inequality defines a facet of $\Fc_l$.
For $l<m$, every tour in $\Fc_l$ has $z_m=0$, so $x^\kappa(\delta^+(\Sc))\ge1$, and the tight tour constructed above for $z_l$ attains this bound.
Hence, by induction on $l$ (the sum vanishes because $\lambda_{l'}=0$ for $l'<l$), $\lambda_l=0$ for all $l<m$, and $\lambda_m=\lambda$.
\end{proof}

\section{Proof of Lemma \ref{lem:paths}}\label{App:paths}
\noindent\textbf{Lemma~\ref{lem:paths}.}
Let $\Sc\subseteq\Nc$ and $u\in\Nc$ with $\Sc\setminus\{u\}\neq\emptyset$, and let $(i,j)\in\Ac\setminus(\delta^+(u)\cup\delta^-(u))$. There is a path from $0$ to $0'$ that visits every node of $\Nc\setminus\{u\}$ exactly once, traverses $(i,j)$, and has one of the forms
\begin{align*}
&0\to\omega(\Sc\setminus\{u\})\to\omega(\Nc\setminus(\Sc\cup\{u\}))\to0', \tag{a}\\
&0\to\omega(\Nc\setminus(\Sc\cup\{u\}))\to\omega(\Sc\setminus\{u\})\to0'. \tag{b}
\end{align*}
\begin{proof}
Every arc not incident to $u$ belongs to exactly one of the four sets $\gamma(\Sc)$, $\gamma(\Nc_0\setminus\Sc)$, $\delta^+(\Sc)$, and $\delta^-(\Sc)$.
We choose the form and the orderings accordingly.
If $(i,j)\in\gamma(\Sc)$, use (a) with $i$ immediately followed by $j$ in $\omega(\Sc\setminus\{u\})$.
If $(i,j)\in\gamma(\Nc_0\setminus\Sc)$, use (b) with $j$ first in $\omega(\Nc\setminus(\Sc\cup\{u\}))$ when $i=0$; use (a) with $i$ last in $\omega(\Nc\setminus(\Sc\cup\{u\}))$ when $j=0'$; and otherwise use (a) with $i$ immediately followed by $j$ in $\omega(\Nc\setminus(\Sc\cup\{u\}))$.
If $(i,j)\in\delta^+(\Sc)$, use (b) with $i$ last in $\omega(\Sc\setminus\{u\})$ when $j=0'$; otherwise use (a) with $i$ last in $\omega(\Sc\setminus\{u\})$ and $j$ first in $\omega(\Nc\setminus(\Sc\cup\{u\}))$.
If $(i,j)\in\delta^-(\Sc)$, use (a) with $j$ first in $\omega(\Sc\setminus\{u\})$ when $i=0$; otherwise use (b) with $i$ last in $\omega(\Nc\setminus(\Sc\cup\{u\}))$ and $j$ first in $\omega(\Sc\setminus\{u\})$.
\end{proof}

\section{Proof of Theorem \ref{thm:tseidsei_facet}}\label{App:tseidsei_facet}
\noindent\textbf{Theorem~\ref{thm:tseidsei_facet}.}
Let $n\ge4$, $\Sc\subseteq\Nc$, and $p\in\Sc$. The TSEI is facet-defining for $Q_\TSPD$ if $2\le |\Sc| \le n-1$, and the DSEI is facet-defining for $Q_\TSPD$ if $2\le |\Sc| \le n-2$.
\begin{proof}
The TSEI case is proved in Section~\ref{sec:facet}, so we prove the DSEI case here.
We apply Lemma~\ref{lem:lift_frame} with $\kappa=D$.
Choose nodes $q\in\Sc\setminus\{p\}$, $r\in\Nc\setminus\Sc$, and $c_0\in\Nc\setminus(\Sc\cup\{r\})$; the last exists since $|\Nc\setminus\Sc|\ge2$.
Let $z_1,\ldots,z_{2n-3}$ be an ordering of the variables $y^T_p$, $y^D_q$, $y^T_r$, and $y^T_i,y^D_i$ for $i\in\Nc\setminus\{p,q,r\}$, with $z_1=y^D_{c_0}$ and $z_{2n-3}=y^T_p$.
Then $m=2n-3$, every tour with $y^T_p=0$ visits $p$ by its drone path, and
\[
\Fc_0=\Bcb{w\in Q_\TSPD : y^T_p=0,\ y^D_q=0,\ y^T_r=0,\ y^C_i=1\ \forall i\in\Nc\setminus\{p,q,r\}},
\]
in which $p$ and $r$ are combined or drone nodes, $q$ is a combined or truck node, and every other customer node is a combined node.
Condition (ii) of Lemma~\ref{lem:lift_frame} holds, since $z_1=y^D_{c_0}$ and $y^D_r$ is not among $z_1,\ldots,z_{2n-3}$.

For condition (i) of Lemma~\ref{lem:lift_frame}, we need $2n^2-2n+1$ affinely independent tours in $\Fc_0$ with $x^D(\delta^+(\Sc))=1$. We use five groups of tours.

First, by Proposition~\ref{prop:ham_sec} and Lemma~\ref{lem:relations}\ref{lem:rel_face_ham}, $\Fc^C\subseteq\Fc_0$ contains $n^2-n-1$ affinely independent tours with $x^D(\delta^+(\Sc))=1$.

Second, take each of the $n^2-n-|\Sc|(|\Sc|-1)$ arcs $(i,j)\in\Ac\setminus(\gamma(\Sc)\cup\delta^+(r)\cup\delta^-(r))$. Take the truck path given by Lemma~\ref{lem:paths} with $u=r$, and obtain the drone path from it by inserting $r$ between $i$ and $j$.
The resulting tour has $r$ as its only drone node and no truck node. Since $(i,j)\notin\gamma(\Sc)$ and $r\notin\Sc$, its drone path visits $\Sc$ consecutively.

Third, let $p$ be the only drone node, and obtain the drone path from the truck path by inserting $p$ into one arc.
For each $(i,j)\in\gamma(\Sc\setminus\{p\})$, take the truck path $0\to\omega(\Sc\setminus\{p\})\to\omega(\Nc\setminus\Sc)\to0'$ with $i$ immediately followed by $j$, and insert $p$ between $i$ and $j$.
For each $s\in\Sc\setminus\{p\}$, take the same form with $s$ last in $\omega(\Sc\setminus\{p\})$ and $c_0$ first in $\omega(\Nc\setminus\Sc)$, and insert $p$ between $s$ and $c_0$.
Also, take the truck path $0\to\omega(\Nc\setminus\Sc)\to\omega(\Sc\setminus\{p\})\to0'$ with $c_0$ last and $s$ first, and insert $p$ between $c_0$ and $s$.
These $(|\Sc|-1)(|\Sc|-2)+2(|\Sc|-1)$ drone paths visit $\Sc$ consecutively.

Fourth and fifth, take two tours in which $q$ is a truck node.
In the fourth, the truck and drone paths are, respectively,
\begin{align*}
&0\to\omega(\Sc\setminus\{q\})\to c_0\to q\to\omega(\Nc\setminus(\Sc\cup\{r,c_0\}))\to0',\\
&0\to\omega(\Sc\setminus\{q\})\to c_0\to r\to\omega(\Nc\setminus(\Sc\cup\{r,c_0\}))\to0',
\end{align*}
and we let $c_1$ be the node following $q$ in the truck path.
In the fifth, they are, respectively,
\begin{align*}
&0\to\omega(\Sc\setminus\{p,q\})\to q\to\omega(\Nc\setminus\Sc)\to0',\\
&0\to\omega(\Sc\setminus\{p,q\})\to p\to\omega(\Nc\setminus\Sc)\to0',
\end{align*}
with $c_0$ first in $\omega(\Nc\setminus\Sc)$, and we let $b$ be the node preceding $q$ in the truck path ($b=0$ if $\Sc=\{p,q\}$).
In both tours, the truck node $q$ lies between the same two consecutive combined nodes as the drone node, and the drone path visits $\Sc\setminus\{q\}$ consecutively.

All these tours are feasible, lie in $\Fc_0$, and satisfy $x^D(\delta^+(\Sc))=1$. Their number is
\[
(n^2-n-1)+\bigl(n^2-n-|\Sc|(|\Sc|-1)\bigr)+(|\Sc|-1)(|\Sc|-2)+2(|\Sc|-1)+2=2n^2-2n+1.
\]
To show affine independence, consider the vector $(x^T-x^D,\,y^T,\,y^D)$ of each tour, which is zero for the first group. Hence, if $\sum_w c_w\,w=0$ and $\sum_w c_w=0$ for some coefficients $c_w$ of all these tours, then these vectors over the other groups form a vanishing linear combination with the same coefficients; it therefore suffices to show that these vectors are linearly independent, since the coefficients of the first group then vanish by its affine independence.
A tour inserting $r$ into $(i,j)$ has entry $1$ at $(i,j)$, entries $-1$ at $(i,r)$ and $(r,j)$, and $y^D_r=1$.
A tour inserting $p$ into $(i,j)$ has entry $1$ at $(i,j)$, entries $-1$ at $(i,p)$ and $(p,j)$, and $y^D_p=1$.
The fourth tour has entries $1$ at $(c_0,q)$ and $(q,c_1)$, entries $-1$ at $(c_0,r)$ and $(r,c_1)$, and $y^T_q=y^D_r=1$.
The fifth tour has entries $1$ at $(b,q)$ and $(q,c_0)$, entries $-1$ at $(b,p)$ and $(p,c_0)$, and $y^T_q=y^D_p=1$.
Suppose a linear combination of these vectors vanishes; we show that all coefficients are zero.
The entry at $y^T_q$ shows that the coefficients of the fourth and fifth tours sum to zero.
At an arc of $\gamma(\Sc\setminus\{p\})$ other than $(b,q)$, only the vector of the tour inserting $p$ into that arc has a nonzero entry, and hence its coefficient is zero; if $b\neq0$, the entry at $(b,q)$ shows that the tour inserting $p$ into $(b,q)$ has the negative of the coefficient of the fifth tour.
At $(s,p)$ for $s\in\Sc\setminus\{p\}$, the remaining nonzero entries come from the tour inserting $p$ between $s$ and $c_0$ and, if $s=b$, from the tour inserting $p$ into $(b,q)$ and the fifth tour, whose contributions cancel; so every tour inserting $p$ between $s$ and $c_0$ has coefficient zero; likewise, the entry at $(p,s)$ shows that every tour inserting $p$ between $c_0$ and $s$ has coefficient zero, except possibly for $s=q$.
At an arc outside $\gamma(\Sc)$ not incident to $r$, the tour inserting $r$ into it has entry $1$, and besides these, nonzero entries at such arcs occur only at $(c_0,q)$, $(c_0,p)$, $(q,c_1)$, $(q,c_0)$, $(p,c_0)$, and, if $b=0$, at $(0,q)$ and $(0,p)$. 
Hence the tours inserting $r$ into all other such arcs have coefficient zero.
Now, at $(p,r)$, only the tour inserting $r$ into $(p,c_0)$ remains, so its coefficient is zero. 
Then at $(p,c_0)$, only the fifth tour remains, so its coefficient is zero, and hence so is that of the fourth.
If $b\neq0$, the entry at $(b,q)$ now shows that the tour inserting $p$ into that arc has coefficient zero.
In either case, the entry at $(p,q)$ then shows that the tour inserting $p$ between $c_0$ and $q$ has coefficient zero.
For each remaining tour inserting $r$ into an arc $(i,j)$, the entry at $(i,j)$ gives zero for its coefficient as well.
Finally, choose $a'\in\Sc$ and $b'\in\Nc\setminus\Sc$. 
The all-combined tour whose truck and drone paths are both $0\to a'\to b'\to\omega(\Sc\setminus\{a'\})\to\omega(\Nc\setminus(\Sc\cup\{b'\}))\to0'$ satisfies $x^D(\delta^+(\Sc))=2$.

By Lemma~\ref{lem:lift_frame}, $x^D(\delta^+(\Sc))+\lambda y^T_p\ge1$ is facet-defining for $Q_\TSPD$, where $\lambda=1-\min\{x^D(\delta^+(\Sc)):y^T_p=1\}$.
Set all nodes of $\Sc$ as truck nodes, $r$ as a drone node, and all nodes of $\Nc\setminus(\Sc\cup\{r\})$ as combined nodes; the last set is nonempty since $|\Nc\setminus\Sc|\ge2$.
Take the truck path $0\to\omega(\Sc)\to\omega(\Nc\setminus(\Sc\cup\{r\}))\to0'$ and the drone path $0\to r\to\omega(\Nc\setminus(\Sc\cup\{r\}))\to0'$.
The truck nodes lie between $0$ and the first combined node, where the drone visits $r$, and the drone path contains at least two customer nodes. Hence this is a feasible tour with $y^T_p=1$.
Its drone path visits no node of $\Sc$, so the minimum is $0$ and $\lambda=1$.
By \eqref{eq:1h}, the facet $x^D(\delta^+(\Sc))+y^T_p\ge1$ becomes $x^D(\delta^+(\Sc))\ge y^D_p+y^C_p$, which is exactly the DSEI \eqref{eq:dsei}.
\end{proof}

\section{Proof of Theorem \ref{thm:dtsei_facet}}\label{App:dtsei_facet}
\noindent\textbf{Theorem~\ref{thm:dtsei_facet}.}
Let $\Sc\subseteq\Nc$ satisfy $3\le|\Sc|\le\ceil{\frac{n}{2}}$, and let $p\in\Sc$. Then the DTSEI$^+$ \eqref{eq:dtsei_plus} and the DTSEI$^-$ \eqref{eq:dtsei_minus} are facet-defining for $Q_\TSPD$.
\begin{proof}
We prove the claim for the DTSEI$^+$.
Reversing every tour, i.e., exchanging $0$ and $0'$ and reversing every truck and drone arc, is a permutation of the coordinates that maps $W_\TSPD$ onto itself.
It maps $x^T(\delta^+(\Sc))$ to $x^T(\delta^-(\Sc))$, which equals $x^T(\delta^+(\Sc))$ on $Q_\TSPD$ by \eqref{eq:1b}, and it maps the drone arcs leaving $p$ to those entering $p$.
Hence it maps the face of the DTSEI$^+$ onto that of the DTSEI$^-$, and the claim for the DTSEI$^-$ follows.

Let $\Uc:=\Nc\setminus\Sc$ and $\mathcal{K}:=\{(p,j):j\in\Uc\cup\{0'\}\}$, so that the DTSEI$^+$ becomes $x^T(\delta^+(\Sc))+x^D(\mathcal{K})\ge1$ and $|\mathcal{K}|=n-|\Sc|+1$.
Since $|\Sc|\le\ceil{\frac{n}{2}}$, we have $|\Uc|\ge|\Sc|-1\ge2$.
A tour is tight if and only if either $x^T(\delta^+(\Sc))=1$ and $x^D(\mathcal{K})=0$, or $x^T(\delta^+(\Sc))=0$ and $x^D(\mathcal{K})=1$.
We write $e_{ab}$ and $e_v$ for the unit vectors of an arc $(a,b)$ and a node $v$, and, to verify affine independence, we use the linear map
\[
L(w):=(x^T-x^D,\,y^T,\,y^D)\qquad\text{for } w=(x^T,x^D,y^T,y^D,y^C).
\]
Every all-combined tour satisfies $x^T=x^D$ and $y^T=y^D=0$, so $L$ vanishes on $\Fc^C$.
Hence, if $\sum_w c_w\,w=0$ and $\sum_w c_w=0$ for some coefficients $c_w$ of a set of tours, then $\sum_{w\notin\Fc^C}c_w\,L(w)=0$.
Thus, if the vectors $L(w)$ of the tours $w\notin\Fc^C$ are linearly independent, then $c_w=0$ for these tours, and $c_w=0$ for the remaining all-combined tours follows from their affine independence.
By Theorem~\ref{thm:dimof(Q)}, it suffices to construct $2n^2-2$ affinely independent tight tours and one tour that is not tight.
For the latter, choose $s\in\Sc\setminus\{p\}$ and $b\in\Uc$; the all-combined tour on the path $0\to p\to s\to b\to\omega(\Sc\setminus\{p,s\})\to\omega(\Uc\setminus\{b\})\to0'$ leaves $\Sc$ twice and satisfies $x^D(\mathcal{K})=0$.
Fix $q\in\Sc\setminus\{p\}$.
Let $\Pi$ be the set of Hamiltonian paths in $W_{\text{Ham}}$ that visit $\Sc$ consecutively and whose last node in $\Sc$ is not $p$.
For $x\in\Pi$, the all-combined tour on $x$ is tight, since its truck path leaves $\Sc$ once and the drone successor of $p$ is its truck successor, which lies in $\Sc$, and $L$ vanishes on it.

Suppose first that $|\Sc|\ge4$. 
For the first group, we show that $\Pi$ contains $n^2-n-1-|\mathcal{K}|$ affinely independent paths.
The solution set of the degree equations, $x(\delta^+(\Sc))=1$, and $x_e=0$ for $e\in \mathcal{K}$ has dimension at least $(n^2+n)-(2n+1)-1-|\mathcal{K}|=n^2-n-2-|\mathcal{K}|$, so it suffices to show that every equation $\eta^\top x=\eta_0$ satisfied by all $x\in\Pi$ is a linear combination of these equations.
Fix an ordering $(s_1,\ldots,s_{|\Sc|})$ of $\Sc$ with $s_{|\Sc|}\neq p$ and contract the block $s_1\to\cdots\to s_{|\Sc|}$ into a single node.
By Lemma~\ref{lem:relations}\ref{lem:rel_ham_atsp}, the paths in $\Pi$ with this block correspond to the tours of the contracted ATSP on $|\Uc|+2$ nodes.
For this fixed ordering, expanding the contracted node gives an affine map from ATSP tour incidence vectors to path incidence vectors.
Thus $\eta^\top x=\eta_0$ induces an equation valid for every tour of the contracted ATSP. This equation is implied by the degree equations, which describe the affine hull of the ATSP polytope \citep[Theorem~23(a)]{GroetschelPadberg1985}.
Hence there are numbers $\xi_a$ for $a\in\{0\}\cup\Uc$ and $\psi_b$ for $b\in\Uc\cup\{0'\}$ with $\eta_{ab}=\xi_a+\psi_b$ for the arcs $(a,b)$ between these sets.
We may assume $\xi_0=0$, since adding a constant to every $\xi_a$ and subtracting it from every $\psi_b$ preserves these equations.
With $\xi_0=0$, these numbers are uniquely determined by the values $\eta_{ab}$ on these arcs alone, without using any arc incident to a node in $\Sc$.
Indeed, the arcs $(0,b)$ determine $\psi_b$ for $b\in\Uc$; since $|\Uc|\ge2$, each $a\in\Uc$ has an arc $(a,b)$ with $b\in\Uc\setminus\{a\}$, which determines $\xi_a$; and an arc $(a,0')$ then determines $\psi_{0'}$.
Hence, the numbers $\xi_a$ and $\psi_b$ do not depend on the ordering, and the arcs from $\{0\}\cup\Uc$ to $s_1$ and from $s_{|\Sc|}$ to $\Uc\cup\{0'\}$ give numbers $\psi'_{s_1}$ and $\xi'_{s_{|\Sc|}}$, depending only on $s_1$ and $s_{|\Sc|}$, respectively, such that $\eta_{as}=\xi_a+\psi'_s$ for $s\in\Sc$ and $\eta_{sb}=\xi'_s+\psi_b$ for $s\in\Sc\setminus\{p\}$.
Fixing the part of the path outside the block and varying the ordering of $\Sc$ within the block, $\psi'_{s_1}+\sum_{i=1}^{|\Sc|-1}\eta_{s_is_{i+1}}+\xi'_{s_{|\Sc|}}$ is constant, since $\xi_a$ and $\psi_b$ for the nodes $a$ and $b$ adjacent to the block do not change.
Thus, consider a new node $\bar s$ and extend $\eta$ to the arcs incident to $\bar s$ by $\eta_{\bar ss}:=\psi'_s$ for $s\in\mathcal S$, $\eta_{s\bar s}:=\xi'_s$ for $s\in\mathcal S\setminus\{p\}$, and $\eta_{p\bar s}:=0$.
Every ATSP tour on $\Sc\cup\{\bar{s}\}$ that does not use the arc $(p,\bar{s})$ has the form 
\[\bar{s}\to s_1\to\cdots\to s_{|\Sc|}\to\bar{s}\]
with $s_{|\Sc|}\neq p$, and for its incidence vector $x$, the value $\eta^\top x$ equals $\psi'_{s_1}+\sum_{i=1}^{|\Sc|-1}\eta_{s_is_{i+1}}+\xi'_{s_{|\Sc|}}$; hence, $\eta^\top x$ takes the same value for the incidence vectors $x$ of all these tours.
Since $x_{p\bar{s}}\ge0$ is facet-defining for the ATSP polytope on $|\Sc|+1\ge5$ nodes \citep{GroetschelPadberg1985}, there are coefficients $\hat{\xi}_v$ and $\hat{\psi}_v$ for $v\in\Sc\cup\{\bar s\}$ with $\eta_{ab}=\hat{\xi}_a+\hat{\psi}_b$ for every arc $(a,b)\neq(p,\bar s)$ of the complete digraph on $\Sc\cup\{\bar s\}$.
Substituting $\psi'_s=\eta_{\bar{s}s}=\hat{\xi}_{\bar{s}}+\hat{\psi}_s$ and $\xi'_s=\eta_{s\bar{s}}=\hat{\xi}_s+\hat{\psi}_{\bar{s}}$ into $\eta_{as}=\xi_a+\psi'_s$ and $\eta_{sb}=\xi'_s+\psi_b$, and setting $\xi_s:=\hat{\xi}_s-\hat{\xi}_{\bar{s}}$ and $\psi_s:=\hat{\xi}_{\bar{s}}+\hat{\psi}_s$ for $s\in\Sc$ and $\vartheta:=\hat{\xi}_{\bar{s}}+\hat{\psi}_{\bar{s}}$, we obtain $\eta_{ab}=\xi_a+\psi_b+\vartheta$ if $(a,b)\in\delta^+(\Sc)\setminus \mathcal{K}$ and $\eta_{ab}=\xi_a+\psi_b$ for every other arc not in $\mathcal{K}$, which proves the claim.
We take the all-combined tours on $n^2-n-1-|\mathcal{K}|$ affinely independent paths of $\Pi$.

Second, for each of the $n(n-1)$ arcs $(i,j)\in\Ac\setminus(\delta^+(q)\cup\delta^-(q))$, let the truck path be a path from $0$ to $0'$ that visits every node of $\Nc\setminus\{q\}$ exactly once, traverses $(i,j)$, and contains $\omega(\Sc\setminus\{q\})$ as a subpath for an ordering $\omega(\Sc\setminus\{q\})$ whose last node is not $p$ if $i\neq p$.
Such a truck path exists since $|\Sc\setminus\{q\}|\ge3$.
Then, construct the drone path by inserting $q$ between $i$ and $j$.
In this tour, $q$ is the only drone node.
There is no truck node, and the drone successor of $p$ is $q$ if $i=p$ and its truck successor in $\Sc$ otherwise, so the tour is tight.
For this tour $w$, we have $L(w)=(e_{ij}-e_{iq}-e_{qj},\,0,\,e_q)$.

Third, let $Z:=\{y^T_v:v\in\Nc\}\cup\{y^D_v:v\in\Nc\setminus\{q\}\}$, which consists of $2n-1$ variables, and for each $z\in Z$ take a tour $w_z$ in which the node $v$ of $z$ is a truck node or a drone node according to $z$, and every other customer node is combined, except for one drone node $d$ if $z=y^T_v$.
For $z=y^T_v$, let $d:=q$ if $v\neq q$, and let $d\in\Sc\setminus\{p,q\}$, otherwise. 
The truck path is $0\to\omega(\Sc\setminus\{d\})\to\omega(\Uc)\to0'$ with $\omega(\Sc\setminus\{d\})$ starting at $p$, and the drone path is obtained from the truck path by replacing $v$ with $d$; hence, $d$ is the only drone node, and it lies between the same two consecutive combined or depot nodes as $v$.
For $z=y^D_p$, the truck path is $0\to\omega(\Sc\setminus\{p\})\to\omega(\Uc)\to0'$, and the drone path inserts $p$ between the first two nodes of $\omega(\Sc\setminus\{p\})$.
For $z=y^D_v$ with $v\in\Sc\setminus\{p,q\}$, the truck path visits $\Sc\setminus\{v\}$ consecutively starting at $p$, and the drone path inserts $v$ right after $p$.
For $z=y^D_v$ with $v\in\Uc$, the truck path is $0\to\omega(\Sc)\to\omega(\Uc\setminus\{v\})\to0'$ with $\omega(\Sc)$ starting at $p$, and the drone path inserts $v$ right before $0'$.
In each case, the truck path leaves $\Sc$ once, and the drone successor of $p$, if any, lies in $\Sc$ since $|\Sc|\ge3$, so $w_z$ is tight.
Among the variables in $Z$, only $z$ equals one in $w_z$, except that $y^D_d$ also equals one in $w_{y^T_q}$, and no tour $w_z$ with $z=y^D_v$ has a truck node.

Fourth, for each $(p,j)\in \mathcal{K}$, we take a tour $\hat{w}_j$ with $x^T(\delta^+(\Sc))=0$ and $x^D_{pj}=1$.
Write $\Uc=\{g_1,\ldots,g_{|\Uc|}\}$ and $\Sc\setminus\{p\}=\{d_2,\ldots,d_{|\Sc|}\}$, where $|\Uc|\ge|\Sc|-1$, and let the truck path be $0\to g_1\to\cdots\to g_{|\Uc|}\to0'$.
If $j\in\Uc$, let $g_1=j$ and let the drone path be $0\to p\to g_1\to d_2\to g_2\to\cdots\to g_{|\Sc|-1}\to d_{|\Sc|}\to g_{|\Sc|}\to\cdots\to g_{|\Uc|}\to0'$.
If $j=0'$, let the drone path be $0\to d_2\to g_1\to\cdots\to d_{|\Sc|}\to g_{|\Sc|-1}\to g_{|\Sc|}\to\cdots\to g_{|\Uc|}\to p\to0'$, where, in both cases, the subpath $g_{|\Sc|}\to\cdots\to g_{|\Uc|}$ is empty if $|\Uc|=|\Sc|-1$.
In both cases, there is no truck node, and each operation contains at most one drone node; hence, the tour is feasible.

These $(n^2-n-1-|\mathcal{K}|)+n(n-1)+(2n-1)+|\mathcal{K}|=2n^2-2$ tours are affinely independent.
Indeed, let $\sum_w c_w\,w=0$ and $\sum_w c_w=0$ for some coefficients $c_w$ of these tours.
The entry at $x^D_{pj}$ for $(p,j)\in \mathcal{K}$ is nonzero only for $\hat{w}_j$, so the fourth group coefficients vanish.
The entry at $y^T_v$ is then nonzero only for $w_{y^T_v}$; hence, these coefficients vanish.
Since the entry at $y^D_v$ for $v\neq q$ is then nonzero only for $w_{y^D_v}$, the remaining third group coefficients vanish.
At an arc $(i,j)$ not incident to $q$, the entry of $L(w)$ is then nonzero only for the second group tour $w$ of $(i,j)$, so the second group coefficients vanish.
Finally, the first group is affinely independent.

Now suppose $\Sc=\{p,q,s\}$, and choose $o_1\in\Uc$ and $\Rc:=\Uc\setminus\{o_1\}\neq\emptyset$.
For the first group, we show that $\Pi$ contains $n^2-n-2-|\mathcal{K}|$ affinely independent paths.
Every $x\in\Pi$ satisfies $\phi(x):=x_{pq}-x_{qs}-x_{sp}=0$, since the path $x$ visits the nodes of $\Sc$ consecutively in one of the orders $p\to q\to s$, $p\to s\to q$, $q\to p\to s$, and $s\to p\to q$.
Adding $\phi(x)=0$ to the degree equations, $x(\delta^+(\Sc))=1$, and $x_e=0$ for $e\in \mathcal{K}$ lowers the dimension of their solution set by at most one; hence, it suffices to show that every equation $\eta^\top x=\eta_0$ satisfied by all $x\in\Pi$ is a linear combination of these equations and $\phi(x)=0$.
The same block contraction and affine expansion give the coefficients outside $\Sc$ as before and reduce the remaining argument to tours on $\Sc\cup\{\bar s\}$ that avoid $(p,\bar s)$.
Each ATSP tour on $\Sc\cup\{\bar s\}$ has the form $\bar s\to s_1\to s_2\to s_3\to\bar s$ for an ordering $(s_1,s_2,s_3)$ of $\Sc$, and it avoids $(p,\bar s)$ exactly when $s_3\neq p$; hence, the tours avoiding $(p,\bar s)$ are the four tours in which $s_1\to s_2\to s_3$ is one of these orders, and $\eta^\top x$ takes the same value on them.
The ATSP polytope on four nodes has six vertices and dimension $5$ \citep{Grotschel1977}; hence, it is a simplex, whose two vertices other than the four tours are $\bar s\to q\to s\to p\to\bar s$ and $\bar s\to s\to q\to p\to\bar s$.
Since $(x_{p\bar s},\phi(x))$ takes the linearly independent values $(1,-2)$ and $(1,0)$ at these two vertices, the affine hull of the four tours is described by the degree equations, $x_{p\bar s}=0$, and $\phi(x)=0$.
Therefore, $\eta_{ab}=\hat{\xi}_a+\hat{\psi}_b+\theta\phi_{ab}$ for some number $\theta$ and every arc $(a,b)\neq(p,\bar s)$ of the complete digraph on $\Sc\cup\{\bar s\}$, where $\phi_{ab}$ is the coefficient of $x_{ab}$ in $\phi$.
Since $\phi$ involves only arcs within $\Sc$, the substitution above yields the same expressions for $\eta$ except for the additional term $\theta\phi_{ab}$, which proves the claim, and we take the all-combined tours on these paths as the first group.

In the second group, consider an arc in $\{(s,p)\}\cup\{(a,s):a\in\{0\}\cup\Uc\}$.
A truck path that traverses the arc and visits $p$ and $s$ consecutively leaves $\Sc$ from $p$.
Since the drone also traverses the arc on which the truck leaves $\Sc$, the resulting tour is not tight.
Hence, we keep only the other $(n-1)^2$ arcs.

The third group is constructed as for $|\Sc|\ge4$, with the orderings $p\to q\to s$ of $\Sc$ and $q\to s$ of $\Sc\setminus\{p\}$.
In the third group and the tours below, we take $\omega(\Uc)=o_1\to\omega(\Rc)$.
Let $r$ be the first node of $\omega(\Rc)$.

The fourth group is constructed as for $|\Sc|\ge4$.

We add $n$ tours in which the truck path leaves $\Sc$ once and the drone path, if it visits $p$, goes from $p$ to $q$; hence, these tours are tight.
In $A_0$, the truck and drone paths are $0\to p\to q\to o_1\to\omega(\Rc)\to0'$ and $0\to s\to p\to q\to o_1\to\omega(\Rc)\to0'$.
In $A_a$ for $a\in\Uc$, they are $0\to a\to p\to q\to\omega(\Uc\setminus\{a\})\to0'$ and $0\to a\to s\to p\to q\to\omega(\Uc\setminus\{a\})\to0'$.
In $A'$, they are $0\to q\to s\to p\to o_1\to\omega(\Rc\setminus\{r\})\to0'$ and $0\to q\to s\to r\to o_1\to\omega(\Rc\setminus\{r\})\to0'$.
In $A''$, they are $0\to o_1\to q\to\omega(\Rc)\to0'$ and $0\to s\to o_1\to p\to q\to\omega(\Rc)\to0'$.
Then $L(A_0)=(e_{0p}-e_{0s}-e_{sp},0,e_s)$, $L(A_a)=(e_{ap}-e_{as}-e_{sp},0,e_s)$, $L(A')=(e_{sp}+e_{po_1}-e_{sr}-e_{ro_1},e_p,e_r)$, and $L(A'')=(e_{0o_1}+e_{o_1q}-e_{0s}-e_{so_1}-e_{o_1p}-e_{pq},0,e_p+e_s)$.

The number of tours is $(n^2-n-2-|\mathcal{K}|)+(n-1)^2+(2n-1)+|\mathcal{K}|+n=2n^2-2$.
As before, let $c_w$ be coefficients of these tours with $\sum_w c_w\,w=0$ and $\sum_w c_w=0$.
The coefficients of the fourth group and of $w_z$ for $z\in Z\setminus\{y^T_p,y^D_p,y^D_s,y^D_r\}$ vanish.
The entry of $L(w)$ at $(a,s)$ with $a\in\Uc$ is nonzero only for $w=A_a$. 
Since the second group omits these arcs, $c_{A_a}=0$ for every $a\in\Uc$.

Among the remaining tours, the entry at $(0,s)$ is $-1$ for $A_0$ and $A''$ and zero for the others, and the entry at $(s,p)$ is $-1$ for $A_0$, $1$ for $A'$, and zero for the others, since the second group omits these arcs; hence, $c_{A''}=-c_{A_0}$ and $c_{A'}=c_{A_0}=:\mu$.
The entry at $y^T_p$ is nonzero only for $w_{y^T_p}$ and $A'$, and the entry at $y^D_p$ only for $w_{y^D_p}$ and $A''$; hence, $c_{w_{y^T_p}}=-\mu$ and $c_{w_{y^D_p}}=\mu$.
Similarly, the entry at $y^D_s$ is nonzero only for $w_{y^D_s}$, $A_0$, and $A''$, and the entry at $y^D_r$ only for $w_{y^D_r}$ and $A'$; hence, $c_{w_{y^D_s}}=0$ and $c_{w_{y^D_r}}=-\mu$.
Hence, the tours outside the first and second groups contribute $\mu(L(A_0)-L(A'')-L(w_{y^T_p})+L(w_{y^D_p})+L(A')-L(w_{y^D_r}))$ to $\sum_w c_w\,L(w)$.
At an arc $(i,j)$ not incident to $q$, the only second group tour with a nonzero entry is the tour of $(i,j)$, where the entry is $1$; hence, its coefficient is the entry at $(i,j)$ of $-\mu\bigl(L(A_0)-L(A'')-L(w_{y^T_p})+L(w_{y^D_p})+L(A')-L(w_{y^D_r})\bigr)$.
Among the arcs $(p,j)$ with $j\in\Uc\cup\{0'\}$, only $(p,o_1)$ has a nonzero entry in $L(A_0)-L(A'')-L(w_{y^T_p})+L(w_{y^D_p})+L(A')-L(w_{y^D_r})$, and this entry is $1$, coming from $L(A')$; hence, the coefficient of the second group tour of $(p,o_1)$ is $-\mu$, and those of $(p,j)$ for the other $j\in\Uc\cup\{0'\}$ are zero.
Finally, apply $\phi$ to the truck parts of the combination.
The first group contributes zero.
The truck path of a second group tour avoids $q$; hence, $\phi$ equals $-x_{sp}$ on it.
For the second group tour constructed for an arc $(p,j)$ with $j\in\Uc\cup\{0'\}$, the truck path visits $s$ right before $p$; hence, $\phi$ equals $-1$ on it.
For every other second group tour, the truck path visits $p$ right before $s$; hence, $\phi$ equals zero on it.
The values of $\phi$ on the truck paths of $A_0$, $A'$, and $w_{y^D_p}$ are $1$, $-2$, and $-1$, while they are zero on those of $A''$, $w_{y^T_p}$, and $w_{y^D_r}$.
Hence $0=\mu-2\mu-\mu+\mu=-\mu$, so $\mu=0$, all coefficients outside the first group vanish, and the first group is affinely independent.
\end{proof}

\section{Proof of Theorem \ref{thm:tcidci_facet}}\label{App:tcidci_facet}
\noindent\textbf{Theorem~\ref{thm:tcidci_facet}.}
(i) If $n\ge2s+1$, then the TCI is facet-defining for $Q_\TSPD$. (ii) If $\Nc \setminus (\Hc \cup \Tc_1\cup \cdots\cup \Tc_s) \neq \emptyset$, then the DCI is facet-defining for $Q_\TSPD$.
\begin{proof}
As shown in the proof of Proposition~\ref{prop:comb_val}, up to linear combinations of \eqref{eq:1c}, \eqref{eq:1f}, and \eqref{eq:1h}, which hold for every point of $Q_\TSPD$, the TCI and DCI are equivalent to:
\begin{align}
&x^T(\gamma(\Hc))+\sum_{k=1}^{s}x^T(\gamma(\Tc_k))+\sum_{v\in\Hc}y^D_v+\sum_{k=1}^{s}\sum_{v\in\Tc_k\setminus(\Hc\cup R_k)}y^D_v\le\beta,\label{eq:tci}\\
&x^D(\gamma(\Hc))+\sum_{k=1}^{s}x^D(\gamma(\Tc_k))+\sum_{v\in\Hc}y^T_v+\sum_{k=1}^{s}\sum_{v\in\Tc_k\setminus(\Hc\cup\{r_k\})}y^T_v\le\beta,\label{eq:dci}
\end{align}
respectively, where $\beta:=|\Hc|+\sum_{k=1}^{s}(|\Tc_k|-1)-\frac{s+1}{2}$.
Since equivalent inequalities define the same face of $Q_\TSPD$, we prove the theorem for \eqref{eq:tci} and \eqref{eq:dci}.
In this proof, we write $\varphi(x):=x(\gamma(\Hc))+\sum_{k=1}^{s}x(\gamma(\Tc_k))$, and we denote by $c^D_v$ the coefficient of $y^D_v$ in \eqref{eq:tci} and by $c^T_v$ the coefficient of $y^T_v$ in \eqref{eq:dci}.
Thus $c^D_v=1$ if $v\in\Hc\cup\bigcup_k(\Tc_k\setminus R_k)$ and $c^D_v=0$ otherwise.
Similarly, $c^T_v=1$ if $v\in\Hc\cup\bigcup_k(\Tc_k\setminus\{r_k\})$ and $c^T_v=0$ otherwise.
Since $|\Hc\cap\Tc_k|=1$ and the teeth are disjoint, the sets $\gamma(\Hc),\gamma(\Tc_1),\ldots,\gamma(\Tc_s)$ are pairwise disjoint, so $\varphi(x)$ counts the arcs of a path that lie inside $\Hc$ or inside a tooth.

We first introduce paths used in both parts.
Let $\Oc:=\Nc\setminus(\Hc\cup\Tc_1\cup\cdots\cup\Tc_s)$.
For $k\in\{1,\ldots,s\}$, let $j_1,\ldots,j_{s-1}$ be an arbitrary ordering of the elements of $\{1,\ldots,s\}\setminus\{k\}$. For $t=1,\ldots,\frac{s-1}{2}$, let
\[
Y_t:\ \omega(\Tc_{j_{2t-1}}\setminus\Hc)\to h_{j_{2t-1}}\to h_{j_{2t}}\to\omega(\Tc_{j_{2t}}\setminus\Hc),
\]
where $\omega(\Hc\setminus\{h_1,\ldots,h_s\})$ is inserted between $h_{j_1}$ and $h_{j_2}$ in $Y_1$, and let
\[
B^k:\ Y_1\to Y_2\to\cdots\to Y_{\frac{s-1}{2}},
\]
that is, the last node of $Y_t$ is followed by the first node of $Y_{t+1}$.
The arcs of $B^k$ in $\gamma(\Hc)$ or in a tooth are as follows. For each $j\neq k$, the nodes of $\Tc_j$ appear consecutively, namely $\omega(\Tc_j\setminus\Hc)$ next to $h_j$, so $B^k$ contains $|\Tc_j|-1$ arcs of $\gamma(\Tc_j)$. The nodes of $\Hc\setminus\{h_k\}$ form one segment in each $Y_t$, so $B^k$ contains $|\Hc|-1-\frac{s-1}{2}$ arcs of $\gamma(\Hc)$. The remaining $\frac{s-3}{2}$ arcs, from the last node of $Y_t$ to the first node of $Y_{t+1}$, join outer nodes of the different teeth $\Tc_{j_{2t}}$ and $\Tc_{j_{2t+1}}$, so they lie neither in $\gamma(\Hc)$ nor in a tooth.
We use the paths
\begin{align*}
P&:\ 0\to\omega(\Tc_s\setminus\Hc)\to h_s\to B^s\to\omega(\Oc)\to0',\\
P_k&:\ 0\to\omega(\Tc_k\setminus\Hc)\to B^k\to\omega(\Oc)\to0',\\
P'_k&:\ 0\to B^k\to\omega(\Oc)\to0'\ \text{ with $h_k$ inserted right after $h_{j_1}$},
\end{align*}
which visit $\Nc$, $\Nc\setminus\{h_k\}$, and $\Nc\setminus(\Tc_k\setminus\Hc)$, respectively.
Let $\Ec:=\gamma(\Hc)\cup\gamma(\Tc_1)\cup\cdots\cup\gamma(\Tc_s)$.
Counting the arcs of $\Ec$ inside the teeth and inside $\Hc$, we obtain
\[
|P\cap \Ec|=\beta,\qquad |P_k\cap \Ec|=\beta-1,\qquad |P'_k\cap \Ec|=\beta-|\Tc_k\setminus\Hc|+1.
\]
Moreover, for $v\notin\{h_1,\ldots,h_s\}\cup R_1\cup\cdots\cup R_s$, let $P\setminus v$ be the path obtained from $P$ by deleting $v$ and joining its predecessor directly to its successor.
Each tooth keeps a node outside $\Hc$, because $r_k$ remains when $R_k=\{r_k\}$ and $|\Tc_k\setminus\Hc|\ge2$ when $R_k=\emptyset$. Hence $P\setminus v$ still visits every tooth consecutively and $\Hc$ in the same blocks, and $|(P\setminus v)\cap \Ec|=\beta-c^D_v$.

By Proposition~\ref{prop:comb_val} and the upper bound $\dim Q_\TSPD\le2n^2-2$ of Theorem~\ref{thm:dimof(Q)}, it suffices to find $2n^2-2$ affinely independent tight tours and one tour that is not tight.
We use the unit vectors $e_{ab}$, $e_v$ and the linear map $L$ of the proof of Theorem~\ref{thm:dtsei_facet}, which vanishes on $\Fc^C$, to show affine independence.

Consider (i).
First, for each $v\in\Nc$, identify the arc $(v,0')$ entering the terminal depot with the arc $(v,0)$ returning to the ATSP depot, as in Lemma~\ref{lem:relations}\ref{lem:rel_ham_atsp}.
Since the handle and teeth contain only customers, this identification preserves $\varphi(x)$.
Thus, $\varphi(x)\le\beta$ is the comb inequality of the ATSP on $\Nc\cup\{0\}$ with the same handle and teeth.
As this ATSP has $n+1\ge7$ nodes, the comb inequality is facet-defining by \citet{Fischetti91}.
By Lemma~\ref{lem:relations}\ref{lem:rel_face_ham}, $\Fc^C$ contains $n^2-n-1$ affinely independent tours with $\varphi(x^T)=\beta$, which are tight since $y^D=0$, and a tour that is not tight.

Second, since $n\ge2s+1$, we can choose $u\in\Nc\setminus\{h_1,\ldots,h_s,r_1,\ldots,r_s\}$. 
Then, $u$ lies in at most one of $\Hc,\Tc_1,\ldots,\Tc_s$: it lies in $\Oc$, or in $\Hc\setminus\{h_1,\ldots,h_s\}$, or in $(\Tc_k\setminus\Hc)\setminus\{r_k\}$ for some $k$.
Hence the coefficient $c^D_u$ of $y^D_u$ in \eqref{eq:tci} is $0$ if $u\in\Oc$, and $1$ in the other two cases.
Replacing $\Hc$ and each $\Tc_k$ by $\Hc\setminus\{u\}$ and $\Tc_k\setminus\{u\}$, which changes at most one of these sets, gives a comb on $\Nc\setminus\{u\}$ with the same $h_k$ and $r_k$. 
Its right-hand side is $\beta-c^D_u$, since $|\Hc|+\sum_k(|\Tc_k|-1)$ decreases by $1$ exactly when $u\in\Hc\cup\Tc_1\cup\cdots\cup\Tc_s$.
We claim that, for each arc $(i,j)\in\Ac\setminus(\delta^+(u)\cup\delta^-(u))$, there is a path from $0$ to $0'$ that visits $\Nc\setminus\{u\}$, traverses $(i,j)$, and has exactly $\beta-c^D_u$ arcs in $\Ec$.
We now identify $(v,0')$ with $(v,0)$ for each $v\in\Nc\setminus\{u\}$.
By Lemma~\ref{lem:relations}\ref{lem:rel_ham_atsp}, this gives a bijection between Hamiltonian paths from $0$ to $0'$ on $\Nc_0\setminus\{u\}$ and ATSP tours on $(\Nc\setminus\{u\})\cup\{0\}$.
Let $Q_u$ denote the resulting ATSP polytope.
Under this identification, the inequality
\[
x(\gamma(\Hc\setminus\{u\}))+\textstyle\sum_{k=1}^{s}x(\gamma(\Tc_k\setminus\{u\}))\le\beta-c^D_u
\]
is the comb inequality of this ATSP for the comb obtained above.
As $|(\Nc\setminus\{u\})\cup\{0\}|\ge 2s+1 \ge 7$, it is facet-defining for $Q_u$ by \citet{Fischetti91}. Let $F_u$ be this facet.
Suppose that some arc $(a,b)$ of the ATSP digraph is used by no tour in $F_u$.
Reversing an ATSP tour preserves the number of arcs internal to the handle and to each tooth.
Thus the reverse of every tour in $F_u$ also belongs to $F_u$, so no tour in $F_u$ uses $(b,a)$ either.
Consequently, $F_u$ is contained in both faces
\[
\{x\in Q_u:x_{ab}=0\}\quad\text{and}\quad\{x\in Q_u:x_{ba}=0\}.
\]
These faces are proper and distinct, since the complete digraph admits a Hamiltonian cycle using $(a,b)$ but not $(b,a)$, and its reverse uses $(b,a)$ but not $(a,b)$.
This contradicts the maximality of $F_u$ as a proper face of $Q_u$.
Hence every arc of the ATSP digraph belongs to a tour in $F_u$.
By the above bijection, the claim follows.

Now, for each of the $n(n-1)$ arcs $(i,j)$ not incident to $u$, let the truck path $\bar{P}^T$ be such a path for $(i,j)$. Writing $\bar{P}^T$ as $0\to\cdots\to i\to j\to\cdots\to0'$, let $\bar{P}^D$ be
\[
0\to\cdots\to i\to u\to j\to\cdots\to0'.
\]
Together, they form a tour $\hat{w}^{ij}$ in which $u$ is the only drone node, and there is no truck node. It is tight, and $L(\hat{w}^{ij})=(e_{ij}-e_{iu}-e_{uj},\,0,\,e_u)$.

Third, for each $v\in\Nc\setminus\{u\}$, we take a tight tour with $y^T=0$ in which every customer node outside a set $D_v\ni v$ is combined, and $D_v$ is the set of drone nodes.
If $v\notin\{h_1,\ldots,h_s\}\cup R_1\cup\cdots\cup R_s$, let $D_v=\{v\}$, the truck path $P\setminus v$, and the drone path $P$; then $|(P\setminus v)\cap \Ec|+c^D_v=\beta$.
If $v=h_k$, let $D_v=\{h_k\}$, the truck path $P_k$, and the drone path obtained from $P_k$ by inserting $h_k$ right after $0$; then $|P_k\cap \Ec|+c^D_{h_k}=\beta$.
If $R_k=\{v\}$, let $D_v=\Tc_k\setminus\Hc$ and the truck path $P'_k$. The drone path is obtained from $P'_k$ by inserting the nodes of $\Tc_k\setminus\Hc$ into distinct arcs of $P'_k$. This is possible because $P'_k$ has $n-|\Tc_k\setminus\Hc|+1\ge|\Tc_k\setminus\Hc|$ arcs, as $|\Tc_k\setminus\Hc|\le\ceil{\frac{n}{2}}$. Then $|P'_k\cap \Ec|+\sum_{v'\in D_v}c^D_{v'}=\beta-|\Tc_k\setminus\Hc|+1+(|\Tc_k\setminus\Hc|-1)=\beta$.
In each case, every drone node lies between two consecutive combined or depot nodes, so the tour is feasible.

Fourth, for each $o\in\Nc$, we take a tight tour in which $o$ is the only truck node.
If $o\neq u$, we again use $u$ as the drone node: the truck path is $P\setminus u$, and the drone path is $P\setminus u$ with $o$ replaced by $u$.
If $o=u$, we use $h_1$ as the drone node instead of $u$, since $h_1$ always exists and $P_1$ is a tight path that misses only $h_1$. 
Then, let the truck path be $P_1$, and the drone path be $P_1$ with $u$ replaced by $h_1$.
The truck node and the drone node lie between the same two consecutive combined nodes, and the left-hand side equals $|(P\setminus u)\cap \Ec|+c^D_u=\beta$ and $|P_1\cap \Ec|+c^D_{h_1}=(\beta-1)+1=\beta$, respectively.

The second, third, and fourth groups contain $n(n-1)+(n-1)+n=n^2+n-1$ tours $w$, and the vectors $L(w)$ are linearly independent.
Indeed, consider a vanishing linear combination. The entry at $y^T_o$ is nonzero only for the fourth group tour of $o$, so all fourth group coefficients vanish.
The entry at $y^D_{r_k}$ with $R_k=\{r_k\}$ is then nonzero only for the third group tour with $D_v=\Tc_k\setminus\Hc$. After these coefficients vanish, the entry at $y^D_v$ for $v\neq u$ is nonzero only for the third group tour of $v$.
Finally, the entry at $(i,j)$ is nonzero only for $\hat{w}^{ij}$.
Together with the first group, we obtain $(n^2-n-1)+(n^2+n-1)=2n^2-2$ affinely independent tight tours.

Consider (ii).
Choose $u\in\Oc$, which exists by assumption. Then $c^T_u=0$ and $n\ge|\Hc|+\sum_k|\Tc_k\setminus\Hc|+1\ge2s+1\ge7$ since $u$ is a node outside the comb.
The roles of the two vehicles are now exchanged: the paths $P$, $P_k$, $P'_k$, and $P\setminus v$ serve as drone paths, and a node that a drone path skips becomes a truck node.
In every tour below, each truck node lies between the same two consecutive combined or depot nodes as a drone node, i.e., the drone performs a sortie in every operation that contains a truck node; moreover, the drone path contains at least two customer nodes, as required by \eqref{eq:1l}.
For $v\notin\{h_1,\ldots,h_s,r_1,\ldots,r_s\}$, we have $c^T_v=c^D_v$, and $P\setminus v$ is defined as in (i) with $|(P\setminus v)\cap \Ec|=\beta-c^T_v$, since $r_k$ remains in every tooth.
Let $\Yc$ denote the linear span of the vectors $L(w)$ of the tight tours $w$ constructed below.

First, as in (i), $\Fc^C$ contains $n^2-n-1$ affinely independent tours with $\varphi(x^D)=\beta$, which are tight since $y^T=0$, and a tour that is not tight.

Second, we show that $(e_{iu}+e_{uj}-e_{ij},\,e_u,\,0)\in \Yc$ for each of the $n(n-1)$ arcs $(i,j)\in\Ac\setminus(\delta^+(u)\cup\delta^-(u))$, using differences of two tight tours.

Suppose first that $(i,j)\in \Ec$, and either $j\notin\{r_1,\ldots,r_s\}$ or $j=r_k$ with $\Tc_k\setminus\Hc=\{r_k\}$.
Let $P^\circ$ be the path obtained by deleting $u$ from $P\setminus j$ if $j\notin\{h_1,\ldots,h_s,r_1,\ldots,r_s\}$, from $P_k$ if $j=h_k$, and from $P'_k$ if $j=r_k$.
Then $P^\circ$ visits $\Nc\setminus\{u,j\}$, and $|P^\circ\cap \Ec|=\beta-c^T_j$, since $u$ lies in no tooth or handle; in particular, if $j=r_k$, then $|P^\circ\cap \Ec|=|P'_k\cap \Ec|=\beta-|\Tc_k\setminus\Hc|+1=\beta$ and $c^T_{r_k}=0$.
If $i\neq0$, we may assume without loss of generality that $i$ is not the last customer node of $P^\circ$, i.e., the node preceding $0'$ in $P^\circ$.
Indeed, $i\in\Hc\cup\Tc_1\cup\cdots\cup\Tc_s$.
If $\Oc\neq\{u\}$, the last customer node of $P^\circ$ lies in $\Oc\setminus\{u\}$, so it differs from $i$.
If $\Oc=\{u\}$, it lies in $\Tc_\ell\setminus\Hc$ for the last tooth $\Tc_\ell$ of $P^\circ$. Since the teeth in $P^\circ$ can be ordered arbitrarily and $P^\circ$ contains at least two of them, we may choose $\Tc_\ell$ with $i\notin\Tc_\ell$.
Hence $i$ is followed in $P^\circ$ by a customer node $d$, which is trivial if $i=0$; let $f$ be the node following $d$.
If $i=0$, then $f\neq0'$, since $P^\circ$ visits at least two customer nodes, e.g., $r_1,\ldots,r_s$ other than $j$.
Let $w_1$ be the tour with drone path $P^\circ$, only drone node $d$, truck nodes $u$ and $j$, and truck path obtained from $P^\circ$ by replacing $i\to d\to f$ with $i\to u\to j\to f$.
Let $w_2$ be the tour whose drone path is obtained from $P^\circ$ by inserting $u$ into its first arc if $i\neq0$ and into its last arc if $i=0$, with only drone node $d$, only truck node $j$, and the truck path obtained from this drone path by replacing $i\to d\to f$ with $i\to j\to f$.
In both tours, the truck nodes lie between $i$ and $f$, where the drone visits $d$. 
The replaced arc is incident to a depot, and the two new arcs are incident to $u\in\Oc$. 
All three lie outside $\Ec$, so both tours have left-hand side $(\beta-c^T_j)+c^T_j=\beta$, and $L(w_1)-L(w_2)=(e_{iu}+e_{uj}-e_{ij},\,e_u,\,0)$.

Suppose next that $(i,j)\in \Ec$ and $j=r_k$ with $|\Tc_k\setminus\Hc|\ge2$. Since $r_k\notin\Hc$ and the teeth are pairwise disjoint, $(i,r_k)\in\gamma(\Tc_k)$; moreover, $|\Tc_k|\ge3$, so we can choose $d\in\Tc_k\setminus\{i,r_k\}$.
Let
\[
P^\circ:\ 0\to\omega(\Tc_k\setminus\{i,d,r_k\})\to i\to d\to r_k\to B^k\to\omega(\Oc\setminus\{u\})\to0'.
\]
Here $\Tc_k$, including $h_k$, is visited consecutively, the neighbors of $h_k$ in $P^\circ$ are not in $\Hc$, and $B^k$ contains no $h_k$, as in $P_k$; hence $|P^\circ\cap \Ec|=\beta$, as for $P$.
Let $w_1$ be the tour with drone path $P^\circ$, only drone node $d$, only truck node $u$, and truck path obtained from $P^\circ$ by replacing $d$ with $u$.
Let $w_2$ be the tour whose drone path is obtained from $P^\circ$ by inserting $u$ into its last arc, with only drone node $d$, no truck node, and truck path obtained from this drone path by deleting $d$.
Both tours are tight, and $L(w_1)-L(w_2)=(e_{iu}+e_{ur_k}-e_{ir_k},\,e_u,\,0)$.

Finally, suppose that $(i,j)\notin \Ec$. The construction in the first case uses $(i,j)\in \Ec$ only to show that $i$ is not the last customer node of $P^\circ$ when $i\neq0$, so it also applies to the arc $(0,h_1)$ and gives $(e_{0u}+e_{uh_1}-e_{0h_1},\,e_u,\,0)\in \Yc$.
The path $0\to u\to h_1\to\omega(\Tc_1\setminus\Hc)\to B^1\to\omega(\Oc\setminus\{u\})\to0'$ visits $\Tc_1$ consecutively, and the neighbors of $h_1$ are not in $\Hc$, so it meets $\Ec$ in $\beta$ arcs. Taking it as the drone path with only drone node $u$ and no truck node gives a tight tour $w$ with $L(w)=(e_{0h_1}-e_{0u}-e_{uh_1},\,0,\,e_u)$.
Adding these two vectors, we obtain $(0,e_u,e_u)\in \Yc$.
Now consider an arc $(i,j)\notin \Ec$ not incident to $u$.
Since $u\in\Oc$, deleting $u$ leaves the comb unchanged, and the claim in (i) applies with $c^T_u=0$: the arc $(i,j)$ lies on a path $\bar{P}$ from $0$ to $0'$ that visits $\Nc\setminus\{u\}$ with $|\bar{P}\cap \Ec|=\beta$.
Inserting $u$ between $i$ and $j$ keeps the number of arcs in $\Ec$, since $(i,j),(i,u),(u,j)\notin \Ec$. Taking the resulting path as the drone path with only drone node $u$, no truck node, and truck path $\bar{P}$ gives a tight tour $w$ with $L(w)=(e_{ij}-e_{iu}-e_{uj},\,0,\,e_u)$. Hence $(e_{iu}+e_{uj}-e_{ij},\,e_u,\,0)=(0,e_u,e_u)-L(w)\in \Yc$.

Since these three cases cover every arc $(i,j)\in\Ac\setminus(\delta^+(u)\cup\delta^-(u))$, the claim follows.

Third, for each $v\in\Nc\setminus\{u\}$, we take a tight tour whose set of truck nodes is $T_v$, where $T_v:=\Tc_k\setminus\Hc$ if $v=r_k$ and $T_v:=\{v\}$ otherwise.
Let $\tilde{P}$ be $P\setminus v$, $P_k$, or $P'_k$ if $v\notin\{h_1,\ldots,h_s,r_1,\ldots,r_s\}$, $v=h_k$, or $v=r_k$, respectively, and let $b$ be its first customer node; take $b$ as the only drone node and obtain the truck path from $\tilde{P}$ by replacing $b$ with $\omega(T_v)$.
The drone path is $\tilde{P}$, and the truck nodes lie in the same operation as the drone node.
The left-hand side is $(\beta-c^T_v)+c^T_v$, $(\beta-1)+c^T_{h_k}$, or $(\beta-|\Tc_k\setminus\Hc|+1)+(|\Tc_k\setminus\Hc|-1)$, respectively, since $c^T_{r_k}=0$ and $c^T_{v'}=1$ for $v'\in\Tc_k\setminus(\Hc\cup\{r_k\})$; hence the tour is tight.

Fourth, for each $o\in\Nc$, let the drone path be $P$ and the truck path be $P\setminus o$, obtained from $P$ by deleting $o$ and joining its predecessor directly to its successor.
In this tour, $o$ is the only drone node.
Thus, it lies between two consecutive combined or depot nodes, and there is no truck node, so the tour is feasible. It is tight since $|P\cap \Ec|=\beta$ and $y^T=0$.

The $n(n-1)$ vectors $(e_{iu}+e_{uj}-e_{ij},\,e_u,\,0)$ of the second step and the vectors $L(w)$ of the $(n-1)+n$ tours $w$ of the third and fourth steps lie in $\Yc$ and are linearly independent.
Indeed, consider a vanishing linear combination. 
Among the entries at $y^T_v$ for $v\in\Nc$, the vectors of the second step are nonzero only at $y^T_u$, where $u\in\Nc\setminus\{h_1,\ldots,h_s,r_1,\ldots,r_s\}$; hence, the entry at $y^T_{r_k}$ is nonzero only for the third-step tour of $r_k$, whose coefficient therefore vanishes. 
After these coefficients vanish, the entry at $y^T_v$ for $v\neq u$ is nonzero only for the third-step tour of $v$.
Consequently, the remaining third-step coefficients vanish.
Then, the entry at $y^D_o$ is nonzero only for the fourth-step tour of $o$, and the entry at $(i,j)$ only for the second-step vector of $(i,j)$; hence, the remaining coefficients vanish.
Thus, $\dim \Yc\ge n(n-1)+(n-1)+n=n^2+n-1$, and since $\Yc$ is spanned by the vectors $L(w)$ of the tight tours of the second, third, and fourth steps, we can choose $n^2+n-1$ of these tours whose vectors $L(w)$ are linearly independent.
Together with the first group, we obtain $2n^2-2$ affinely independent tight tours, which completes the proof.
\end{proof}

\section{Proof of Proposition \ref{prop:sep_dsei}}\label{App:sep_dsei}
\noindent\textbf{Proposition~\ref{prop:sep_dsei}.}
For a rational point $\bar{w}$ that satisfies \eqref{eq:1g} and \eqref{eq:1h}, the exact separation problem of the DSEIs can be solved in $O(n^3|\Ac|)$ time.
\begin{proof}
It holds that
\[
z^D(\bar{w})=\min_{p\in\Nc}\Bigl\{\min_{\Sc\subsetneq\Nc:\,p\in\Sc}\bar{x}^D(\delta^+(\Sc))-\bar{y}^D_p-\bar{y}^C_p\Bigr\}.
\]
For a fixed $p$, the term $\bar{y}^D_p+\bar{y}^C_p$ is a constant, and, when $\Sc\subsetneq\Nc$ is relaxed to $\Sc\subseteq\Nc$, the inner problem is a minimum $s$--$t$ cut problem in $\Gc$ with arc capacities $\bar{x}^D$, source $s:=p$, and sink $t:=\{0,0'\}$.
Since every arc incident to $0$ leaves $0$, no arc of $\delta^+(\Sc)$ enters $0$ for $\Sc\subseteq\Nc$; hence merging $0$ and $0'$ into a single sink does not change $\bar{x}^D(\delta^+(\Sc))$.
Each of the $n$ inner problems is solved in $O(n^2|\Ac|)$ time by the algorithm of \citet{dinic1970}.
The minimum cut may return $\Sc=\Nc$, but we have $\bar{x}^D(\delta^+(\Nc))=1\ge\bar{y}^D_p+\bar{y}^C_p$ by \eqref{eq:1g} and \eqref{eq:1h}, so this does not affect whether a violated DSEI exists.
\end{proof}

\section{Proof of Proposition \ref{prop:sep_tsei}}\label{App:sep_tsei}
\noindent\textbf{Proposition~\ref{prop:sep_tsei}.}
For nonnegative rational points $\bar{w}$, the exact separation problem of the TSEIs is NP-hard.
\begin{proof}
We reduce the decision version of the minimum $s$--$t$ cut problem with at least $k$ vertices, which is NP-complete \citep{CHEN2016434}, to the decision version of the exact separation problem of the TSEIs, i.e., the question whether $z^T(\bar{w})<0$ for a given point $\bar{w}$.
An instance $I$ of the former consists of an undirected graph $G=(V,E)$, distinct nodes $\hat{s},\hat{t}\in V$, positive edge capacities $c$, a positive integer $k$, and a bound $B$; it asks whether there is $S^*\subseteq V$ with $\hat{s}\in S^*$, $\hat{t}\notin S^*$, $|S^*\setminus\{\hat{s}\}|\ge k$, and $c(\delta(S^*))\le B$ \citep[Definitions 3.1 and 3.2]{CHEN2016434}.
Multiplying $c$ and $B$ by a common denominator, we may assume that $c$ and $B$ are integral.
We may also assume $k\le|V|-2$ and $0\le B<\sum_{e\in E}c_e$, since otherwise $I$ is trivial.

Construct $f(I)$ as follows.
Let $\Nc$ be the disjoint union $(V\setminus\{\hat{t}\})\cup D\cup D'$, where $D$ and $D'$ are sets of new dummy nodes, so that
\begin{equation}\label{eq:np_n}
n=|V|-1+|D|+|D'|.
\end{equation}
We choose the sizes of $D$ and $D'$ so that
\begin{equation}\label{eq:np_k}
\ceil{\tfrac{n}{2}}+1-|D|=k+1.
\end{equation}
We take $|D|:=\max\{0,|V|-2k\}$ and $|D'|:=|D|+2k-|V|+1$. Then $|D'|\ge1$, $|D|,|D'|\le|V|$, and $n=2|D|+2k$ by \eqref{eq:np_n}; hence, \eqref{eq:np_k} holds.
Let $\bar{c}:=1+\sum_{e\in E}c_e$, and define arc capacities $u$ on the digraph $\Gc=(\Nc_0,\Ac)$ with this customer set $\Nc$ as follows.
Each edge $\{a,b\}\in E$ with $a,b\in V\setminus\{\hat{t}\}$ is replaced by the two arcs $(a,b)$ and $(b,a)$, both of capacity $c_{ab}$, and each edge $\{a,\hat{t}\}\in E$ with $a\in V$ by the arc $(a,0')$ of capacity $c_{a\hat{t}}$.
In addition, for every $v\in\Nc\setminus(D'\cup\{\hat{s}\})$, the arc $(v,\hat{s})$ receives capacity $\bar{c}$, which is added to $c_{v\hat{s}}$ if $\{v,\hat{s}\}\in E$, and for every $d\in D'$, the arc $(d,0')$ receives capacity $\bar{c}$.
All other arcs of $\Gc$ have capacity $0$.
Finally, let $f(I)$ be the point $\bar{w}$ with $\bar{x}^T:=u/(B+\frac12)$ and $\bar{y}^T=\bar{y}^C:=0$; the remaining components do not appear in the TSEIs and can be chosen arbitrarily.
This construction takes polynomial time.
For every $\Sc\subseteq\Nc$, the original edge capacities contribute $c(\delta(\Sc\cap V))$ to $u(\delta^+(\Sc))$.

Let $S^*$ be as above and $\Sc:=S^*\cup D$.
Then $|\Sc|=|S^*|+|D|\ge k+1+|D|=\ceil{\frac{n}{2}}+1$ by \eqref{eq:np_k}, so the right-hand side of the TSEI of $\Sc$ is $1$; note that $\Sc\neq\Nc$ since $D'\neq\emptyset$.
The additional capacities $\bar{c}$ contribute nothing to this cut, as the arcs $(v,\hat{s})$ end at $\hat{s}\in\Sc$, and $D'\cap\Sc=\emptyset$.
Hence, $\bar{x}^T(\delta^+(\Sc))=c(\delta(S^*))/(B+\frac12)\le B/(B+\frac12)<1$, and the TSEI of $\Sc$ is violated.

Let the TSEI of $(\Sc,p)$ be violated.
If $|\Sc|\le\ceil{\frac{n}{2}}$, its right-hand side is $\bar{y}^T_p+\bar{y}^C_p=0\le\bar{x}^T(\delta^+(\Sc))$, a contradiction.
Hence $|\Sc|\ge\ceil{\frac{n}{2}}+1$ and $u(\delta^+(\Sc))<B+\frac12<\bar{c}$.
If $\hat{s}\notin\Sc$, any $v\in\Sc$ is the tail of an arc of capacity at least $\bar{c}$ leaving $\Sc$, namely $(v,\hat{s})$ if $v\notin D'$ and $(v,0')$ if $v\in D'$; likewise, any $d\in D'\cap\Sc$ gives the arc $(d,0')$ leaving $\Sc$.
Thus $\hat{s}\in\Sc$ and $D'\cap\Sc=\emptyset$.
Let $S^*:=\Sc\cap V$. Then $\hat{s}\in S^*$, $\hat{t}\notin S^*$, $|S^*\setminus\{\hat{s}\}|\ge|\Sc|-|D|-1\ge k$ by \eqref{eq:np_k}, and $c(\delta(S^*))\le u(\delta^+(\Sc))<B+\frac12$, so $c(\delta(S^*))\le B$ by integrality.

Therefore, $I$ is a yes-instance if and only if $f(I)$ is, and the exact separation problem of the TSEIs is NP-hard.
\end{proof}

\section{Proof of Proposition \ref{prop:sep_dtsei}}\label{App:sep_dtsei}
\noindent\textbf{Proposition~\ref{prop:sep_dtsei}.}
For a rational point $\bar{w}$ that satisfies \eqref{eq:1d}, \eqref{eq:1e}, \eqref{eq:1f}, and \eqref{eq:1h}, the exact separation problems of the DTSEI$^+$ and DTSEI$^-$ can be solved in $O(n^3|\Ac|)$ time.
\begin{proof}
We consider $z^{DT+}(\bar{w})$ first.
For a fixed $p\in\Nc$, rewriting the drone term over the complement of $\Sc$ gives
\[
-\sum_{j\in\Sc\setminus\{p\}}\bar{x}^D_{pj}=-\sum_{j\in\Nc\setminus\{p\}}\bar{x}^D_{pj}+\sum_{j\in\Nc\setminus\Sc}\bar{x}^D_{pj},
\]
and hence
\[
z^{DT+}(\bar{w})=\min_{p\in\Nc}\Bigl\{\min_{\Sc\subsetneq\Nc:\,p\in\Sc}\Bigl(\bar{x}^T(\delta^+(\Sc))+\sum_{j\in\Nc\setminus\Sc}\bar{x}^D_{pj}\Bigr)-\bar{y}^T_p-\sum_{j\in\Nc\setminus\{p\}}\bar{x}^D_{pj}\Bigr\}.
\]
For a fixed $p$, the last two terms are constants.
We assign to each arc $(i,j)\in\Ac$ the capacity $\bar{x}^T_{pj}+\bar{x}^D_{pj}$ when $i=p$ and $j\in\Nc\setminus\{p\}$, and the capacity $\bar{x}^T_{ij}$ otherwise.
Since $p\in\Sc$, the arc $(p,j)$ lies in $\delta^+(\Sc)$ if and only if $j\notin\Sc$, so the capacity of $\delta^+(\Sc)$ equals $\bar{x}^T(\delta^+(\Sc))+\sum_{j\in\Nc\setminus\Sc}\bar{x}^D_{pj}$.

Thus, if we allow $\Sc=\Nc$, the inner problem becomes a minimum $s$--$t$ cut problem in $\Gc$ with source $s:=p$ and sink $t:=\{0,0'\}$, where $0$ and $0'$ can be merged into a single sink as in the proof of Proposition~\ref{prop:sep_dsei}.
Each of the $n$ inner problems is solved in $O(n^2|\Ac|)$ time by the algorithm of \citet{dinic1970}.

For $z^{DT-}(\bar{w})$, we add $\bar{x}^D_{jp}$ instead of $\bar{x}^D_{pj}$ to the capacity of the arc $(p,j)$, which again lies in $\delta^+(\Sc)$ if and only if $j\notin\Sc$.

In both cases, the minimum cut may return $\Sc=\Nc$, which is not a proper subset of $\Nc$.
However, its objective value is nonnegative, since $\bar{x}^T(\delta^+(\Nc))=1$ by \eqref{eq:1d}, and both $\sum_{j\in\Nc\setminus\{p\}}\bar{x}^D_{pj}$ and $\sum_{j\in\Nc\setminus\{p\}}\bar{x}^D_{jp}$ are at most $\bar{y}^D_p+\bar{y}^C_p=1-\bar{y}^T_p$ by \eqref{eq:1e}, \eqref{eq:1f}, and \eqref{eq:1h}.
Hence, $z^{DT+}(\bar w)<0$ if and only if, for some $p\in\mathcal N$, the minimum cut capacity in the network for $p$ is less than $\bar y^T_p+\sum_{j\in\mathcal N\setminus\{p\}}\bar x^D_{pj}$. For $z^{DT-}(\bar w)$, the same criterion applies with $\bar x^D_{jp}$ in place of $\bar x^D_{pj}$ in both the network construction and the threshold.
\end{proof}

\section{Proof of Proposition \ref{prop:sep_tci}}\label{App:sep_tci}
\noindent\textbf{Proposition~\ref{prop:sep_tci}.}
For nonnegative rational points $\bar{w}$, the exact separation problem of the TCIs is NP-hard.
\begin{proof}
We extend the reduction in Appendix~\ref{App:sep_tsei}.
Let $I=(G=(V,E),\hat{s},\hat{t},c,k,B)$ be an instance of the decision version of the minimum $s$--$t$ cut problem with at least $k$ vertices, where $\hat{s},\hat{t}\in V$ are the source and the sink, and, as in Appendix~\ref{App:sep_tsei}, $c$ and $B$ are integral, $1\le k\le|V|-2$, and $0\le B<\sum_{e\in E}c_e$. Let $\bar{c}:=1+\sum_{e\in E}c_e$.

For each $v\in V\setminus\{\hat{t}\}$, we introduce a \emph{bundle} $\Bc_v$ of five nodes $v^1,\ldots,v^5$, and we call $v^1$ the representative of $v$; in particular, $\hat{s}^1$ is the representative of $\hat{s}$.
In addition, we introduce five \emph{gadget nodes} $\Xi:=\{g,b_2,o_2,b_3,o_3\}$ and two sets $D$ and $D'$ of dummy nodes.
The customer set is the disjoint union $\Nc:=\bigcup_{v\in V\setminus\{\hat{t}\}}\Bc_v\cup\Xi\cup D\cup D'$ of these new nodes, so that $n=5|V|+|D|+|D'|$.
We choose the sizes of $D$ and $D'$ so that
\begin{equation}\label{eq:np_tci}
\ceil{\tfrac{n}{2}}+1-|D|=5(k+1).
\end{equation}
We take $|D|:=\max\{0,5|V|-10k-7\}$ and $|D'|:=|D|+10k+8-5|V|$. Then $|D'|\ge1$, $|D|,|D'|\le5|V|$, and $n=2|D|+10k+8$; hence, \eqref{eq:np_tci} holds.
We define arc capacities $u$ on the digraph $\Gc=(\Nc_0,\Ac)$ with this customer set $\Nc$ as follows.
Each edge $\{a,b\}\in E$ with $a,b\in V\setminus\{\hat{t}\}$ gives the two arcs $(a^1,b^1)$ and $(b^1,a^1)$ of capacity $c_{ab}$, and each edge $\{a,\hat{t}\}\in E$ with $a\in V$ gives the arc $(a^1,0')$ of capacity $c_{a\hat{t}}$.
For each bundle $\Bc_v$ and $i=1,\ldots,4$, the arcs $(v^i,v^{i+1})$ and $(v^{i+1},v^i)$ receive capacity $\bar{c}$.
For every $v\in\Nc\setminus(\Xi\cup D'\cup\{\hat{s}^1\})$, the arc $(v,\hat{s}^1)$ receives capacity $\bar{c}$, which is added to its capacity above, if any, and for every $d\in D'$, the arc $(d,0')$ receives capacity $\bar{c}$.
All other arcs have capacity $0$; in particular, the gadget nodes have no incident arc of positive capacity.
Let $f(I)$ be the point $\bar{w}$ with $\bar{x}^T:=u/(B+\frac12)$, $\bar{y}^D_v:=1$ for $v\in\Nc\setminus\{g\}$, and $\bar{y}^D_g:=0$; the remaining components do not appear in the TCIs and can be chosen arbitrarily.
This construction takes polynomial time.

For a comb $\Cc=(\Hc,\Tc_1,\ldots,\Tc_s)$ with anchors $r_1,\ldots,r_s$, let $\Lambda(\Cc)$ denote the left-hand side of \eqref{eq:tci_plus} at $\bar{w}$, so that $\Cc$ gives a violated TCI if and only if $\Lambda(\Cc)<\frac{3s+1}{2}$.

Since the teeth are disjoint and every tooth with $R_k=\emptyset$ has more than $\frac{n}{2}$ nodes outside $\Hc$, at most one tooth has $R_k=\emptyset$.
The $y$-terms of $\Lambda(\Cc)$ are $\bar{y}^D_{h_k}$ for every $k$ and $\bar{y}^D_{r_k}$ for every $k$ with $R_k\neq\emptyset$.
These nodes are distinct; hence, at most one of them is $g$.
Since $\bar{y}^D_v=1$ for $v\in\Nc\setminus\{g\}$, all the other terms equal $1$.
Since all cut terms of $\Lambda(\Cc)$ are nonnegative, $\Lambda(\Cc)\ge2s-2\ge\frac{3s+1}{2}$ if $s\ge5$, and $\Lambda(\Cc)\ge5$ if $s=3$ and no tooth has $R_k=\emptyset$.
Hence, if $\Cc$ gives a violated TCI, then $s=3$ and exactly one tooth, say $\Tc_\ell$, has $R_\ell=\emptyset$.
In this case, the $y$-terms of $\Lambda(\Cc)$ are $\bar{y}^D_{h_1}$, $\bar{y}^D_{h_2}$, $\bar{y}^D_{h_3}$, and $\bar{y}^D_{r_k}$ for $k\neq\ell$.
If $g$ is none of these five nodes, the five terms sum to $5$, and $\Lambda(\Cc)\ge5$.
Therefore, $g$ is one of these nodes, the five terms sum to $4$, and $\Lambda(\Cc)<5$ gives
\begin{equation}\label{eq:np_tci_cut}
\bar{x}^T(\delta^+(\Hc))+\textstyle\sum_{k=1}^{3}\bar{x}^T(\delta^+(\Tc_k))<1.
\end{equation}

Let $S^*\subseteq V$ satisfy $\hat{s}\in S^*$, $\hat{t}\notin S^*$, $|S^*|\ge k+1$, and $c(\delta(S^*))\le B$.
Let $\Hc:=\{g,b_2,b_3\}$, $\Tc_1:=\{g\}\cup\bigcup_{v\in S^*}\Bc_v\cup D$, $\Tc_2:=\{b_2,o_2\}$, and $\Tc_3:=\{b_3,o_3\}$, with $r_2:=o_2$, $r_3:=o_3$, and any $r_1\in\Tc_1\setminus\Hc$.
This is a comb with $s=3$.
By \eqref{eq:np_tci}, $|\Tc_1\setminus\Hc|=5|S^*|+|D|\ge5(k+1)+|D|=\ceil{\frac{n}{2}}+1$, so $R_1=\emptyset$, whereas $R_2=\{o_2\}$ and $R_3=\{o_3\}$.
Since the gadget nodes have no incident arcs of positive capacity, $\bar{x}^T(\delta^+(\Hc))=\bar{x}^T(\delta^+(\Tc_2))=\bar{x}^T(\delta^+(\Tc_3))=0$.
The additional capacities $\bar{c}$ contribute nothing to this cut because every bundle is contained in or disjoint from $\Tc_1$, the arcs $(v,\hat{s}^1)$ end in $\Tc_1$, and $D'\cap\Tc_1=\emptyset$.
Hence $\bar{x}^T(\delta^+(\Tc_1))=c(\delta(S^*))/(B+\frac12)<1$, and
\[
\Lambda(\Cc)=\bar{x}^T(\delta^+(\Tc_1))+\bar{y}^D_g+\bar{y}^D_{b_2}+\bar{y}^D_{o_2}+\bar{y}^D_{b_3}+\bar{y}^D_{o_3}<4+1=5=\tfrac{3s+1}{2}.
\]

Let $\Cc$ give a violated TCI, and let $\Tc_\ell$ be as above.
By \eqref{eq:np_tci_cut}, $u(\delta^+(\Tc_\ell))<B+\frac12<\bar{c}$.
Hence each bundle is contained in or disjoint from $\Tc_\ell$, and $D'\cap\Tc_\ell=\emptyset$.
Moreover, $|\Tc_\ell|>\ceil{\frac{n}{2}}+1\ge5(k+1)>|\Xi|$ by \eqref{eq:np_tci}.
Since $D'\cap\Tc_\ell=\emptyset$, the tooth $\Tc_\ell$ contains a node $v\notin\Xi\cup D'$.
$\hat{s}^1\in\Bc_{\hat{s}}$ is such a node in $\Tc_\ell$.
Indeed, if $\hat{s}^1\notin\Tc_\ell$, the arc $(v,\hat{s}^1)$ of capacity at least $\bar{c}$ would leave $\Tc_\ell$, which contradicts $u(\delta^+(\Tc_\ell))<\bar{c}$.
Thus $\hat{s}^1\in\Tc_\ell$, and $\Bc_{\hat{s}}\subseteq\Tc_\ell$ because each bundle is contained in or disjoint from $\Tc_\ell$.
Let $S^*:=\{v\in V\setminus\{\hat{t}\}:\Bc_v\subseteq\Tc_\ell\}$.
Then $\hat{s}\in S^*$, and $\hat{t}\notin S^*$ by definition.
The node $g$ is either the node $h_\ell\in\Hc$ or belongs to a tooth other than $\Tc_\ell$, so $g\notin\Tc_\ell\setminus\Hc$.
Then, $\Tc_\ell\setminus\Hc\subseteq\bigcup_{v\in S^*}\Bc_v\cup D\cup(\Xi\setminus\{g\})$ follows.
Consequently, $5|S^*|+|D|+4\ge|\Tc_\ell\setminus\Hc|\ge\ceil{\frac{n}{2}}+1=5(k+1)+|D|$ by \eqref{eq:np_tci}, i.e., $5|S^*|\ge5(k+1)-4$.
This implies $|S^*|\ge k+1$ by integrality.
Finally, for every edge $\{a,b\}\in E$ with $a\in S^*$ and $b\notin S^*$, the arc $(a^1,b^1)$, or $(a^1,0')$ if $b=\hat{t}$, leaves $\Tc_\ell$, because the bundle of $b$ is disjoint from $\Tc_\ell$.
Hence $c(\delta(S^*))\le u(\delta^+(\Tc_\ell))<B+\frac12$, so $c(\delta(S^*))\le B$ by integrality.
As in Appendix~\ref{App:sep_tsei}, $I$ is a yes-instance if and only if there is $S^*\subseteq V$ with $\hat{s}\in S^*$, $\hat{t}\notin S^*$, $|S^*|\ge k+1$, and $c(\delta(S^*))\le B$.

Therefore, $I$ is a yes-instance if and only if $f(I)$ is, and the exact separation problem of the TCIs is NP-hard.
\end{proof}

\section{Proof of Proposition \ref{prop:sep_tbcdbc}}\label{App:sep_tbcdbc}
\noindent\textbf{Proposition~\ref{prop:sep_tbcdbc}.}
For a rational point $\bar{w}\in P_C$ that satisfies $\bar{x}^T(\delta^+(\Sc))\ge\bar{y}^T_p+\bar{y}^C_p$ (resp. the DSEIs) for all $p\in\Sc\subsetneq\Nc$, the exact separation problem of the TBCs (resp. DBCs) can be solved in $O(|\Ac|^4)$ time.
\begin{proof}
We prove the claim for the TBCs. The DBCs are handled in the same way by exchanging the roles of the two vehicles and using the DSEIs.
Let $q_i:=\bar{y}^T_i+\bar{y}^C_i$ for $i\in\Nc$.
Merge $0$ and $0'$ into a single depot node $0$, and consider the complete undirected graph $G=(V,E)$ on $V:=\Nc\cup\{0\}$, including edges with value zero.
Define $x_{\{i,j\}}:=\bar{x}^T_{ij}+\bar{x}^T_{ji}$ for $i,j\in\Nc,\ i\neq j$, and  $x_{\{0,i\}}:=\bar{x}^T_{0i}+\bar{x}^T_{i0'}$ for $i\in\Nc$.
We write $\delta_G(H)$ for the edge boundary of $H$ in $G$, and let $E_C:=\{\{i,j\}\in E:i,j\in\Nc\}$.
By \eqref{eq:1b}, \eqref{eq:1c}, and \eqref{eq:1h}, we have $x(\delta_G(i))=2q_i\le2$ for $i\in\Nc$ and $x(\delta_G(H))=2\bar{x}^T(\delta^+(H))$ for $H\subseteq\Nc$.
Moreover, for distinct $i,j\in\Nc$, the assumed inequalities applied to $\Sc=\{i,j\}$ give
\[
x_{\{i,j\}}
=q_i+q_j-\bar{x}^T(\delta^+(\{i,j\}))
\le\min\{q_i,q_j\}\le1.
\]
Hence $0\le x_e\le1$ for every $e\in E_C$.
For a TBC with handle $H$ and tooth edges $F=\{\{h_k,r_k\}:k=1,\ldots,s\}$, \eqref{eq:1c} and \eqref{eq:1h} become $\bar{x}^T(\delta^+(\{h_k,r_k\}))+\bar{y}^D_{h_k}+\bar{y}^D_{r_k}=2-x_{\{h_k,r_k\}}$.
Consequently, the TBC is equivalent to
\begin{equation}\label{eq:blossom_cut}
B(H,F):=x(\delta_G(H)\setminus F)+\sum_{e\in F}(1-x_e)\ge1.
\end{equation}
Here $H\subseteq\Nc$, and $F$ is a matching contained in $\delta_G(H)\cap E_C$ with odd cardinality at least three. In particular, no edge incident to the depot belongs to $F$.

We first seek a pair $(H,F)$ satisfying $H\subseteq\Nc$, $F\subseteq\delta_G(H)\cap E_C$, $|F|\ \text{odd}$, and $B(H,F)<1$ without requiring $F$ to be a matching or $|F|\ge3$.
We will show that any such pair can be transformed into a violated TBC.
We reduce this problem to a minimum odd-cut problem.
Construct an auxiliary undirected graph $\widehat{G}=\left(\widehat{V},\widehat{E} \right)$ as follows.
For each edge $e=\{i,j\}\in E_C$, choose an ordering of its endpoints and replace $e$ by the two edges $\{i,v_e\}$ and $\{v_e,j\}$, where $v_e$ is a new node.
Assign these edges capacities $x_e$ and $1-x_e$, respectively, and mark the second edge $\{v_e,j\}$.
Each depot edge $\{0,i\}$ is retained without subdivision, has capacity $x_{\{0,i\}}$, and is unmarked. All capacities are nonnegative.
Thus the node and edge sets of the auxiliary graph are $\widehat{V}:=V\cup\{v_e:e\in E_C\}$ and $\widehat{E}:=(E\setminus E_C)\cup \bigcup_{e=\{i,j\}\in E_C}\bigl\{\{i,v_e\},\{v_e,j\}\bigr\}$,
where the nodes $v_e$ are distinct.

Let $J$ be the set of marked edges, and let $\Oc\subseteq\widehat{V}$ consist of the nodes incident to an odd number of edges of $J$.
Then $|\Oc|$ is even, and, for every $U\subseteq\widehat{V}$,
\[
|U\cap\Oc|\equiv|\delta_{\widehat{G}}(U)\cap J|\pmod 2.
\]
Thus a cut is $\Oc$-odd if and only if it crosses an odd number of marked edges.
We show that the auxiliary graph has an $\Oc$-odd cut of capacity less than one if and only if the relaxed separation problem has a solution.

Suppose first that $\delta_{\widehat{G}}(U)$ is an $\Oc$-odd cut of capacity less than one.
Since $|\Oc|$ is even, replacing $U$ by its complement preserves both its capacity and its oddness.
We may therefore assume $0\notin U$, and set $H:=U\cap\Nc$.
For any $e=\{i,j\}\in E_C$ whose endpoints lie on the same side of the cut, the subdivision node $v_e$ must lie on that side as well.
Otherwise, both edges replacing $e$ would cross the cut and contribute $x_e+(1-x_e)=1$, contradicting the assumed cut capacity.
It follows that an edge replacing $e\in E_C$ crosses the auxiliary cut only when $e\in\delta_G(H)$, in which case exactly one of its two replacement edges crosses.
Let $F$ consist of those edges $e$ for which the marked replacement edge crosses.
Then $F\subseteq\delta_G(H)\cap E_C$ and $|F|$ is odd.
The retained depot edges contribute their original values and cannot belong to $F$.
Consequently, the capacity of the auxiliary cut is exactly $B(H,F)<1$.

Conversely, suppose that $H\subseteq\Nc$ and $F\subseteq\delta_G(H)\cap E_C$ have $|F|$ odd and $B(H,F)<1$.
Place the original nodes of $H$ on one side of an auxiliary cut and the other original nodes on the opposite side.
If the endpoints of $e\in E_C$ lie on the same side, place $v_e$ on that side.
Otherwise, place $v_e$ so that the marked replacement edge crosses if $e\in F$, and the unmarked replacement edge crosses if $e\notin F$.
The resulting cut crosses exactly $|F|$ marked edges, so it is $\Oc$-odd, and its capacity is $B(H,F)<1$.
This proves the equivalence.

If the minimum $\Oc$-odd cut has capacity at least one, there is no violated TBC.
Otherwise, the construction above gives a pair $(H,F)$ with $B(H,F)<1$.
We next transform this pair into a violated TBC.
No customer node $u$ is incident to three or more edges of $F$.
Indeed, if $k:=|F\cap\delta_G(u)|\ge3$, then the nonnegativity of all terms in $B(H,F)$ implies
\[
B(H,F)\ge\sum_{e\in F\cap\delta_G(u)}(1-x_e)
\ge k-x(\delta_G(u))=k-2q_u\ge1,
\]
a contradiction.

Suppose that exactly two edges of $F$ are incident to a customer node $u$.
Move $u$ to the opposite side of the cut and remove these two edges from $F$.
Let $b$ be the total value of the other edges joining $u$ to nodes on the opposite side before the move.
The change in $B(H,F)$ is $x(\delta_G(u))-2-2b=2q_u-2-2b\le0$.
The resulting pair therefore remains violated, and the cardinality of $F$ remains odd.
Since every edge of $F$ belongs to $E_C$, the moved node is always a customer; hence the depot remains outside $H$, and $F$ continues to contain no depot edge.
Each move removes two edges from $F$ and creates no new edge in $F$.
After at most $n$ moves, $F$ is a matching of odd cardinality.

It remains to show that $|F|\ge3$.
If $F=\{\{h,r\}\}$ with $h\in H$ and $r\in\Nc\setminus H$, then $H$ is a nonempty proper subset of $\Nc$.
The assumed generalized subtour elimination inequality for $(H,h)$ and the bound $x_{\{h,r\}}\le q_h$ yield
\[
B(H,F)=x(\delta_G(H))+1-2x_{\{h,r\}}
\ge2q_h+1-2x_{\{h,r\}}\ge1,
\]
contradicting $B(H,F)<1$.
Thus $F$ has odd cardinality at least three.
Its edges define pairwise disjoint teeth consisting of two nodes, each meeting $H$ in exactly one customer node.
Hence $(H,F)$ defines a violated TBC.

Finally, $\widehat{G}$ has $O(|\Ac|)$ nodes and $O(|\Ac|)$ edges.
The minimum odd-cut method of \citet{padberg1982odd} uses a cut tree and requires $O(|\Ac|)$ maximum-flow computations.
Using the $O(|\widehat{V}|^2|\widehat{E}|)$ maximum-flow algorithm of \citet{dinic1970}, the total running time is $O(|\Ac|^4)$.
The construction and the subsequent transformation of $F$ require less time.
The same argument applies to the DBCs with $q_i:=\bar{y}^D_i+\bar{y}^C_i$, completing the proof.
\end{proof}

\section{Cutting planes in operation variables}\label{App:operation_cuts}
To state the resulting inequalities, define $b_o^\kappa(S):=|A_o^\kappa\cap\delta^+(S)|$, $q_o^T(S):=|I_o\cap S|$, and $q_o^D(S):=\mathbf{1}_{\{k_o\in S\}}$, where $q_o^D(S)=0$ for a combined arc.
For the comb sets and anchors in Proposition~\ref{prop:comb_val}, let $U_T:=\{h_1,\ldots,h_s\}\cup\bigcup_{k=1}^s R_k$ and $U_D:=\bigcup_{k=1}^s\{h_k,r_k\}$.
With all sums over $o$ ranging over $O$, the TSEIs, DSEIs, DTSEIs$^+$, DTSEIs$^-$, TCIs, and DCIs become, respectively,
\begin{align}
&\sum_o b_o^T(S)x_o
\ge
\begin{cases}
\displaystyle\sum_o q_o^T(\{p\})x_o+y_p,
  & |S|\le\ceil{n/2},\\
1, & |S|\ge\ceil{n/2}+1,
\end{cases}\label{eq:op_tsei}\\
&\sum_o b_o^D(S)x_o
\ge\sum_o q_o^D(\{p\})x_o+y_p,\label{eq:op_dsei}\\
&\sum_o\left[b_o^T(S)-q_o^T(\{p\})
-\sum_{j\in S\setminus\{p\}}\mathbf{1}_{\{(p,j)\in A_o^D\}}\right]x_o
\ge0,\label{eq:op_dtsei_plus}\\
&\sum_o\left[b_o^T(S)-q_o^T(\{p\})
-\sum_{j\in S\setminus\{p\}}\mathbf{1}_{\{(j,p)\in A_o^D\}}\right]x_o
\ge0,\label{eq:op_dtsei_minus}\\
&\sum_o\left[b_o^T(\Hc)+\sum_{k=1}^s b_o^T(\Tc_k)+q_o^D(U_T)\right]x_o
\ge\frac{3s+1}{2},\label{eq:op_tci}\\
&\sum_o\left[b_o^D(\Hc)+\sum_{k=1}^s b_o^D(\Tc_k)+q_o^T(U_D)\right]x_o
\ge\frac{3s+1}{2}.\label{eq:op_dci}
\end{align}
The sets for the TSEIs and DSEIs satisfy the conditions in Proposition~\ref{prop:tseidsei_val}. 
Those for the DTSEIs satisfy the conditions in Proposition~\ref{prop:dtsei_val}.
For the TCIs and DCIs, the sets and anchors satisfy the conditions in Proposition~\ref{prop:comb_val}.

\section{Proof of Proposition \ref{prop:limit_of_cut}}\label{App:limit_of_cut}
\noindent\textbf{Proposition~\ref{prop:limit_of_cut}.}
Suppose that $n\ge4$ and that, for each $\kappa\in\{T,D\}$, the travel times satisfy $t^\kappa_{ij}=t^\kappa_{ji}$ for distinct $i,j\in\Nc$ and $t^\kappa_{0j}=t^\kappa_{j0'}$ for $j\in\Nc$.
Let $\mathcal{I}$ be any set of inequalities in which every $a_i$ for $i\in\Nc_0$ has coefficient zero and whose restriction to $(x^T,x^D,y^T,y^D,y^C)$ is valid for $Q_\TSPD$.
Then the LP over $P^+_C$ strengthened by $\mathcal{I}$ has value at most
\[
z_S:=\min_{w\in W_\TSPD}\max\{L_T(w),L_D(w)\}.
\]
\begin{proof}
Let $w\in W_\TSPD$ attain $z_S$, and let $w'$ be the feasible tour obtained by reversing the order of customers on both vehicle paths.
By symmetry of the travel times, $L_\kappa(w')=L_\kappa(w)$ for $\kappa\in\{T,D\}$.
The midpoint $\hat w=(w+w')/2$ belongs to $Q_\TSPD$ and satisfies $L_\kappa(\hat w)=L_\kappa(w)$ by linearity.
The drone visits at least two customers by \eqref{eq:1l}.
If the truck visited only one customer, there would be at most one combined customer and hence at most two sorties, contradicting $n\ge4$.
Since each vehicle visits at least two distinct customers without revisiting any of them, its path and its reverse share no arc.
Thus $\hat{x}^T_{ij},\hat{x}^D_{ij}\le\frac12$ for every $(i,j)\in\Ac$.

Now set $a_i:=0$ for $i\in\Nc\cup\{0\}$ and $a_{0'}:=z_S$.
Since every arc $(i,j)\in\Ac$ has $i\in\Nc\cup\{0\}$, constraint \eqref{eq:1i} with $M=\bar{M}+t^T_{ij}$ reduces to $a_j\ge t^T_{ij}-(\bar{M}+t^T_{ij})(1-\hat{x}^T_{ij})$.
It holds because $a_j\ge0$ and $(\bar{M}+t^T_{ij})(1-\hat{x}^T_{ij})\ge\frac12(\bar{M}+t^T_{ij})\ge t^T_{ij}$, where the last inequality follows from $t^T_{ij}\le\max_{(k,l)\in\Ac}t^T_{kl}\le\bar{M}$.
The same argument applies to \eqref{eq:1j} with $M=\bar{M}+t^D_{ij}$, since we assume $t^D_{ij}\le t^T_{ij}$ on every arc.
Finally, \eqref{eq:num_a0} holds by the choice of $a_{0'}$, and every inequality in $\mathcal{I}$ is satisfied since its coefficients of $a$ are zero and $\hat w\in Q_\TSPD$.
Thus $(\hat w,a)$ is feasible for the LP with objective value $z_S$.
\end{proof}

\section{Root LP bounds of the operation formulation with $K=4,5$}\label{App:operation_results}
Tables~\ref{tab:app_num_o} and~\ref{tab:app_num_o_cuts} report the root LP results and final cut counts for $K=4,5$, respectively, using the same reporting conventions as Section~\ref{sec:num_o}.
Each row averages $25$ instances. 
The reported cut counts are the ceilings of the group means.
Across all $675$ runs with $K\in\{4,5,6\}$, TBCs are added in $116$ runs and TCIs in $71$ runs; DBCs and DCIs are added in $2$ and $1$ runs, respectively.

\begin{table}[htbp]
\centering
\begin{threeparttable}
\caption{Root LP results for the operation formulation with $K=4,5$}\label{tab:app_num_o}
\small
\setlength{\tabcolsep}{8pt}
\renewcommand{\arraystretch}{1.2}
\begin{tabular}{@{}cccrrrrr@{}}
\toprule
 & & & \multicolumn{2}{c}{No cuts} & \multicolumn{2}{c}{With cuts} & \\
\cmidrule(lr){4-5}\cmidrule(lr){6-7}
$|\Nc|$ & $\alpha$ & $K$ & Gap (\%) & Time (s) & Gap (\%) & Time (s) & Cert.\tnote{a}\\
\midrule
\multirow{6}{*}{$19$} & \multirow{2}{*}{$1$} & 4 & 22.68 & 0.0 & 3.67 & 3.3 & 25/25\\
 &  & 5 & 22.69 & 0.0 & 3.75 & 3.2 & 25/25\\
\addlinespace[3pt]
 & \multirow{2}{*}{$2$} & 4 & 31.44 & 0.0 & 4.14 & 3.9 & 25/25\\
 &  & 5 & 31.44 & 0.0 & 4.14 & 3.8 & 25/25\\
\addlinespace[3pt]
 & \multirow{2}{*}{$3$} & 4 & 40.45 & 0.0 & 4.15 & 4.1 & 25/25\\
 &  & 5 & 40.45 & 0.0 & 4.15 & 4.1 & 25/25\\
\midrule
\multirow{6}{*}{$39$} & \multirow{2}{*}{$1$} & 4 & 20.37 & 0.4 & 3.96 & 432.5 & 1/25\\
 &  & 5 & 20.40 & 0.5 & 4.02 & 425.8 & 0/25\\
\addlinespace[3pt]
 & \multirow{2}{*}{$2$} & 4 & 31.40 & 0.2 & 4.03 & 424.0 & 0/25\\
 &  & 5 & 31.40 & 0.2 & 4.03 & 416.7 & 0/25\\
\addlinespace[3pt]
 & \multirow{2}{*}{$3$} & 4 & 41.35 & 0.2 & 3.72 & 397.5 & 0/25\\
 &  & 5 & 41.35 & 0.2 & 3.72 & 394.5 & 0/25\\
\midrule
\multirow{6}{*}{$59$} & \multirow{2}{*}{$1$} & 4 & 21.05 & 1.6 & 4.81 & 581.9 & 0/25\\
 &  & 5 & 21.10 & 1.8 & 4.85 & 607.8 & 0/25\\
\addlinespace[3pt]
 & \multirow{2}{*}{$2$} & 4 & 28.77 & 0.9 & 3.79 & 527.8 & 0/25\\
 &  & 5 & 28.77 & 0.9 & 3.79 & 557.0 & 0/25\\
\addlinespace[3pt]
 & \multirow{2}{*}{$3$} & 4 & 36.90 & 0.7 & 3.27 & 557.3 & 0/25\\
 &  & 5 & 36.90 & 0.8 & 3.27 & 577.1 & 0/25\\
\bottomrule
\end{tabular}
\begin{tablenotes}\footnotesize
\item[a] Number of runs that certify no inequality in the selected families is violated by more than $0.01$ at termination.
\end{tablenotes}
\end{threeparttable}
\end{table}

\begin{table}[htbp]
\centering
\caption{Average numbers of cuts by family in the final operation master LP with $K=4,5$}\label{tab:app_num_o_cuts}
\small
\setlength{\tabcolsep}{7pt}
\renewcommand{\arraystretch}{1.2}
\begin{tabular}{@{}cccrrrrrrr@{}}
\toprule
$|\Nc|$ & $\alpha$ & $K$ & TSEI & DSEI & DTSEI & TBC & DBC & TCI & DCI\\
\midrule
\multirow{6}{*}{$19$} & \multirow{2}{*}{$1$} & 4 & 35 & 28 & 219 & 0 & 0 & 1 & 0\\
 &  & 5 & 36 & 28 & 225 & 1 & 0 & 1 & 0\\
\addlinespace[3pt]
 & \multirow{2}{*}{$2$} & 4 & 47 & 19 & 282 & 0 & 0 & 0 & 0\\
 &  & 5 & 47 & 18 & 279 & 0 & 0 & 0 & 0\\
\addlinespace[3pt]
 & \multirow{2}{*}{$3$} & 4 & 56 & 12 & 319 & 0 & 0 & 0 & 0\\
 &  & 5 & 56 & 12 & 320 & 0 & 0 & 0 & 0\\
\midrule
\multirow{6}{*}{$39$} & \multirow{2}{*}{$1$} & 4 & 72 & 59 & 610 & 1 & 0 & 2 & 0\\
 &  & 5 & 72 & 60 & 597 & 1 & 0 & 2 & 0\\
\addlinespace[3pt]
 & \multirow{2}{*}{$2$} & 4 & 100 & 41 & 863 & 1 & 1 & 1 & 0\\
 &  & 5 & 100 & 40 & 852 & 1 & 0 & 1 & 0\\
\addlinespace[3pt]
 & \multirow{2}{*}{$3$} & 4 & 110 & 21 & 934 & 1 & 0 & 1 & 0\\
 &  & 5 & 110 & 22 & 933 & 1 & 0 & 1 & 0\\
\midrule
\multirow{6}{*}{$59$} & \multirow{2}{*}{$1$} & 4 & 108 & 87 & 1039 & 2 & 0 & 1 & 0\\
 &  & 5 & 108 & 87 & 1025 & 2 & 0 & 1 & 0\\
\addlinespace[3pt]
 & \multirow{2}{*}{$2$} & 4 & 149 & 58 & 1529 & 2 & 0 & 0 & 0\\
 &  & 5 & 149 & 57 & 1521 & 2 & 0 & 1 & 0\\
\addlinespace[3pt]
 & \multirow{2}{*}{$3$} & 4 & 161 & 30 & 1692 & 1 & 0 & 0 & 0\\
 &  & 5 & 161 & 31 & 1693 & 1 & 0 & 0 & 0\\
\bottomrule
\end{tabular}
\end{table}

\end{document}